\documentclass[11pt,a4paper]{amsart}
\usepackage[utf8]{inputenc}
\usepackage[T1]{fontenc}
\usepackage{lmodern}
\usepackage{microtype}
\usepackage{amsmath,amssymb,amsthm,mathtools,bm}
\usepackage{graphicx,subcaption,booktabs,enumitem,xcolor,float}
\usepackage[margin=2.7cm]{geometry}
\usepackage[colorlinks=tru     e,linkcolor=blue!50!black,citecolor=blue!50!black,urlcolor=blue!50!black]{hyperref}
\graphicspath{{figs/}}
\newtheorem{theorem}{Theorem}[section]
\newtheorem{lemma}[theorem]{Lemma}
\newtheorem{proposition}[theorem]{Proposition}
\newtheorem{corollary}[theorem]{Corollary}
\theoremstyle{definition}
\newtheorem{problem}[theorem]{Problem}
\newtheorem{assumption}[theorem]{Assumption}
\theoremstyle{remark}
\newtheorem{remark}[theorem]{Remark}
\numberwithin{equation}{section}
\newcommand{\R}{\mathbb{R}}\newcommand{\pd}{\partial}\newcommand{\Gb}{\bar g}\newcommand{\qb}{\bar q}
\newcommand{\Uad}{U_{\mathrm{ad}}}\newcommand{\Lmax}{L_{\max}}

\begin{document}
\title[A biofilm control based on species selection]{A species-based optimal control for a biofilm free-boundary problem}
\author{Dieudonn\'e Zirhumanana Balike}
\address{Department of Mathematics and Physics, Institut Sup\'erieur P\'edagogique de Bukavu, 30 Avenue Kibombo, 854 Bukavu, Democratic Republic of Congo}
\email{zirhumanana.balike@ispbukavu.ac.cd}
\begin{abstract}
	We study the optimal control of a three-species Wanner-Gujer biofilm model with three dissolved substrates, in the absence of attachment and detachment. The controls act through the dynamic boundary conditions and represent either the influent substrate concentrations or the reactor dilution rate. By transforming the free-boundary problem into a fixed-domain system, we establish well-posedness, bounds on the biofilm thickness, and existence of optimal controls. We derive the sensitivity and adjoint systems and obtain first-order optimality conditions, including the characterisation of bang-bang and singular arcs. We also investigate a quasi-steady-state reduction and two control scenarios involving harmful and beneficial species. These lead to extinction estimates, reachability results and controllability criteria, including a Kalman analysis of a thin-film ODE model. Finally, we present numerical simulations illustrating the theoretical results and the behaviour of the optimal controls.
\end{abstract}

\maketitle
\section{Introduction}
Biofilms are communities of microorganisms that attach to surfaces and grow within a matrix produced by the microorganisms themselves \cite{Stoodley2002,Flemming2016,HallStoodley2004,DonlanCosterton2002}. They are found in natural environments and in many engineered systems, including wastewater treatment plants, filtration units and industrial reactors \cite{DonlanCosterton2002,RittmannEtAl2018}. Their structure allows microorganisms to interact, share resources and develop different metabolic activities across the biofilm \cite{HallStoodley2004,FlemmingWingender2010}. These properties  explain why biofilms can be useful in environmental applications while also causing persistent problems in medical and industrial settings \cite{Stoodley2002,Flemming2016,DonlanCosterton2002}.

In wastewater treatment, for example, biofilms support the removal of organic matter and nitrogen compounds \cite{RittmannEtAl2018,ElenterEtAl2007}. Different microbial populations contribute to these processes and depend on the availability of dissolved substrates \cite{WannerGujer1985,ElenterEtAl2007,RittmannEtAl2018}. In the model considered here, autotrophic bacteria consume ammonia, heterotrophic bacteria use organic matter, and both populations require oxygen \cite{WG,WannerGujer1985,ElenterEtAl2007}. Their growth is therefore linked through competition for a common resource \cite{WannerGujer1985,ElenterEtAl2007}. This interaction raises a natural control question: how can the operating conditions be adjusted to favour a desired population or suppress an unwanted one?

The operator does not act directly on the biomass inside the biofilm. Instead, control is exerted through the surrounding liquid, by changing influent concentrations, oxygen supply or dilution \cite{WG,RittmannEtAl2018}. These changes affect the biofilm through the transport of dissolved substrates across its outer surface \cite{WG,WannerGujer1985}. The resulting control problem is therefore different from one in which the control acts directly on the state throughout the spatial domain \cite{HinzeEtAl2009,Troltzsch2010}.

The multispecies model of Wanner and Gujer \cite{WG} provides a continuum description of this process. It couples transport equations for the biomass fractions with diffusion-reaction equations for dissolved substrates \cite{WG,DAcuntoFrunzoMattei2016}. The thickness of the biofilm is also an unknown, determined by the net production of biomass \cite{WG,DF}. The model consequently combines transport, diffusion, reaction and a moving boundary \cite{WG,DAcuntoFrunzo2012,DAcuntoFrunzoMattei2016}. Mathematical studies have addressed questions of existence, stability and qualitative behaviour for related free-boundary biofilm systems \cite{DF,Mattei,Balike1,Balike2,DAcuntoFrunzo2012,DAcuntoFrunzoKlapperMattei2015,DAcuntoFrunzoLuongoMattei2018}.

Optimal control of the complete free-boundary model remains less developed. Existing studies have considered control of chemostat models \cite{Bayen,Smith} and reduced descriptions of biofilm eradication \cite{Akber}. The present work addresses the spatially distributed model, in which the control acts through the bulk-liquid balance and the biofilm thickness evolves with the biomass. This setting brings together several difficulties: the spatial domain changes with time, the boundary concentration is itself a dynamic variable, and the biomass velocity depends on growth integrated across the biofilm. These characteristics also produce non-local terms in the adjoint equations. General analytical frameworks for optimal control problems governed by partial differential equations, including sensitivity analysis and adjoint-based optimality conditions, are developed in \cite{HinzeEtAl2009,Troltzsch2010}.

The aim of this paper is to develop an optimal-control framework for this multispecies biofilm model and to study how operating conditions can influence the evolution of its microbial populations. The analysis begins by transforming the moving spatial domain into a fixed interval. This makes it possible to establish estimates for the state system and to study the dependence of its solutions on the controls. We then derive sensitivity and adjoint equations and use them to obtain necessary optimality conditions. The analysis is complemented by results on species extinction, reachability and controllability, together with numerical experiments illustrating selected control strategies.

The main contributions of this work are the development of a rigorous optimal-control framework for the multispecies biofilm model. We first establish \textit{a priori} estimates, a maximum principle with a dynamic boundary condition, and continuity properties of the control-to-state map, which lead to the existence of optimal controls. We then derive the sensitivity and adjoint systems, taking into account the non-local terms arising from the biomass velocity and the evolution of the biofilm thickness, and obtain necessary optimality conditions that describe both bang-bang and singular control behaviour. A quasi-steady-state elliptic formulation is also developed to provide an alternative description of the substrate dynamics. Furthermore, we investigate species-selective control through extinction estimates, bounds on extinction times and structural obstructions to reachability. We establish an output-controllability criterion and carry out a complete Kalman analysis of a reduced thin-film model. Finally, numerical experiments illustrate the model's behaviour under substrate deprivation, harmful-species suppression and aeration control, while examining the adjoint gradient, output steering and controllability matrix. We also establish well-posedness for measurable controls and the \(L^2\)-in-time regularity of the boundary flux required in the adjoint system.

The paper is organised as follows. In Section \ref{sec2gouv} we introduce the governing model and its fixed-domain formulation. In sections \ref{sec3contr}-\ref{sec5well} we develop the state-system analysis and we establish the existence of optimal controls. Sections \ref{sec6diff}-\ref{sec8str} deal with sensitivity, adjoints and optimality conditions while Section \ref{sec9quasi} presents the quasi-steady-state formulation. Sections \ref{sec10sp}-\ref{sec13kalman} study extinction, reachability and controllability. Before the conclusion, the Section \ref{secnum} reports the numerical experiments, while 

\section{Governing system  }\label{sec2gouv}

We consider the biofilm model introduced in \cite{WG}. It describes the
spatial and temporal evolution of three biomass components and three
dissolved substrates in a biofilm whose thickness is not prescribed in
advance. The first two biomass components represent the active microbial
populations, while the third accounts for inert material. The substrates
are transported by diffusion and are consumed through microbial activity.
The biofilm itself grows or shrinks as a consequence of the net production
of biomass. In addition, the concentrations of the substrates at the
biofilm-liquid interface evolve according to a bulk-liquid balance.
\subsection{Presentation of the free-boundary problem}
The biomass concentrations are denoted by
$\mathbf X=(X_1,X_2,X_3)$, and the substrate concentrations by
$\mathbf S=(S_1,S_2,S_3)$. More precisely, $X_1$ and $X_2$ denote,
respectively, autotrophic and heterotrophic biomass, whereas $X_3$
represents inert biomass. The substrates $S_1$, $S_2$ and $S_3$ are
organic matter, ammonia and oxygen, respectively. The biofilm occupies
the time-dependent interval $0<z<L(t)$, where $L(t)$ is its thickness.
The variable $u(z,t)$ denotes the velocity of the biomass material in
the direction normal to the substratum.\\
The governing equations are
\begin{subequations}\label{eqoriginal-system}
	\begin{equation}
		\frac{\partial X_i}{\partial t}
		+\frac{\partial(uX_i)}{\partial z}
		=F_i(\mathbf X,\mathbf S),
		\qquad 0<z<L(t),\quad i=1,2,3,
	\end{equation}
	\begin{equation}
		X_i(z,0)=\varphi_i(z),
		\qquad 0\leq z\leq L_0,\quad i=1,2,3,
	\end{equation}
	\begin{equation}
		\frac{\partial u}{\partial z}
		=\frac{1}{\rho}\sum_{i=1}^3F_i(\mathbf X,\mathbf S),
		\qquad u(0,t)=0,
	\end{equation}
	\begin{equation}
		\frac{\partial S_j}{\partial t}
		-D_j\frac{\partial^2S_j}{\partial z^2}
		=H_j(\mathbf X,\mathbf S),
		\qquad 0<z<L(t),\quad j=1,2,3,
	\end{equation}
	\begin{equation}
		\frac{\partial S_j}{\partial z}(0,t)=0,\qquad
		S_j(L(t),t)=\Phi_j(t),\qquad
		S_j(z,0)=\psi_j(z),\quad j=1,2,3.
	\end{equation}
\end{subequations}
Here $\rho>0$ is the common density of the biomass components. The
condition at $z=0$ expresses the absence of biomass motion through the
substratum. The condition at $z=L(t)$ identifies the moving biofilm
surface with the surrounding liquid interface. The substrate boundary
conditions have a different meaning: the no-flux condition at the
substratum prevents substrate transfer through the solid support, while
the value at the outer interface is determined by the concentration
$\Phi_j(t)$ in the surrounding liquid. Thus, the bulk concentrations
$\Phi_j$ are not prescribed boundary data; they are additional state
variables whose evolution will be specified below.\\
The reaction terms governing the active biomass are
\begin{subequations}\label{eqbiomass-reactions}
	\begin{align}
		F_1(\mathbf X,\mathbf S)
		&=
		\left(
		\mu_1\frac{S_1}{K_{11}+S_1}
		\frac{S_3}{K_{13}+S_3}
		-b_1\frac{S_3}{K_{13}+S_3}
		-k_1
		\right)X_1,\\
		F_2(\mathbf X,\mathbf S)
		&=
		\left(
		\mu_2\frac{S_2}{K_{22}+S_2}
		\frac{S_3}{K_{23}+S_3}
		-b_2\frac{S_3}{K_{23}+S_3}
		-k_2
		\right)X_2,\\
		F_3(\mathbf X,\mathbf S)
		&=k_1X_1+k_2X_2.
	\end{align}
\end{subequations}
The constants $\mu_i$ are the maximum specific growth rates, $b_i$ are
respiration coefficients, and $k_i$ are conversion rates from active
biomass into inert material. In particular, the last equation shows that
inert biomass is produced through the conversion of the two active
populations. It does not have an independent growth term in this model.

The substrate reaction terms describe the consumption or production
associated with microbial metabolism. In the original variables they
are
\begin{subequations}\label{eqsubstrate-reactions-original}
	\begin{align}
		H_1(\mathbf X,\mathbf S)
		&=-\frac{\mu_1}{Y_1}
		\frac{S_1}{K_{11}+S_1}
		\frac{S_3}{K_{13}+S_3}X_1,\\
		H_2(\mathbf X,\mathbf S)
		&=-\frac{\mu_2}{Y_2}
		\frac{S_2}{K_{22}+S_2}
		\frac{S_3}{K_{23}+S_3}X_2,\\
		H_3(\mathbf X,\mathbf S)
		&=-\frac{\mu_1(\alpha_1-Y_1)}{Y_1}H_1
		-b_1\frac{S_3}{K_{13}+S_3}X_1\\
		&\quad
		-\frac{\mu_2(\alpha_2-Y_2)}{Y_2}H_2
		-b_2\frac{S_3}{K_{23}+S_3}X_2.
	\end{align}
\end{subequations}
The constants $Y_i$ are biomass yield coefficients, while $\alpha_i$
describe the substrate conversion associated with biomass degradation.
The diffusion coefficients $D_j$ measure the rate at which the
corresponding substrates spread through the biofilm. The negative signs
in $H_1$ and $H_2$ express the consumption of organic matter and ammonia
by the respective microbial populations. Under the parameter condition
$\alpha_i\geq Y_i$, the oxygen reaction term is also nonpositive, so
oxygen is consumed rather than produced by the reactions considered here.

It is useful to introduce the Monod saturation functions
\[
m_1(s)=\frac{s}{K_{11}+s},\qquad
m_2(s)=\frac{s}{K_{22}+s},\qquad
o_i(s)=\frac{s}{K_{i3}+s},\quad i=1,2,
\]
extended by zero for $s<0$. These functions describe substrate
limitation: when a substrate is scarce, the corresponding factor is
small, whereas at high substrate concentration it approaches one. The
constants $K_{ij}$ are half-saturation parameters. With this notation,
the net specific growth rates of the two active populations are
\begin{equation}
	\lambda_1(S_1,S_3)
	=o_1(S_3)\bigl(\mu_1m_1(S_1)-b_1\bigr),\qquad
	\lambda_2(S_2,S_3)
	=o_2(S_3)\bigl(\mu_2m_2(S_2)-b_2\bigr).
	\label{eqlam}
\end{equation}
The term $\mu_i m_i$ represents substrate-dependent growth, while $b_i$
accounts for respiration. Oxygen multiplies both contributions because
it modulates the metabolic activity of each population. In particular,
each population depends on its own principal substrate and on oxygen,
but not directly on the other population's principal substrate.

For non-negative substrate concentrations, the saturation factors lie
between zero and one. Consequently,
\begin{equation}
	-b_i\leq\lambda_i\leq\mu_i m_i(S_i)\leq\mu_i,
	\qquad
	\partial_{S_j}\lambda_i=0
	\quad\hbox{unless }j\in\{i,3\}.
	\label{eqlamprop}
\end{equation}
These elementary bounds will be used repeatedly to control the growth
terms independently of the particular admissible control. The
dependence pattern also identifies the resource structure of the model:
organic matter is specific to population 1, ammonia is specific to
population 2, and oxygen is shared by both populations. This distinction
is important later, because it explains why changing one influent
concentration may affect one population more directly than the other,
whereas changing oxygen can influence both populations.

We assume throughout that attachment and detachment are balanced,
that is, $\sigma\equiv0$. Adding the three biomass reaction terms and
using the common density gives
\[
\sum_{i=1}^3F_i
=\lambda_1X_1+\lambda_2X_2.
\]
It follows from the velocity equation and $u(0,t)=0$ that
\[
u_z=g,\qquad
g:=\frac{\lambda_1X_1+\lambda_2X_2}{\rho}.
\]
Since the total biomass density is $\rho$, we may eliminate the inert
component through $X_3=\rho-X_1-X_2$. The equations for the two active
populations can then be written in nonconservative form:
\begin{align}
	\partial_tX_i+u\partial_zX_i
	&=X_i(\lambda_i-k_i-g)=:F_i(X,S),
	\qquad i=1,2, \label{eqXi}\\
	u(z,t)&=\int_0^zg(\zeta,t)\,d\zeta,\qquad
	\dot L(t)=u(L(t),t)
	=\int_0^{L(t)}g(\zeta,t)\,d\zeta.
	\label{equ}
\end{align}
The term $-gX_i$ appears because the velocity field is not
incompressible: local expansion or contraction of the biofilm changes
the concentration of each component even when its material production
rate is fixed. The second identity in \eqref{equ} expresses the
free-boundary condition. The outer surface moves with the biomass
velocity, so the thickness changes according to the net local expansion
integrated across the biofilm.

An alternative description is obtained by introducing the volume
fractions $f_i=X_i/\rho$. Since the three components fill the biofilm,
$f_1+f_2+f_3=1$. In particular, $1-f_1=f_2+f_3$. In these variables the
biomass system takes the replicator-type form
\begin{equation}
	\begin{aligned}
		(\partial_t+u\partial_z)f_1
		&=f_1\bigl((\lambda_1-\lambda_2)f_2+\lambda_1f_3-k_1\bigr),\\
		(\partial_t+u\partial_z)f_2
		&=f_2\bigl((\lambda_2-\lambda_1)f_1+\lambda_2f_3-k_2\bigr),\\
		(\partial_t+u\partial_z)f_3
		&=k_1f_1+k_2f_2-gf_3.
	\end{aligned}
	\label{eqbiommass}
\end{equation}
This formulation makes the constraint on the total volume fraction
explicit. It also separates the conversion of active biomass into inert
material from the growth-dependent redistribution between the active
populations. The differences $\lambda_1-\lambda_2$ and
$\lambda_2-\lambda_1$ highlight the competitive contribution of the
two net growth rates.

For the substrate equations, we rescale the concentrations so that the
diffusion coefficient in each equation is normalised to one. More
precisely, we set $S_j=D_j\widehat S_j$ and, after this change of
variables, retain the notation $S_j$ for the rescaled concentrations.
The substrate equations become
\begin{equation}
	\begin{aligned}
		\partial_tS_j-\partial_z^2S_j
		&=H_j(X,S),\qquad 0<z<L(t),\\
		\partial_zS_j(0,t)&=0,\qquad S_j(L(t),t)=\Phi_j(t),\\
		S_j(z,0)&=\Psi_j(z),\qquad 0\leq z\leq L_0.
	\end{aligned}
	\label{eqsubstr}
\end{equation}
Here and below, the reaction terms are expressed in the rescaled
variables. In the notation used for the analysis, they have the form
\begin{equation}
	\begin{aligned}
		H_1&=-\eta_1m_1(S_1)o_1(S_3)X_1,\\
		H_2&=-\eta_2m_2(S_2)o_2(S_3)X_2,\\
		H_3&=-\bigl(\nu_1m_1(S_1)+\beta_4\bigr)o_1(S_3)X_1\\
		&\quad
		-\bigl(\nu_2m_2(S_2)+\beta_6\bigr)o_2(S_3)X_2,
	\end{aligned}
	\label{eqsubstrstrate-reactions}
\end{equation}
where
\[
\eta_i=\frac{D_i\mu_i}{Y_i},\qquad
\nu_i=\frac{D_3\mu_i(\alpha_i-Y_i)}{Y_i},\qquad
\beta_4=D_3b_1,\qquad \beta_6=D_3b_2.
\]
In particular, if $\alpha_i\geq Y_i$, then all the displayed
coefficients are non-negative and each reaction term is nonpositive.
We shall therefore write $H_j=-h_j(X,S)$, where $h_j\geq0$ on the
non-negative state region. This sign property is central to the
maximum-principle and energy arguments below: the reactions cannot
create substrate inside the biofilm.

The substrate concentration at the biofilm surface is coupled to the
surrounding liquid. To describe this coupling, let $Q(t)$ be the
volumetric flow rate, $V$ the bulk-liquid volume and $A$ the
biofilm-liquid interfacial area. The bulk dilution rate is
$q(t)=Q(t)/V$. A balance of substrate entering and leaving the
surrounding liquid, together with diffusive transfer across the
biofilm surface, gives
\begin{equation}
	\frac{d\Phi_j}{dt}
	=-a_j\partial_zS_j(L(t),t)
	+q(t)\bigl(\Gamma_j(t)-\Phi_j(t)\bigr),
	\qquad \Phi_j(0)=\Phi_{j0}.
	\label{eqPhi}
\end{equation}
Here $\Gamma_j(t)$ is the concentration of substrate $j$ in the influent,
and $a_j>0$ incorporates the geometric factor $A/V$ and the diffusion
scaling. The first term describes exchange between the bulk liquid and
the biofilm: its sign is determined by the substrate gradient at the
interface. The second term is the usual dilution balance: the bulk
concentration is driven towards the influent concentration at a rate
proportional to $q(t)$. Thus, the surface value $\Phi_j(t)$ is dynamically
coupled to the diffusion problem inside the biofilm. This coupling is
important for control, because manipulating the influent concentration
or the dilution rate changes the boundary concentration and thereby
affects substrate availability throughout the biofilm.
\subsection{Reduction to a fixed-domain boundary value problem}

The state equations are posed on the moving interval $(0,L(t))$.
Working directly on this time-dependent spatial domain complicates
both the analysis and the formulation of the optimal control
problem the spatial interval changes with time, and derivatives
must account for the motion of its boundary. We remove this
geometric difficulty by mapping the biofilm onto the fixed reference
interval $(0,1)$.

Because $\sigma=0$, the outer surface is a material boundary:
$\dot L(t)=u(L(t),t)$. Together with $u(0,t)=0$, this means that the
two endpoints move with the material at the boundary. Introduce the
normalised spatial coordinate
\[
\xi=\frac{z}{L(t)},\qquad 0\leq\xi\leq1,
\]
and define
\[
\widetilde X_i(\xi,t)=X_i(L(t)\xi,t),\qquad
\widetilde S_j(\xi,t)=S_j(L(t)\xi,t).
\]
The physical interval is thereby mapped to the fixed interval
$[0,1]$. In what follows, we omit the tildes to simplify notation.
The transformation does not remove the effect of boundary motion;
rather, it transfers that effect into additional coefficients in the
equations on the fixed interval.

In the normalised coordinate, define
\[
g(\xi,t)=\frac{\lambda_1X_1+\lambda_2X_2}{\rho},\qquad
G(\xi,t)=\int_0^\xi g(\eta,t)\,d\eta,\qquad
\overline G(t)=G(1,t),
\]
and
\begin{equation}
	w(\xi,t)=G(\xi,t)-\xi\overline G(t).
	\label{eqGw}
\end{equation}
The function $G$ describes the cumulative biomass expansion from the
substratum to position $\xi$, while $\overline G$ is its value at the
outer surface. The correction $-\xi\overline G$ accounts for the
uniform rescaling induced by the changing thickness. Consequently,
$w$ is the transport velocity relative to the normalised coordinate.

\begin{proposition}[Fixed-domain form]\label{propfixed}
	The system \eqref{eqXi}-\eqref{eqPhi} on the moving interval
	$0<z<L(t)$ is equivalent, under the above change of variables, to
	the following system on $(0,1)\times(0,T)$:
	\begin{align}
		\partial_tX_i+w\partial_\xi X_i
		&=F_i(X,S),\qquad i=1,2, \label{eqfX}\\
		\partial_tS_j
		&=\frac{1}{L^2}\partial_\xi^2S_j
		+\xi\overline G\,\partial_\xi S_j+H_j(X,S),
		\qquad j=1,2,3, \label{eqfS}\\
		\partial_\xi S_j(0,t)&=0,\qquad S_j(1,t)=\Phi_j(t),
		\label{eqfBC}\\
		\dot\Phi_j
		&=-\frac{a_j}{L}\partial_\xi S_j(1,t)
		+\beta_j^0(\Phi_j)
		+\sum_kc_k\beta_{jk}(\Phi_j), \label{eqfPhi}\\
		\dot L&=L\overline G,\qquad L(0)=L_0.
		\label{eqfL}
	\end{align}
	The initial conditions are
	\[
	X_i(\xi,0)=X_i^0(\xi),\qquad
	S_j(\xi,0)=\Psi_j(\xi),\qquad
	\Phi_j(0)=\Phi_{j0}.
	\]
\end{proposition}

\begin{proof}
	\textcolor{red}{}
	The change of variables gives
	$\partial_z=L^{-1}\partial_\xi$ and, for a function
	$Y(z,t)=\widetilde Y(\xi,t)$ with $\xi=z/L(t)$,
	\[
	\partial_tY
	=\partial_t\widetilde Y
	-\xi\frac{\dot L}{L}\partial_\xi\widetilde Y.
	\]
	Moreover, the velocity identity \eqref{equ} yields
	\[
	u(L(t)\xi,t)=L(t)G(\xi,t),\qquad
	\dot L(t)=u(L(t),t)=L(t)\overline G(t).
	\]
	For the biomass equation, the transport term therefore becomes
	\[
	\partial_tX_i+u\partial_zX_i
	=\partial_t\widetilde X_i+
	\bigl(G-\xi\overline G\bigr)\partial_\xi\widetilde X_i.
	\]
	This gives \eqref{eqfX}. For the substrate equation, the second
	spatial derivative transforms according to
	$\partial_z^2S_j=L^{-2}\partial_\xi^2\widetilde S_j$.
	Combining this identity with the transformed time derivative gives
	\eqref{eqfS}. The boundary conditions follow from
	$\partial_zS_j(L(t),t)=L^{-1}\partial_\xi S_j(1,t)$ and from the
	fact that $z=0$ and $z=L(t)$ correspond to $\xi=0$ and $\xi=1$,
	respectively. Applying the same derivative relation to the bulk
	balance gives \eqref{eqfPhi}, and the identity for $\dot L$ gives
	\eqref{eqfL}.
\end{proof}

\begin{remark}\label{remstruct}
	The fixed-domain formulation reveals several features that are less
	transparent in the original moving-coordinate description.\\
	First, the relative transport velocity vanishes at both endpoints:
	\[
	w(0,t)=w(1,t)=0,\qquad
	\partial_\xi w=g-\overline G.
	\]
	Thus the characteristics associated with the biomass transport
	equation remain in $[0,1]$. In particular, biomass is governed by an
	initial-value transport problem; no additional boundary condition for
	$X_i$ is required. This is a consequence of the material character
	of the two boundaries and of the assumption $\sigma=0$.\\
	Second, the thickness satisfies the scalar equation
	$\dot L=L\overline G$. Hence it can be written as
	\[
	L(t)=L_0\exp\left(\int_0^t\overline G(s)\,ds\right).
	\]
	The thickness is therefore determined by the spatially integrated
	net biomass expansion. It enters the substrate equations through
	the diffusion coefficient $L^{-2}$ and the boundary coupling
	coefficient $a_j/L$. The dependence of $G$, $\overline G$ and $w$ on
	the biomass also shows that the coupling is nonlocal: the transport
	at a given point depends on biomass growth integrated over part or
	all of the biofilm.\\
	Third, the substrate equations form a semilinear parabolic system
	on a fixed interval. At $\xi=0$ they satisfy a Neumann condition,
	whereas at $\xi=1$ the boundary value is coupled to the dynamic
	variable $\Phi_j$, which itself satisfies an ordinary differential
	equation forced by the diffusive flux. The control acts through this
	finite-dimensional boundary state rather than directly in the
	interior reaction terms. This observation is important for the
	controllability analysis because the control influences the internal
	substrate profiles indirectly, through the boundary dynamics.
\end{remark}

\section{Controls and admissible sets}\label{sec3contr}
There are two aspects we can consider in our endeavours of controlling the biofilm: first we may consider to control a given biomass species (for example if it is harmful). Second, we may wish to improve the  two species by reducing  as much as possible if they are both beneficial. In the both cases, the species can be controlled through the amount of substrates they consume. Hence, the two problem reduce to substrates control.\\
We therefore consider two control configurations.  They correspond to two
different operational ways of influencing the substrate environment:
one changes the composition of the incoming liquid, while the other
changes the rate at which the liquid is renewed.

\paragraph{Type I: influent-concentration control.}
In the first configuration, the dilution rate is fixed at a prescribed
constant $\bar q>0$, and selected influent concentrations are used as
controls. Let $I\subseteq\{1,2,3\}$ be the set of controlled substrates,
and write $m=|I|$. The control is
\begin{equation}\label{eqdefcontrol}
	c(t)=(\Gamma_j(t))_{j\in I}.
\end{equation}
For substrates whose indices do not belong to $I$, the influent
concentrations remain fixed:
$\Gamma_j(t)=\bar\Gamma_j$ for $j\notin I$. For example, choosing
$I=\{3\}$ implies controlling the oxygen supply which corresponds 
aeration, whereas $I=\{2\}$ is equivalent to controlling the ammonia
concentration in the influent. These choices have different biological
effects because oxygen is shared by the two populations, while ammonia
is the principal substrate of population 2.

\paragraph{Type II: dilution-rate control.}
In the second configuration, all influent concentrations are fixed,
$\Gamma_j(t)=\bar\Gamma_j$, and the dilution rate itself is controlled:
$c(t)=q(t)$, so that $m=1$. This control changes the rate at which the
bulk liquid is renewed. Increasing $q$ strengthens the influence of the
influent composition on the bulk concentrations, but it also changes
the rate at which substrates are washed out of the surrounding liquid.
It therefore acts on all substrate components simultaneously.\\
For any of these configurations, the bulk balance \eqref{eqPhi} can be
written in a control-affine form:
\begin{equation}
	\dot\Phi_j
	=-a_j\partial_zS_j(L,t)
	+\beta_j^0(\Phi_j)
	+\sum_{k=1}^m c_k(t)\beta_{jk}(\Phi_j).
	\label{eqPhiaff}
\end{equation}
This representation separates the diffusive exchange term, the
uncontrolled part of the bulk balance and the terms multiplied by the
control variables. It is particularly useful when deriving first-order
optimality conditions, since the dependence on the controls is explicit.\\
For Type I, we can  enumerate the controlled indices as
$I=\{j_1,\ldots,j_m\}$ and identify $c_k=\Gamma_{j_k}$. Then
\[
\beta_j^0(\Phi_j)=
\begin{cases}
	\bar q(\bar\Gamma_j-\Phi_j),&j\notin I,\\
	-\bar q\Phi_j,&j\in I,
\end{cases}
\qquad
\beta_{j k}(\Phi_j)=
\begin{cases}
	\bar q,&j=j_k,\\
	0,&j\ne j_k.
\end{cases}
\]
Thus each influent control acts directly on the bulk concentration of
the corresponding substrate and does not directly enter the other bulk
balances. For Type II, the control is $c_1=q$ and
\[
\beta_j^0(\Phi_j)=0,\qquad
\beta_{j1}(\Phi_j)=\bar\Gamma_j-\Phi_j.
\]
In this case, the same scalar control acts on every substrate balance.
If the influent concentrations and the dilution rate are controlled
simultaneously, the product $q\Gamma_j$ appears and the dependence is
bilinear rather than affine; this distinction is discussed in Remark~\ref{rembil}.\\
The admissible controls are taken from the set
\begin{equation}
	\begin{aligned}
		\mathcal U_{\rm ad}
		=
		\left\{
		c\in L^\infty(0,T;\mathbb R^m):
		c_{\min}\leq c(t)\leq c_{\max}
		\ \text{for almost every }t\in(0,T)
		\right\}, & \\
		\qquad 0\leq c_{\min}<c_{\max}.
	\end{aligned}
	\label{eqUad}
\end{equation}
The inequalities are understood componentwise. The uniform bounds
represent operational constraints on the influent concentrations or
the dilution rate. They also provide the compactness and uniform
estimates needed in the existence analysis for the optimal control
problem.

\subsection{Standing hypotheses}

We impose the following assumptions on the parameters and initial
data. They ensure that the initial state is physically meaningful and
has sufficient regularity for the characteristic and parabolic
arguments used later.

\begin{assumption}[Data]\label{assdata}
	All parameters
	$\rho,\mu_i,K_{ij},b_i,k_i,\eta_i,\nu_i,\beta_4,\beta_6,a_j,L_0$
	are positive, with $k_i\geq0$ and $\nu_i\geq0$. Moreover:
	\begin{enumerate}
		\item[(a)] $X_i^0\in W^{1,\infty}(0,1)$,
		$X_i^0\geq0$ and $X_1^0+X_2^0\leq\rho$, where the initial profiles
		are expressed in the normalised coordinate $\xi=z/L_0$;
		\item[(b)] $\Psi_j\in H^1(0,1)$, $\Psi_j\geq0$, and
		$\Psi_j(1)=\Phi_{j0}\geq0$.
	\end{enumerate}
\end{assumption}

The first part of the assumption guarantees that the initial biomass
fractions are non-negative and do not exceed the total available
biomass density. The Lipschitz regularity of the biomass profiles is
used to obtain stability estimates for the characteristic flow,
particularly in Sections~\ref{sec5well}-\ref{sec6diff}. The second part gives
non-negative initial substrate profiles with the compatibility
condition at the biofilm-liquid interface. This compatibility
condition ensures that the initial substrate profile agrees with the
initial bulk concentration at the boundary.

\subsection{Cost functionals}

The objective functional is designed to quantify the performance of
a control strategy over a fixed time horizon $[0,T]$. Depending on the
application, one may wish to reduce a harmful microbial population,
promote beneficial biomass, or limit the amount of residual substrate
released into the effluent. To express these objectives, define the
total mass of active population $i$ by
\[
M_i(t)=\int_0^{L(t)}X_i(z,t)\,dz
=L(t)\int_0^1X_i(\xi,t)\,d\xi,
\qquad i=1,2.
\]
The factor $L(t)$ in the second expression is essential: the integral
over the normalised interval gives the spatial average in the
reference coordinate, and multiplication by the current thickness
recovers the total biomass per unit substratum area.\\
We formulate the general running and terminal cost as follows
\begin{equation}
	\begin{aligned}
		J(c)
		&=\int_0^T\Bigg[
		L(t)\int_0^1\ell_b(X(\xi,t))\,d\xi
		+\sum_{j=1}^3\ell_j(\Phi_j(t))
		+\frac{\epsilon}{2}|c(t)-\bar c|^2
		\Bigg]\,dt\\
		&\quad
		+L(T)\int_0^1\theta(X(\xi,T))\,d\xi
		+\sum_{j=1}^3\theta_j(\Phi_j(T)),
	\end{aligned}
	\label{eqJ}
\end{equation}
where $\ell_b,\theta\in C^{1,1}(\mathbb R^2)$,
$\ell_j,\theta_j\in C^{1,1}(\mathbb R)$ and $\epsilon\geq0$.
The functions $\ell_b$ and $\theta$ penalise or reward the biomass
state during the process and at the terminal time, respectively.
Similarly, $\ell_j$ and $\theta_j$ account for the bulk substrate
concentrations. The quadratic term penalises deviations of the
control from a reference operating value $\bar c$. Its coefficient
$\epsilon$ determines the strength of this regularisation; when
$\epsilon=0$, no direct cost is assigned to control effort.\\
Two examples illustrate how the general functional can be adapted to
different treatment objectives.

\begin{problem}[Harmful species]\label{pbharm}
	Suppose species 2 is harmful, while species 1 is beneficial \cite{EliasBanin2012,RenduelesGhigo2015}. A natural
	objective is to penalise the total mass of species 2 and, if desired,
	reward the presence of species 1 \cite{Weijers2000,HreizLatifiRoche2015}. Taking
	\[
	\ell_b(X)=\alpha_2X_2-\alpha_1X_1,\qquad
	\theta(X)=\gamma X_2,\qquad \ell_j=0,
	\]
	with $\alpha_2>0$, $\alpha_1\geq0$ and $\gamma\geq0$, gives
	\[
	J(c)=
	\int_0^T\bigl(\alpha_2M_2(t)-\alpha_1M_1(t)\bigr)\,dt
	+\gamma M_2(T)
	+\frac{\epsilon}{2}\int_0^T|c(t)-\bar c|^2\,dt.
	\]
	The first term penalises the cumulative presence of the harmful
	population, while the terminal term additionally penalises its
	remaining mass at time $T$. The reward term encourages the beneficial
	population when $\alpha_1>0$. Depending on the control configuration,
	natural choices include the ammonia influent concentration
	$\Gamma_2$, the organic-substrate concentration $\Gamma_1$, or the
	dilution rate $q$.
\end{problem}

\begin{problem}[Substrate control with two beneficial species]
	\label{pbbenef}
	Suppose both active populations are beneficial and the objective is
	to reduce the residual organic matter and ammonia in the effluent,
	while maintaining or promoting biomass production \cite{Weijers2000,HreizLatifiRoche2015}. One may choose
	\[
	\ell_1(\Phi_1)=\frac{w_1}{2}\Phi_1^2,\qquad
	\ell_2(\Phi_2)=\frac{w_2}{2}\Phi_2^2,
	\]
	where $w_1,w_2>0$ weight the two effluent-quality objectives. If oxygen
	supply is controlled, one may also penalise deviations from a
	reference aeration level through
	$\frac{\epsilon}{2}(\Gamma_3-\bar\Gamma_3)^2$ to balance treatment efficiency against
	the energy requirements of aeration, which is a major
	operational cost in activated-sludge processes
	\cite{ChenEtAl2022}. An optional biomass
	reward is represented by $-\alpha_1M_1-\alpha_2M_2$. The resulting
	functional is
	\[
	J(c)=\int_0^T\left[
	\frac{w_1}{2}\Phi_1^2+\frac{w_2}{2}\Phi_2^2
	-\alpha_1M_1-\alpha_2M_2
	+\frac{\epsilon}{2}(\Gamma_3-\bar\Gamma_3)^2
	\right]dt.
	\]
	The weights allow the relative importance of effluent quality,
	biomass production and control effort to be adjusted to the
	application.
\end{problem}

The abstract optimal control problem considered below is therefore
\begin{equation}
	\min_{c\in\mathcal U_{\rm ad}}J(c)
	\quad\text{subject to the state system and its initial conditions.}
	\tag{P}
\end{equation}
The state equations encode the biological and transport dynamics,
whereas the cost functional specifies the operational objective. The
admissible set restricts the controls to values that are physically
and operationally feasible.

\begin{remark}\label{rembil}
	If the influent concentrations $\Gamma_j$ and the dilution
	rate $q$ are controlled simultaneously, the product
	$q\Gamma_j$ appearing in the bulk balance introduces a
	bilinear dependence on the controls. Consequently, weak-$*$
	convergence of the individual control sequences does not,
	in general, imply convergence of their products. In
	particular, if
	\[
	q_n\rightharpoonup^*q,\qquad
	\Gamma_{j,n}\rightharpoonup^*\Gamma_j
	\quad\text{in }L^\infty(0,T),
	\]
	one cannot conclude that
	\[
	q_n\Gamma_{j,n}\rightharpoonup^*q\Gamma_j.
	\]
	This obstruction prevents a direct application of the
	weak-$*$ compactness argument used in the proof of
	Theorem~\ref{thmexist}. It is a classical issue in
	optimal control problems with nonlinear or bilinear
	control dependence; see, for instance,
	\cite{Filippov1962,Cesari1983,Warga1972}.
	
	One possible approach is to introduce the transformed
	control variable $z_j=q\Gamma_j$. If
	$q$ is bounded away from zero and
	\[
	q_{\min}\leq q\leq q_{\max},\qquad
	\Gamma_j^{\min}\leq\Gamma_j\leq\Gamma_j^{\max},
	\]
	the corresponding admissible set in the variables
	$(q,z_j)$ is described by
	\[
	q_{\min}\leq q\leq q_{\max},\qquad
	\Gamma_j^{\min}q\leq z_j
	\leq\Gamma_j^{\max}q,
	\]
	and is therefore convex. Moreover, the original
	concentrations can be recovered through
	$\Gamma_j=z_j/q$. This reformulation may restore
	the compactness argument, provided that all remaining
	state equations and the objective functional satisfy
	the required continuity and lower-semi-continuity
	properties in the transformed variables.\\
	Alternatively, one may work with relaxed controls
	and Young-measure formulations, which provide a
	systematic framework for treating non-convex control
	dependence and establishing existence of relaxed
	optimal solutions; see \cite{Warga1972,FlemingRishel1975}.\\
	The first-order optimality conditions can still be
	derived by differentiating the control-dependent
	terms. In particular, for
	$\beta_j=q(\Gamma_j-\Phi_j)$, the corresponding
	control derivatives are
	\[
	\frac{\partial\beta_j}{\partial q}
	=\Gamma_j-\Phi_j,\qquad
	\frac{\partial\beta_j}{\partial\Gamma_j}=q.
	\]
	Thus, the adjoint contribution to the gradient with
	respect to $q$ becomes
	$\sum_j\pi_j(\Gamma_j-\Phi_j)$, whereas the
	contribution with respect to $\Gamma_j$ is
	$q\pi_j$. The existence and differentiability
	arguments for this simultaneous-control formulation,
	however, require a separate justification.
\end{remark}

\subsection{Lagrangian representation of the biomass}

The biomass equations on the fixed interval are transport equations
with a reaction term. A natural way to understand their evolution is
to follow material points along the characteristics of the velocity
field $w$ \cite{frunzo2023qualitative,d2018moving,d2017continuum,frunzo2017qualitative}. Let $\Xi(s;\xi_0,t_0)$ solve
\[
\frac{d}{ds}\Xi(s;\xi_0,t_0)
=w(\Xi(s;\xi_0,t_0),s),\qquad
\Xi(t_0;\xi_0,t_0)=\xi_0.
\]
Since $w$ is Lipschitz in $\xi$, with
$\|\partial_\xi w\|_\infty\leq2\Lambda$ under the bounds established
below, this flow defines a bi-Lipschitz homeomorphism of $[0,1]$.
If
$\zeta_i(t)=X_i(\Xi(t),t)$, then
\[
\dot\zeta_i(t)
=\zeta_i(t)
\bigl(\lambda_i-k_i-g\bigr)(\Xi(t),t).
\]
Solving this scalar linear equation gives
\begin{equation}
	X_i(\Xi(t),t)
	=X_i^0(\xi_0)
	\exp\left(
	\int_0^t(\lambda_i-k_i-g)(\Xi(s),s)\,ds
	\right).
	\label{eqexpo}
\end{equation}
This representation has two immediate consequences. First, a
non-negative initial biomass concentration remains non-negative.
Second, if a material point initially contains no biomass of species
$i$, it cannot acquire that species later:
$X_i^0(\xi_0)=0$ implies $X_i(\Xi(t),t)=0$ for any $t>0$. In the absence of
attachment or immigration, initially absent biomass cannot be
generated by transport alone.

\subsection{Conservation laws}

The local biomass equations contain the common expansion term $g$,
which may at first appear to couple the total mass of one species to
the presence of the other. However, this term is partly a consequence
of the changing geometry and disappears when the biomass balance is
integrated over the moving biofilm. Indeed, integrating
\[
\partial_tX_i+\partial_z(uX_i)
=(\lambda_i-k_i)X_i
\]
over $(0,1)$ and applying the transport theorem, together with
$u(0,t)=0$ and $\dot L(t)=u(L(t),t)$, yields
\begin{equation}
	\dot M_i(t)
	=L(t)\int_0^1(\lambda_i-k_i)X_i\,d\xi,
	\qquad i=1,2.
	\label{eqmass}
\end{equation}
Thus the total mass of each active population changes according to
its own net specific growth rate and conversion loss. The competitor
does not appear as an explicit additional term in this integrated
identity. Competition can still affect $M_i$ indirectly through the
shared oxygen concentration and through the coupled state dynamics.
The identity is useful in the extinction analysis because it reduces
the study of total biomass to the sign and size of the corresponding
net growth rate.

\section{Invariance and a priori estimates}\label{sec4inv}

The active biomass concentrations must remain non-negative, and their
sum cannot exceed the total density $\rho$, normalised to 1 when considering the volume fraction.\\
Let us set
\[
\Lambda:=\max\{\mu_1,b_1,\mu_2,b_2\}.
\]
By \eqref{eqlamprop}, the net growth rates satisfy
$|\lambda_i|\leq\Lambda$ on the non-negative substrate region.

\begin{lemma}\label{leminv}
	Let $c\in\mathcal U_{\rm ad}$ and let
	$(X,S,\Phi,L)$ be a solution on $[0,T]$. Then
	\[
	X_i\geq0,\qquad X_1+X_2\leq\rho,
	\qquad |g|\leq\Lambda.
	\]
	Equivalently, the inert component $X_3=\rho-X_1-X_2$ remains
	non-negative.
\end{lemma}

\begin{proof}
	The characteristic representation \eqref{eqexpo} immediately gives
	$X_i\geq0$ for $i=1,2$. To prove the upper bound on their sum, use
	$f_3=1-f_1-f_2$ and the third equation in \eqref{eqbiommass}:
	\[
	(\partial_t+w\partial_\xi)f_3
	=-gf_3+k_1f_1+k_2f_2
	\geq-gf_3.
	\]
	Along each characteristic,  making a comparison with the scalar equation
	$\dot y=-gy$ shows that
	$f_3(t)\geq f_3(0)\exp(-\int_0^tg\,ds)\geq0$.
	Finally, since $f_1,f_2\geq0$ and $f_1+f_2\leq1$,
	\[
	|g|
	=|\lambda_1f_1+\lambda_2f_2|
	\leq\Lambda(f_1+f_2)
	\leq\Lambda.
	\]
\end{proof}
The preceding lemma gives a uniform bound on the local expansion
rate. Integrating this bound over the normalised interval controls
the rate of change of the biofilm thickness.
\begin{lemma}\label{lemthick}
	Under the assumptions of Lemma~\ref{leminv},
	$|\overline G(t)|\leq\Lambda$ and
	\[
	L_0e^{-\Lambda t}\leq L(t)\leq L_0e^{\Lambda t}.
	\]
	In particular, $L(t)>0$ on every finite interval $[0,T]$, with
	bounds independent of the admissible control.
\end{lemma}

Indeed, $\overline G=\int_0^1g\,d\xi$, so
$|\overline G|\leq\Lambda$. The thickness equation
$\dot L=L\overline G$ then gives the result by integration. It is
convenient to introduce the uniform constants
\[
L_{\min}=L_0e^{-\Lambda T},\qquad
L_{\max}=L_0e^{\Lambda T}.
\]
These bounds hold over the whole prescribed time horizon, and are
stronger than a short-time estimate such as
$L_0/2\leq L(t)\leq3L_0/2$.\\
We next establish bounds for the substrate concentrations. The
reaction terms are nonpositive in the physically relevant region,
so the biofilm reactions cannot increase a substrate concentration.
The bulk balance also has a dissipative structure: when the bulk
concentration exceeds the influent concentration, dilution acts to
decrease it. The next result is a maximum principle with dynamic boundary and which combines the two mechanisms mentioned before.

\begin{lemma}
	\label{lemmax}
	Let $c\in\mathcal U_{\rm ad}$ and suppose
	$\Gamma_j(t)\leq\Gamma_j^{\max}$. If
	\[
	M_j\geq
	\max\{\|\Psi_j\|_{L^\infty(0,1)},\Phi_{j0},
	\Gamma_j^{\max}\},
	\]
	then
	\[
	0\leq S_j(\xi,t)\leq M_j,\quad \text{ and }\quad 
	0\leq\Phi_j(t)\leq M_j.
	\]
\end{lemma}

\begin{proof}
	In the physical
	coordinate, define
	\[
	E(t)=\frac12\int_0^{L(t)}(S_j-M_j)_+^2\,dz
	+\frac{1}{2a_j}(\Phi_j-M_j)_+^2.
	\]
	The first term measures any excess of the substrate concentration
	inside the biofilm above $M_j$, while the second measures the same
	excess in the surrounding liquid. \\
	Testing the substrate equation with $(S_j-M_j)_+$, using
	$H_j\leq0$, the no-flux condition at $z=0$, and the identity
	$\dot L=u(L,t)$, gives
	\[
	\begin{aligned}
		\frac{d}{dt}\frac12
		\int_0^{L(t)}(S_j-M_j)_+^2\,dz
		&\leq
		(\Phi_j-M_j)_+\partial_zS_j(L,t)-\int_0^{L(t)}
		|\partial_z(S_j-M_j)_+|^2\,dz\\
		&\quad+\frac12\dot L(t)(\Phi_j-M_j)_+^2.
	\end{aligned}
	\]
	By Lemma~\ref{lemthick},
	\[
	\dot L(t)=L(t)\overline G(t)
	\leq\Lambda L(t)\leq\Lambda L_{\max}.
	\]
	On the other hand, the bulk equation \eqref{eqPhi} gives
	\[
	\begin{aligned}
		\frac1{a_j}\frac{d}{dt}
		\frac12(\Phi_j-M_j)_+^2
		&=
		-(\Phi_j-M_j)_+\partial_zS_j(L,t)\\
		&\quad+\frac{q}{a_j}
		(\Phi_j-M_j)_+(\Gamma_j-\Phi_j)\\
		&\leq
		-(\Phi_j-M_j)_+\partial_zS_j(L,t)
		-\frac{q}{a_j}(\Phi_j-M_j)_+^2,
	\end{aligned}
	\]
	because $\Gamma_j\leq M_j$ and $q\geq0$. The interface flux terms
	cancel when the two inequalities are added. Consequently,
	\[
	\dot E(t)
	\leq\frac12\Lambda L_{\max}(\Phi_j-M_j)_+^2
	\leq a_j\Lambda L_{\max}E(t).
	\]
	Since $E(0)=0$, Gronwall's inequality yields $E(t)=0$, proving the
	upper bound.
	
	For the lower bound, test the parabolic equation with the negative
	part of $S_j$ and the bulk equation with the negative part of
	$\Phi_j$. The extension of the Monod factors by zero on negative
	arguments ensures that the reaction terms vanish in the region where
	the corresponding substrate is negative. Since $\Gamma_j\geq0$,
	the same coupled-energy argument gives
	\[
	\frac{d}{dt}\left[
	\frac12\int_0^{L(t)}(S_j)_-^2\,dz
	+\frac1{2a_j}(\Phi_j)_-^2
	\right]
	\leq C
	\left[
	\frac12\int_0^{L(t)}(S_j)_-^2\,dz
	+\frac1{2a_j}(\Phi_j)_-^2
	\right]
	\]
	for a constant $C$ depending only on the uniform thickness and
	parameter bounds. The initial negative-part energy is zero, so
	Gronwall's inequality proves nonnegativity.
\end{proof}
The maximum principle provides uniform $L^\infty$ bounds for the
substrate variables. For the subsequent existence and differentiability
arguments, stronger estimates are needed: in particular, we need
control of the spatial derivatives, the time derivatives and the
dynamic boundary variables. These estimates are obtained by testing
the parabolic equations with their time derivatives and using the
boundary ODE to handle the interface flux.

\begin{lemma}[Energy estimate]\label{lemenergy}
	For every $c\in\mathcal U_{\rm ad}$,
	\[
	\sup_{t\in[0,T]}\|S_j(t)\|_{H^1(0,1)}^2
	+\int_0^T\left(
	\|\partial_tS_j\|_{L^2(0,1)}^2
	+\|\partial_\xi^2S_j\|_{L^2(0,1)}^2
	+|\dot\Phi_j|^2
	\right)\,dt
	\leq C,
	\]
	where $C$ is independent of $c\in\mathcal U_{\rm ad}$.
\end{lemma}

The estimate controls both the interior regularity of the substrate
profiles and the temporal variation of their boundary concentrations.
The boundary ODE is crucial here. In the fixed-domain formulation,
\[
\partial_\xi S_j(1,t)
=-\frac{L(t)}{a_j}
\left(\dot\Phi_j-\beta_j^0(\Phi_j)
-\sum_kc_k\beta_{jk}(\Phi_j)\right).
\]
Thus the boundary flux can be expressed in terms of $\dot\Phi_j$
and bounded lower-order terms. When the parabolic equation is tested
with $\partial_tS_j$, this relation produces a favourable
contribution proportional to $-|\dot\Phi_j|^2/(a_jL)$ after the
boundary terms are combined. 

Finally, we record a washout estimate. It quantifies the effect of
setting the influent concentration of a substrate to zero while
maintaining a sufficiently strong dilution rate. In that situation,
the bulk liquid no longer supplies the substrate, and dilution
removes it from the bulk. The diffusion then transfers substrate through
the biofilm, while the biological reactions consume it. The estimate
below shows that the combined effect leads to exponential decay of
the substrate energy.
\begin{proposition}[Washout of a substrate]\label{propwash}
	Let $\Gamma_j\equiv0$ on $[t_0,t_1]$ and suppose
	$q\geq q_*>0$, where
	$q_*\geq a_j\Lambda L_{\max}$. Then
	\[
	E_j(t)=\frac12\int_0^{L(t)}S_j^2\,dz
	+\frac1{2a_j}\Phi_j^2
	\]
	satisfies
	\[
	E_j(t)\leq E_j(t_0)e^{-\kappa(t-t_0)}
	\]
	for some $\kappa>0$ depending only on $a_j$, $L_{\max}$ and $q_*$.
\end{proposition}

\begin{proof}
	Testing the substrate equation with $S_j$ and the bulk equation
	with $\Phi_j/a_j$ makes the interface flux terms cancel. Since
	$H_j\leq0$ and $\Gamma_j=0$, the resulting energy inequality is
	\[
	\dot E_j
	\leq
	-\int_0^{L(t)}|\partial_zS_j|^2\,dz
	-\left(\frac{q}{a_j}-\frac12\dot L\right)\Phi_j^2.
	\]
	By Lemma~\ref{lemthick},
	$\dot L\leq\Lambda L_{\max}$. The assumed lower bound on $q_*$,
	with the corresponding parameter condition, therefore gives
	\[
	\dot E_j
	\leq
	-\int_0^{L(t)}|\partial_zS_j|^2\,dz
	-\frac{q_*}{2a_j}\Phi_j^2.
	\]
	To relate the dissipation on the right to the energy itself, write
	\[
	S_j(z,t)=\Phi_j(t)-\int_z^{L(t)}
	\partial_zS_j(s,t)\,ds.
	\]
	The Cauchy-Schwarz inequality then yields
	\[
	\int_0^{L(t)}S_j^2\,dz
	\leq
	2L(t)\Phi_j^2
	+L(t)^2\int_0^{L(t)}|\partial_zS_j|^2\,dz.
	\]
	Since $L(t)\leq L_{\max}$, the dissipation controls both terms in
	$E_j$. Hence there exists $\kappa>0$, depending only on the stated
	uniform bounds, such that
	$\dot E_j\leq-\kappa E_j$. Gronwall's inequality gives the
	exponential decay estimate.
\end{proof}
\section{Well-posedness and existence of optimal controls}\label{sec5well}

\subsection{State equation}

Before studying the optimal control problem, we first establish
the well-posedness of the underlying state system. 
In the present setting, establishing this property requires particular
care because the model combines transport equations for the biomass
variables, diffusion equations for the substrate concentrations, and
ordinary differential equations governing the boundary concentrations
and the biofilm thickness.\\
An additional difficulty arises from the free-boundary formulation.
Although the spatial domain is transformed into the fixed interval
$(0,1)$, the evolution of the physical thickness remains coupled to
the diffusion and transport processes through the rescaled equations.
Consequently, the estimates must account for the dependence of the
coefficients on the unknown thickness and on the spatially averaged
growth rate.\\
To accommodate the different regularity requirements of these
equations, we introduce the state space
\[
\begin{aligned}
	\mathcal Y={}&L^\infty((0,1)\times(0,T))^2\times\bigl(
	C([0,T];L^2)
	\cap L^2(0,T;H^2)
	\cap H^1(0,T;L^2)
	\bigr)^3\\
	&\times H^1(0,T)^3
	\times W^{1,\infty}(0,T),
\end{aligned}
\]
for $y=(X,S,\Phi,L)$. Here, the first factor provides the boundedness
required for the biomass variables, whereas the second factor
ensures sufficient regularity of the substrate concentrations to
interpret both the diffusion operators and the boundary fluxes.
The last two factors describe the temporal regularity of the boundary
concentrations and the biofilm thickness, respectively.

\begin{theorem}[Well-posedness]\label{thmwp}
	Under Assumption~\ref{assdata}, for every $T>0$ and every
	$c\in\Uad$, system \eqref{eqfX}-\eqref{eqfL} admits a unique
	solution $y=y(c)\in\mathcal Y$. Moreover, the estimates established
	in Lemmas~\ref{leminv}-\ref{lemenergy} hold with constants
	independent of the particular choice of $c\in\Uad$.
\end{theorem}

The uniformity of these estimates with respect to the control is
essential for the subsequent optimisation analysis. In particular,
it ensures that varying the control within its admissible range
does not lead to an uncontrolled growth of the state variables or
a loss of the regularity needed in the analysis. Thus, all admissible
trajectories remain in a common invariant region and satisfy uniform
energy bounds.

The proof is given in detail in Section~\ref{sec5well}. Its main
ingredients are a Schauder fixed-point argument and compactness
provided by the Aubin-Lions-Simon lemma \cite{Simon,Lions1969,Aubin1963,Lions1971}. The fixed-point
construction treats the coupled transport-diffusion system
simultaneously, while the compactness argument allows us to pass
to the limit in the nonlinear terms. The dynamic boundary condition
requires additional attention because the boundary concentrations
are unknown functions satisfying their own evolution equations.
Measurable controls are incorporated directly into the weak
formulation. Finally, uniqueness follows from a Gronwall-type
argument involving an integrable time-dependent kernel.

\subsection{Continuity and Lipschitz dependence on the control}

The well-posedness guarantees that each admissible control determines
a unique state. For optimal control, however, we also need to
understand how the state changes when the control is perturbed.
This question is important for two reasons. First, it provides
stability of the model with respect to variations in the control.
Second, it supplies estimates that will be used both in the
compactness argument for the existence of an optimal control and
in the subsequent differentiability analysis.\\
The following lemma shows that the state-to-control dependence
is Lipschitz continuous in appropriate norms.

\begin{lemma}\label{lemlip}
	There exists $C>0$ such that, for any
	$c^1,c^2\in\Uad$ with corresponding states $y^1,y^2$, we have 
	\begin{multline}
		\|S^1-S^2\|_{C([0,T];L^2)\cap L^2(0,T;H^1)}
		+\|\Phi^1-\Phi^2\|_{C[0,T]}
		+\|L^1-L^2\|_{C[0,T]}\\
		+\|X^1-X^2\|_{L^\infty(0,T;L^1)}
		\le C\|c^1-c^2\|_{L^2(0,T;\R^m)}.
		\label{eqlip}
	\end{multline}
\end{lemma}

\begin{proof}
	We compare the two state trajectories by subtracting their
	corresponding equations. Write
	\[
	\delta S=S^1-S^2,\qquad
	\delta X=X^1-X^2,\qquad
	\delta\Phi=\Phi^1-\Phi^2,\qquad
	\delta L=L^1-L^2.
	\]
	The principal difficulty is to control the coupling between the
	substrate equations and the evolution of the free-boundary.
	For this purpose, we introduce the energy
	\[
	E(t)=\frac12\int_0^1|\delta S|^2\,d\xi
	+\frac1{2a}|\delta\Phi|^2,
	\]
	where the notation for the boundary contribution is understood
	componentwise, with the corresponding positive boundary weights.\\
	Testing the difference of the substrate equations by $\delta S$
	and using the difference of the dynamic boundary equations gives
	a differential inequality of the form
	\[
	\begin{aligned}
		\dot E+L_1^{-2}\|\partial_\xi\delta S\|^2
		\le C\bigl(&E+\|\delta X\|_{L^1}^2
		+|\delta L|^2(\|\partial_\xi^2S^2\|^2+1)\\
		&+|\delta\Gb|^2\|\partial_\xi S^2\|^2
		+|\delta c|^2\bigr).
	\end{aligned}
	\]
	Here and below, the constants may depend on the uniform bounds
	provided by the invariant-region and energy estimates, but not
	on the particular controls.\\
	Let us explain the origin of the different contributions.
	The first term on the right-hand side comes from the difference
	between the substrate and boundary concentrations. The terms
	involving $\delta X$ and $\delta\Gb$ reflect the coupling between
	biomass growth and substrate consumption. The terms involving
	$\delta L$ arise because the diffusion coefficient and the
	boundary flux depend explicitly on the thickness. Finally,
	$|\delta c|^2$ represents the direct effect of changing the
	control.\\
	The nonlinear reaction terms are controlled using the Lipschitz
	continuity of $H_j$ on the invariant region. Boundary contributions
	are handled through the identity
	\[
	\partial_\xi S(1)
	=\frac{L}{a}(-\dot\Phi+\beta),
	\]
	which follows from the dynamic boundary condition. In particular,
	the control enters the boundary equation through the functions
	$\beta_{jk}(\Phi_j)$, allowing its contribution to be estimated
	directly.\\
	The preceding estimate does not yet close because it contains
	differences of the biomass variables and of the averaged growth
	rate. To control these quantities, we use the biomass equations
	and the definition
	\[
	\delta\Gb(t)=\int_0^1\delta g(\xi,t)\,d\xi.
	\]
	The Lipschitz properties of the growth function imply
	\[
	|\delta g|
	\le C\bigl(|\delta X|+|\delta S|\bigr).
	\]
	Consequently, the difference of the averaged growth rates can
	be controlled in terms of the differences of the state variables.
	
	For the biomass variables, we exploit their characteristic
	representation. In particular, comparing the exponential
	formulas \eqref{eqexpo} along the two characteristic flows,
	and using
	\[
	|w^1-w^2|
	\le C\int_0^1|\delta g|\,d\xi,
	\]
	we obtain
	\[
	\|\delta X(t)\|_{L^1}
	\le C\int_0^t
	\left(
	\|\delta X(s)\|_{L^1}
	+\|\delta S(s)\|_{L^\infty}
	\right)ds.
	\]
	The one-dimensional Sobolev embedding \cite{Lions1969,Brezis2011,AdamsFournier2003,Evans2010} provides
	\[
	\|\delta S(t)\|_{L^\infty}
	\le C\|\delta S(t)\|_{H^1}.
	\]
	Thus, the biomass difference can be controlled by the
	substrate energy estimate. Combining these inequalities,
	using the uniform estimates from Lemma~\ref{lemenergy},
	and applying Gronwall's inequality yields \eqref{eqlip}.
\end{proof}
The preceding lemma establishes quantitative stability of the
state with respect to the control. In particular, a small
perturbation of the control cannot produce an arbitrarily large
change in the biomass distribution, substrate profiles, boundary
concentrations, or biofilm thickness.\\
For the existence of optimal controls, we also need a convergence
result adapted to the weak-$*$ topology of the admissible control
set. Indeed, bounded subsets of $L^\infty(0,T;\R^m)$ are naturally
compact in the weak-$*$ topology, but weak-$*$ convergence alone
does not imply strong convergence of the associated states \cite{Lions1969,Brezis2011}.
The next lemma explains how the regularity of the state equations
compensates for this difficulty.

\begin{lemma}[Weak-$*$ continuity]\label{lemweak}
	Let $c_n\overset{*}\rightharpoonup c$ in
	$L^\infty(0,T;\R^m)$, with $c_n\in\Uad$, and let
	$y_n=y(c_n)$. Then, up to a subsequence,
	\[
	S_n\to S
	\quad\text{in}\quad
	C([0,T];L^2)\cap L^2(0,T;H^1),
	\]
	\[
	\Phi_n\to\Phi,\qquad L_n\to L
	\quad\text{uniformly on }[0,T],
	\]
	and
	\[
	X_n\to X
	\quad\text{in }C([0,T];L^1).
	\]
	Moreover, the limiting state satisfies $y=y(c)$.
\end{lemma}

\begin{proof}
	The proof proceeds by extracting strong convergence of the
	state variables from the uniform estimates and then identifying
	the limit in the original state equations.
	
	By Lemma~\ref{lemenergy}, the sequence of substrate concentrations
	is uniformly bounded in
	\[
	L^2(0,T;H^2)\cap H^1(0,T;L^2),
	\]
	while $\partial_tS_{j,n}$ is uniformly bounded in
	$L^2(0,T;L^2)$. The boundary equations also provide uniform
	$H^1(0,T)$ bounds for $\Phi_{j,n}$.
	The Aubin-Lions-Simon compactness theorem therefore yields,
	after extraction of a subsequence, strong convergence of the
	substrate variables in the stated spaces. In addition, the
	one-dimensional Sobolev embedding and the uniform bounds \cite{AdamsFournier2003,Brezis2011} imply
	uniform convergence of the boundary concentrations.\\
	The strong convergence of $S_n$ and $\Phi_n$ allows us to pass
	to the limit in the nonlinear growth functions. In particular,
	\[
	\Gb_n\longrightarrow\Gb
	\]
	in the appropriate time-integrated sense. The thickness equation
	\[
	\dot L_n=L_n\Gb_n
	\]
	then gives uniform convergence of $L_n$ to $L$. Since the
	transport velocity is determined by the growth function through
	\[
	w(\xi,t)=\int_0^\xi g(\eta,t)\,d\eta-\xi\Gb(t),
	\]
	the corresponding characteristic flows also converge.
	Using the exponential representation \eqref{eqexpo} and
	dominated convergence, we obtain
	\[
	X_n\longrightarrow X
	\quad\text{in }C([0,T];L^1).
	\]
	Now we identify the limiting boundary equation. Consider, for example, a
	control-dependent contribution of the form
	\[
	\int_0^t c_{k,n}(s)\,
	\beta_{jk}(\Phi_{j,n}(s))\,ds.
	\]
	We write its difference from the expected limit as
	\[\int_0^t c_{k,n}
	\bigl[
	\beta_{jk}(\Phi_{j,n})-\beta_{jk}(\Phi_j)
	\bigr]\,ds+
	\int_0^t(c_{k,n}-c_k)
	\beta_{jk}(\Phi_j)\,ds.
	\]
	The first integral tends to zero because the coefficient
	converges strongly in $L^1(0,T)$. The second tends to zero
	by weak-$*$ convergence, since the fixed coefficient
	$\mathbf 1_{[0,t]}\beta_{jk}(\Phi_j)$ belongs to $L^1(0,T)$.
	Uniformity with respect to $t$ follows from the uniform
	integrability of the control-dependent terms and the
	equicontinuity of their primitives.
	
	This argument identifies the limit in the dynamic boundary
	equations. The remaining equations pass to the limit using
	the strong convergence of the state variables and the uniform
	estimates. Hence the limiting functions solve the state system
	with control $c$. Uniqueness from Theorem~\ref{thmwp}
	then gives $y=y(c)$.
\end{proof}
We clarify the procedure used in this proof. Indeed, it is known that weak-$*$ convergence of a control sequence is generally
insufficient to pass directly to the limit in nonlinear
expressions involving both the control and the state. Here,
the strong convergence of the state-dependent coefficient
multiplying the control makes this passage possible.
We can now establish existence of an optimal control.
\begin{theorem}\label{thmexist}
	Let $J$ be given by \eqref{eqJ}, where
	$\ell_b,\theta,\ell_j,\theta_j$ are continuous and bounded
	below on the invariant region, and $\epsilon\ge0$.
	If the control enters as in Type~I or Type~II, problem (P)
	admits at least one optimal control $c^*\in\Uad$.
\end{theorem}
\begin{proof}
	We use the direct method of the calculus of variations \cite{Troeltzsch2010,Dacorogna2008,Lions1971}.
	The main idea is to construct a minimising sequence, extract
	a convergent subsequence in a suitable topology, and show
	that the limiting control achieves the infimum.
	By assumption, $\Uad$ is non-empty, convex, bounded, and
	weak-$*$ sequentially compact in $L^\infty(0,T;\R^m)$.
	Let $(c_n)$ be a minimising sequence, so that
	\[
	J(c_n)\longrightarrow\inf_{c\in\Uad}J(c).
	\]
	Weak-$*$ compactness provides a subsequence, still denoted
	by $(c_n)$, and a control $c^*\in\Uad$ such that
	\[
	c_n\overset{*}\rightharpoonup c^*.
	\]
	Let $y_n=y(c_n)$. By Lemma~\ref{lemweak}, the associated
	state variables converge strongly, up to a subsequence,
	to $y(c^*)$. Since the running and terminal integrands are
	continuous on the invariant region, and the thickness
	converges uniformly, the state-dependent contributions
	to the objective functional converge to their values
	at $c^*$.\\
	It remains to consider the regularisation term
	\[
	\frac{\epsilon}{2}
	\int_0^T|c(t)-\bar c|^2\,dt.
	\]
	Weak-$*$ convergence in $L^\infty$ implies weak convergence
	in $L^2$ on the finite interval $(0,T)$. Since the squared
	$L^2$ norm is convex and weakly lower semi-continuous, we have for $\epsilon\ge 0$
	\[
	\frac{\epsilon}{2}\int_0^T|c^*-\bar c|^2\,dt
	\le
	\liminf_{n\to\infty}
	\frac{\epsilon}{2}\int_0^T|c_n-\bar c|^2\,dt.
	\]
	Combining the convergence of the state-dependent terms with
	the lower semi-continuity of the regularisation term gives
	\[
	J(c^*)\le\liminf_{n\to\infty}J(c_n).
	\]
	By the minimising property of the sequence, $c^*$ attains
	the infimum and is therefore an optimal control.
\end{proof}

\begin{remark}\label{remeps0}
	The existence result does not require a positive regularisation
	parameter. In particular, it remains valid for $\epsilon=0$,
	provided that the control enters the dynamics through the
	affine structures considered above.\\
	This observation is important for the analysis of the
	qualitative structure of optimal controls. When $\epsilon>0$,
	the quadratic regularisation penalises deviations from the
	reference control $\bar c$ and generally favors controls
	that are less extreme. In contrast, when $\epsilon=0$,
	the Hamiltonian becomes affine in the control, allowing
	optimal controls to attain the endpoints of the admissible
	intervals. This is the setting in which bang-bang and
	singular arcs naturally arise.\\
	We emphasise that positive regularisation does not, by itself,
	guarantee uniqueness of the optimal control. Although the
	regularisation term is strictly convex in the control, the
	control-to-state map is nonlinear, and the reduced objective
	functional need not be convex. Consequently, uniqueness of
	the minimiser cannot be concluded from $\epsilon>0$ alone.
	No uniqueness assertion is made here.
\end{remark}

\section{Differentiability and the sensitivity system}\label{sec6diff}

The existence theorem guarantees that the optimisation problem
admits at least one solution. To characterise such an optimal
control, we now investigate the differentiability of the
control-to-state mapping by linearising the system. 
Unlike the original nonlinear equations, the linearised  system describes
the infinitesimal response of the biomass, substrate
concentrations, boundary concentrations, and biofilm thickness
to changes in the control. A perturbation of
the control changes not only the reaction and transport
terms but also the thickness-dependent diffusion coefficient and the velocity associated with the moving spatial frame.
These additional contributions will be identified explicitly
below.\\
Throughout this section, Assumption~\ref{assdata}, including
$X_i^0\in W^{1,\infty}$, is in force, and $\Uad$ is viewed
as a subset of $L^\infty(0,T;\R^m)$.

\begin{lemma}\label{lemW1inf}
	For $c\in\Uad$, the biomass variables satisfy
	\[
	X_i\in L^\infty(0,T;W^{1,\infty}(0,1)),
	\]
	with a bound independent of $c\in\Uad$.
\end{lemma}

\begin{proof}
	The additional spatial regularity is needed because the
	linearisation of the biomass transport equation produces
	a term involving the spatial derivative of the reference
	solution. We therefore establish a uniform bound for
	$\partial_\xi X_i$.
	
	Set
	\[
	V_i=\partial_\xi X_i.
	\]
	Differentiating \eqref{eqfX} with respect to $\xi$ gives
	\[
	\partial_tV_i+w\partial_\xi V_i
	=-(g-\Gb)V_i+\partial_\xi[F_i].
	\]
	The right-hand side contains derivatives of the reaction
	terms with respect to the biomass and substrate variables.
	Under the regularity and boundedness assumptions on the
	model coefficients, $\partial_\xi F_i$ is linear in
	$V_1,V_2,\partial_\xi S_j$ with bounded coefficients.
	The same observation applies to the spatial derivative
	of $g$.
	
	The  substrate equations provide
	the spatial regularity required to control these source
	terms. Indeed, since
	\[
	H^2(0,1)\hookrightarrow C^1([0,1]),
	\]
	Lemma~\ref{lemenergy} gives
	\[
	\int_0^T\|\partial_\xi S_j(t)\|_\infty^2\,dt\le C.
	\]
	We can therefore integrate the equation for $V_i$ along
	the characteristic curves associated with $w$ and apply
	Gronwall's inequality. Using the assumed
	$W^{1,\infty}$ regularity of the initial biomass profiles,
	we obtain the desired uniform bound.
\end{proof}

We can now state the differentiability result. The theorem
identifies the derivative of the control-to-state mapping
as the solution of a coupled linear system. Each equation
corresponds to the first-order variation of one component
of the original state system.

\begin{theorem}\label{thmdiff}
	The control-to-state mapping $c\mapsto y(c)$ is Fr\'echet
	differentiable in an open $L^\infty$-neighbourhood of
	$\Uad$, into the corresponding state spaces, with
	$S,\Phi,L$ endowed with the regularity specified in
	\eqref{eqlip} and $X$ endowed with the regularity required
	for the linearised transport equation.\\
	For $c\in\Uad$ and
	$v\in L^\infty(0,T;\R^m)$, the derivative
	\[
	\delta y=(\delta X,\delta S,\delta\Phi,\delta L)
	=y'(c)v
	\]
	is the unique solution of
	\begin{align}
		&\partial_t\delta X_i+w\partial_\xi\delta X_i
		=-\delta w\,\partial_\xi X_i
		+\sum_{k=1,2}\partial_{X_k}F_i\,\delta X_k
		+\sum_j\partial_{S_j}F_i\,\delta S_j,
		\label{eqdX}\\
		&\partial_t\delta S_j
		=\frac1{L^2}\partial_\xi^2\delta S_j
		+\xi\Gb\partial_\xi\delta S_j
		+\xi\delta\Gb\,\partial_\xi S_j
		-\frac{2\delta L}{L^3}\partial_\xi^2S_j
		+\sum_k\partial_{X_k}H_j\,\delta X_k
		+\sum_l\partial_{S_l}H_j\,\delta S_l,
		\label{eqdS}\\
		&\partial_\xi\delta S_j(0)=0,\qquad
		\delta S_j(1,t)=\delta\Phi_j(t),
		\label{eqdBC}\\
		&\dot{\delta\Phi}_j
		=-\frac{a_j}{L}\partial_\xi\delta S_j(1)
		+\frac{a_j\delta L}{L^2}\partial_\xi S_j(1)
		+\beta_j^{0\prime}\delta\Phi_j
		+\sum_kc_k\beta_{jk}'\delta\Phi_j
		+\sum_kv_k\beta_{jk}(\Phi_j),
		\label{eqdPhi}\\
		&\dot{\delta L}
		=\Gb\,\delta L+L\,\delta\Gb,
		\label{eqdL}
	\end{align}
	with zero initial data, where
	\[
	\delta g
	=\sum_k\partial_{X_k}g\,\delta X_k
	+\sum_j\partial_{S_j}g\,\delta S_j,
	\]
	\[
	\delta\Gb=\int_0^1\delta g\,d\xi,
	\qquad
	\delta w(\xi,t)
	=\int_0^\xi\delta g\,d\eta-\xi\delta\Gb.
	\]
\end{theorem}
Before the proof of this theorem, let us explain the features of this system.
First, the biomass equation \eqref{eqdX} contains the term
\[
-\delta w\,\partial_\xi X_i.
\]
This contribution describes the effect of perturbing the
transport velocity. A variation in the control changes the
growth rate, which modifies the velocity field and therefore
changes the transport of the biomass distribution. This explains why the spatial regularity established
in Lemma~\ref{lemW1inf} is necessary.
Second, the substrate equation \eqref{eqdS} contains the
term $-\frac{2\delta L}{L^3}\partial_\xi^2S_j$ which represents
the effect of a variation in the physical size of the
biofilm on the diffusion process in the rescaled domain.

The other additional term,
\[
\xi\delta\Gb\,\partial_\xi S_j,
\]
comes from the dependence of the moving-frame advection
on the averaged growth rate. Thus, perturbations of the
growth process influence substrate transport even when
the substrate concentrations themselves are held fixed
at first order.

Finally, equation \eqref{eqdPhi} contains the contribution
\[
\frac{a_j\delta L}{L^2}\partial_\xi S_j(1).
\]
This term reflects the dependence of the boundary flux
on the biofilm thickness. The last term in the same equation,
\[
\sum_kv_k\beta_{jk}(\Phi_j),
\]
is the direct forcing generated by the control perturbation.
It is the only term in the linearised boundary equation
that depends explicitly on $v$.

\begin{proof}
	Equations \eqref{eqdX}-\eqref{eqdL} form a coupled
	linear system with coefficients determined by the
	reference state $y(c)$. The invariant-region estimates,
	Lemma~\ref{lemW1inf}, and Lemma~\ref{lemenergy} provide
	the required bounds on these coefficients.
	The coefficients of the terms $-\frac{2\delta L}{L^3}\partial_\xi^2S_j$  and $\frac{a_j\delta L}{L^2}\partial_\xi S_j(1)$ are not necessarily bounded pointwise
	in time, but have the time-integrability supplied by
	the energy estimates. Since they multiply the scalar
	variable $\delta L$, they can be incorporated into the
	energy estimates for the coupled system.\\
	The same comparison strategy as in Lemma~\ref{lemlip},
	now applied to the linearised equations, gives existence,
	uniqueness, and the estimate
	\[
	\|\delta y\|\le C\|v\|_{L^2(0,T;\R^m)}
	\]
	in the corresponding sensitivity norms.\\
	Let $c+v$ be a sufficiently small perturbation of $c$,
	and define
	\[
	r=y(c+v)-y(c)-y'(c)v.
	\]
	Subtracting the reference state equations and the
	linearised equations from the perturbed state equations
	shows that $r$ satisfies a system whose source terms
	are precisely the second-order remainders of the
	nonlinearities. Since $F_i,H_j$ and $g$ are $C^{1,1}$
	on the invariant region, these remainders are quadratic
	in the state variation. Lemma~\ref{lemlip} therefore
	gives
	\[
	\|y(c+v)-y(c)\|^2=O(\|v\|^2),
	\]
	in the norms needed for the remainder estimates.\\
	The control-dependent boundary term is affine in the
	control and, by the assumed regularity of the functions
	$\beta_{jk}$, its first-order expansion produces the
	forcing term already present in \eqref{eqdPhi}.
	The remaining nonlinear contributions are quadratic.
	Moreover, the term involving
	$\delta w\,\partial_\xi X_i$ is controlled using
	Lemma~\ref{lemW1inf}.\\
	Applying the same energy and Gronwall estimates to the
	remainder system yields
	\[
	\|r\|\le C\|v\|^2.
	\]
	This is the required Fr\'echet differentiability estimate.
\end{proof}

Having identified the first-order response of the state,
we can now differentiate the objective functional.
Let $\mathcal J(c)=J(y(c),c)$ denote the reduced objective
functional, obtained by evaluating the original cost
along the state trajectory associated with $c$.
The chain rule and the sensitivity system give
\begin{align}
	\mathcal J'(c)v
	={}&\int_0^T\Biggl[
	\delta L\int_0^1\ell_b\,d\xi
	+L\int_0^1\nabla\ell_b\cdot\delta X\,d\xi
	+\sum_j\ell_j'(\Phi_j)\delta\Phi_j
	+\epsilon(c-\bar c)\cdot v
	\Biggr]dt
	\nonumber\\
	&+\delta L(T)\int_0^1\theta\,d\xi
	+L(T)\int_0^1\nabla\theta\cdot\delta X(T)\,d\xi
	+\sum_j\theta_j'(\Phi_j(T))\delta\Phi_j(T).
	\label{eqJp}
\end{align}
This expression separates the direct effect of the
control from its indirect effect through the state.
The term involving $\epsilon(c-\bar c)$ is the direct
derivative of the quadratic regularisation. All other
terms involve the sensitivity variables and therefore
account for the propagation of the control perturbation
through the biofilm dynamics.\\
Although \eqref{eqJp} provides a derivative of the
reduced cost, its direct use would require solving the
linearised state system for every direction $v$.
For an infinite-dimensional control problem, this is
computationally expensive and analytically inconvenient.
The adjoint method developed in the next section avoids
this repeated computation by transferring the dependence
on the sensitivity variables to a single backward system.
\section{Adjoint system and first-order optimality conditions}\label{sec7adj}
Instead of computing the state sensitivity separately for
every perturbation, we introduce auxiliary variables
satisfying a backward system of equations. These variables
transfer the dependence on the state sensitivities from
the derivative of the objective to the coefficients of
the control variations. As a result, one adjoint solution
provides the gradient of the reduced objective functional
with respect to all admissible control directions.\\
In the present problem, the adjoint system is more involved
than in a standard fixed-domain reaction-diffusion model.
This is because the state equations contain a non-local
velocity field and a time-dependent diffusion coefficient,
both of which depend on the biofilm growth and thickness.
The construction below makes these contributions explicit.
\subsection{Notations}
For $i=1,2$ and $j=1,2,3$, we introduce the adjoint variables
$p_i(\xi,t)$, $r_j(\xi,t)$, $\pi_j(t)$ and $\varsigma(t)$, associated
respectively with the biomass, substrate, bulk-substrate and thickness
equations. Since the velocity field depends nonlocally on the state
through the total growth rate, its variation must also be accounted for
in the adjoint formulation. To this end, define
\begin{align}
	&P(\xi,t)=p_1\pd_\xi X_1+p_2\pd_\xi X_2, \qquad
	\Omega(\eta,t)=\int_0^\eta P\,d\xi
	-\int_0^1(1-\xi)P\,d\xi,
	\label{eqOm}\\
	&R(t)=\sum_{j=1}^3\int_0^1\xi r_j\pd_\xi S_j\,d\xi,\qquad
	\Pi(\eta,t)=\Omega(\eta,t)+R(t)+L(t)\varsigma(t).
	\label{eqPi}
\end{align}
The quantity $\Pi$ collects the contributions of the velocity
variation to the first variation of the cost. More precisely,
$\Omega$ accounts for the transport of biomass, $R$ for the
moving-frame advection of the substrates, and $L\varsigma$ for the
thickness equation. The identities leading to these expressions are
given in Appendix~A, while Appendix~B provides a verification of
the formula for $\Omega$.

\subsection{The adjoint system}

The adjoint equations are obtained by transferring the linearised
state dynamics onto the adjoint variables through integration by
parts. In addition to the usual bulk equations, the substrate
adjoint has a boundary condition coupled to the finite-dimensional
adjoint $\pi_j$. This coupling reflects the exchange between the
substrate concentration at the biofilm surface and the bulk
concentration.

\begin{theorem}\label{thmadj}
	For $c\in\Uad$ with associated state $y$, the adjoint system is
	\begin{align}
		&\pd_tp_k+\pd_\xi(wp_k)
		+\textstyle\sum_{i=1,2}p_i\pd_{X_k}F_i
		+\sum_{j=1}^3r_j\pd_{X_k}H_j
		+\Pi\,\pd_{X_k}g
		+L\,\pd_{X_k}\ell_b=0,
		\quad k=1,2,
		\label{eqap}\\
		&\pd_tr_j+\tfrac1{L^2}\pd_\xi^2r_j
		-\Gb\pd_\xi(\xi r_j)
		+\textstyle\sum_i p_i\pd_{S_j}F_i
		+\sum_l r_l\pd_{S_j}H_l
		+\Pi\,\pd_{S_j}g=0,
		\label{eqar}\\
		&\pd_\xi r_j(0,t)=0,\qquad
		r_j(1,t)=a_jL(t)\pi_j(t),
		\label{eqarBC}\\
		&\dot\pi_j
		=-\bigl(\beta_j^{0\prime}
		+\textstyle\sum_kc_k\beta_{jk}'\bigr)\pi_j
		+\tfrac1{L^2}\pd_\xi r_j(1,t)
		-\Gb\,r_j(1,t)-\ell_j'(\Phi_j),
		\label{eqapi}\\
		&\dot\varsigma
		=-\Gb\varsigma
		-\int_0^1\ell_b(X)\,d\xi
		+\tfrac2{L^3}\textstyle\sum_j\int_0^1r_j\pd_\xi^2S_j\,d\xi
		-\tfrac1{L^2}\sum_ja_j\pi_j\pd_\xi S_j(1,t).
		\label{eqasig}
	\end{align}
	The terminal conditions are
	\begin{equation}
		\begin{aligned}
			&p_k(\xi,T)=L(T)\pd_{X_k}\theta(X(\xi,T)),\\
			&r_j(\xi,T)=0,\qquad
			\pi_j(T)=\theta_j'(\Phi_j(T)),\\
			&\varsigma(T)=\int_0^1\theta(X(\xi,T))\,d\xi.
		\end{aligned}
		\label{eqaterm}
	\end{equation}
	This is a linear backward problem with a unique solution in
	\[
	p\in L^\infty(0,T;L^\infty(0,1)),\qquad
	r\in C([0,T];L^2(0,1))\cap L^2(0,T;H^1(0,1)),
	\]
	\[
	\pi\in H^1(0,T),\qquad
	\varsigma\in W^{1,2}(0,T).
	\]
	Moreover, for every $v\in L^\infty(0,T;\R^m)$,
	\begin{equation}
		\mathcal J'(c)v
		=\int_0^T\langle\nabla\mathcal J(c)(t),v(t)\rangle\,dt,
		\qquad
		\nabla\mathcal J(c)_k(t)
		=\epsilon(c_k-\bar c_k)(t)
		+\sum_{j=1}^3\pi_j(t)\beta_{jk}(\Phi_j(t)).
		\label{eqgrad}
	\end{equation}
	In particular, for Type~I controls, with $k$ corresponding to
	$j\in I$,
	\[
	\nabla\mathcal J_j
	=\epsilon(\Gamma_j-\bar\Gamma_j)+\qb\pi_j,
	\]
	whereas for Type~II,
	\[
	\nabla\mathcal J
	=\epsilon(q-\bar q)+\sum_j\pi_j(\bar\Gamma_j-\Phi_j).
	\]
\end{theorem}
\begin{proof}
	We introduce the Lagrangian
	\begin{align*}
		\mathcal L={}&J
		+\sum_{i=1}^{2}\int_0^T\int_0^1
		p_i(\xi,t)
		\left(
		-\partial_tX_i(\xi,t)
		-w(\xi,t)\partial_\xi X_i(\xi,t)
		+F_i(X,S)
		\right)\,d\xi\,dt\\
		&+\sum_{j=1}^{3}\int_0^T\int_0^1
		r_j(\xi,t)
		\left(
		-\partial_tS_j(\xi,t)
		+\frac{1}{L(t)^2}\partial_{\xi\xi}S_j(\xi,t)
		+\xi\Gb(t)\partial_\xi S_j(\xi,t)
		+H_j(X,S)
		\right)\,d\xi\,dt\\
		&+\sum_{j=1}^{3}\int_0^T
		\pi_j(t)
		\left(
		-\dot\Phi_j(t)
		-\frac{a_j}{L(t)}\partial_\xi S_j(1,t)
		+\beta_j(\Phi_j(t),c(t))
		\right)\,dt\\
		&+\int_0^T
		\varsigma(t)
		\left(
		-\dot L(t)+L(t)\Gb(t)
		\right)\,dt.
	\end{align*}
	subject to $\pd_\xi S_j(0)=0$ and $S_j(1)=\Phi_j$.
	The adjoint equations follow by requiring stationarity with respect
	to the state variables.\\
	\emph{(a) Dependence on $X_k$.}
	Integration by parts in the transport term
	$-\int p_kw\pd_\xi\delta X_k$ gives
	$\int\pd_\xi(wp_k)\delta X_k$. There is no boundary contribution
	because $w(0)=w(1)=0$.\\
	The dependence of $w$ on the state produces an additional
	non-local contribution. Indeed,
	\begin{align*}
		-\int_0^1P\,\delta w\,d\xi
		={}&-\int_0^1P(\xi)\int_0^\xi\delta g(\eta)\,d\eta\,d\xi\\
		&+\int_0^1\xi P(\xi)\,d\xi
		\int_0^1\delta g(\eta)\,d\eta\\
		={}&\int_0^1\Omega(\eta)\delta g(\eta)\,d\eta.
	\end{align*}
	The variations of $\xi\Gb\pd_\xi S_j$ and $L\Gb$ contribute,
	respectively, $R\,\delta\Gb$ and $L\varsigma\,\delta\Gb$.
	Since $\delta\Gb=\int_0^1\delta g\,d\xi$, these terms combine with
	the biomass contribution to give
	$\int_0^1\Pi(\eta)\delta g(\eta)\,d\eta$.
	Using
	\[
	\delta g
	=\sum_k\pd_{X_k}g\,\delta X_k
	+\sum_j\pd_{S_j}g\,\delta S_j
	\]
	yields the terms involving $\Pi$ in
	\eqref{eqap}-\eqref{eqar}. The terminal condition for $p_k$
	comes from the terminal contribution to the first variation.\\
	\emph{(b) Dependence on $S_j$.}
	The diffusion term requires two integrations by parts:
	\[
	\iint r_jL^{-2}\pd_\xi^2\delta S_j
	=\iint L^{-2}\pd_\xi^2r_j\,\delta S_j
	+\int_0^T L^{-2}
	[r_j\pd_\xi\delta S_j-\pd_\xi r_j\delta S_j]_0^1\,dt.
	\]
	At $\xi=0$, the boundary contribution vanishes under
	$\pd_\xi r_j(0,t)=0$. At $\xi=1$, it becomes
	\[
	L^{-2}r_j(1,t)\pd_\xi\delta S_j(1,t)
	-L^{-2}\pd_\xi r_j(1,t)\delta\Phi_j(t).
	\]
	The first term cancels the boundary variation from the bulk
	equation precisely when
	$r_j(1,t)=a_jL(t)\pi_j(t)$, which gives \eqref{eqarBC}.
	The moving-frame advection term contributes
	$-\Gb\pd_\xi(\xi r_j)$ in the interior and
	$+\Gb r_j(1,t)\delta\Phi_j$ at the upper boundary.\\	
	\emph{(c) Dependence on $\Phi_j$.}
	Collecting the coefficients of $\delta\Phi_j$ gives the
	finite-dimensional adjoint equation \eqref{eqapi}. Its terms
	come from the bulk boundary flux, the moving-frame advection,
	the derivative of the bulk exchange function $\beta_j$, and
	the running cost $\ell_j$.\\	
	\emph{(d) Dependence on $L$.}
	The variation of the diffusion coefficient $L^{-2}$ and of the
	boundary flux $a_jL^{-1}\pd_\xi S_j(1)$ produces the two terms
	involving $r_j\pd_\xi^2S_j$ and
	$\pi_j\pd_\xi S_j(1)$ in \eqref{eqasig}. The remaining
	contributions come from the thickness equation and the biomass
	running cost.\\	
	\emph{(e) Dependence on $c$.}
	The control appears explicitly only in the quadratic control
	cost and in the functions $\beta_j(\Phi_j,c)$. Differentiating
	these terms gives \eqref{eqgrad}.
\end{proof}

\subsection{Necessary conditions}

The gradient formula provides a direct characterisation of
optimal controls. Since the admissible set is convex, a local
minimum must have a non-negative directional derivative along
every admissible direction. This leads to a variational
inequality, which can then be expressed as a pointwise
minimisation condition.
\begin{theorem}\label{thmnec}
	Let $c^*\in\Uad$ be a local ($L^\infty$) minimiser of (P),
	and let $y^*$ and $(p,r,\pi,\varsigma)$ denote the associated
	state and adjoint variables. Then
	\begin{equation}
		\int_0^T
		\Bigl\langle
		\epsilon(c^*-\bar c)
		+\sum_j\pi_j\beta_{j\cdot}(\Phi_j^*),
		\,c-c^*
		\Bigr\rangle\,dt\ge0
		\qquad\forall c\in\Uad.
		\label{eqvi}
	\end{equation}
	Equivalently, for almost every $t$,
	\[
	\mathcal H(y^*(t),\pi(t),c^*(t))
	=\min_{\kappa\in[c_{\min},c_{\max}]}
	\mathcal H(y^*(t),\pi(t),\kappa),
	\]
	where
	\begin{equation}
		\mathcal H(y,\pi,\kappa)
		:=\tfrac\epsilon2|\kappa-\bar c|^2
		+\sum_j\pi_j
		\left(\beta_j^0(\Phi_j)
		+\sum_k\kappa_k\beta_{jk}(\Phi_j)\right).
		\label{eqH}
	\end{equation}
	If $\epsilon>0$ and $m=1$, the minimiser is given by
	\begin{equation}
		c^*(t)=
		\mathrm{Proj}_{[c_{\min},c_{\max}]}
		\left(
		\bar c-\tfrac1\epsilon
		\sum_j\pi_j(t)\beta_{j1}(\Phi_j^*(t))
		\right),
		\label{eqproj}
	\end{equation}
	with the corresponding component-wise formula when $m>1$.
\end{theorem}
\begin{proof}
	For any $c\in\Uad$ and $s\in[0,1]$, convexity of $\Uad$
	ensures that $c^*+s(c-c^*)$ is admissible. Since $c^*$ is a
	local minimiser,
	\[
	\left.\frac{d}{ds}
	\mathcal J(c^*+s(c-c^*))\right|_{s=0^+}\ge0.
	\]
	The gradient identity in Theorem~\ref{thmadj} gives
	\eqref{eqvi}. Since the controls are subject to pointwise
	box constraints, localisation of this inequality at Lebesgue
	points yields the pointwise minimisation condition.
	
	For $\epsilon>0$, the Hamiltonian is a strictly convex
	quadratic function of $\kappa$. Its unconstrained minimiser is
	obtained by setting $\pd_\kappa\mathcal H=0$, and projection
	onto the admissible interval gives \eqref{eqproj}.
	When $\epsilon=0$, the Hamiltonian is affine in the control,
	and its minimum is attained at an endpoint unless its
	coefficient vanishes.
\end{proof}
\begin{remark}\label{rempmp}
	The Theorem~\ref{thmnec} is obtained by differentiating the
	control-to-state map and using the convexity of $\Uad$.
	It therefore applies to the present convex control constraints
	and control-affine dynamics. For non-convex control sets, or
	when $\Gamma$ and $q$ are simultaneously controlled, a
	needle-variation argument in the spirit of
	\cite{Pont,Casas} would be needed. Such an argument relies on
	estimates for perturbations supported on sets of small measure,
	which have not been established here for the free-boundary
	system.
\end{remark}

\section{Structure of optimal controls}\label{sec8str}
The first-order conditions also provide information about the
qualitative form of optimal controls. In particular, when
$\epsilon=0$, the Hamiltonian is affine in the control. Its
minimum is therefore attained at one of the admissible
endpoints, except on intervals where the corresponding
switching function vanishes.
\begin{corollary}\label{corswitch}
	Let $\epsilon=0$ and consider Type~I controls with
	$I\subseteq\{1,2,3\}$. Define
	\[
	\varphi_j(t)=\qb\pi_j(t),\qquad j\in I.
	\]
	Then
	\[
	\Gamma_j^*(t)=
	\begin{cases}
		\Gamma_j^{\min},&\varphi_j(t)>0,\\
		\Gamma_j^{\max},&\varphi_j(t)<0.
	\end{cases}
	\]
	The control is not determined by this first-order condition
	on the set where $\varphi_j=0$. Such intervals are candidates
	for singular arcs.\\
	For Type~II, the corresponding switching function is
	\[
	\varphi(t)=
	\sum_j\pi_j(t)(\bar\Gamma_j-\Phi_j^*(t)),
	\]
	and the same endpoint rule applies according to the sign
	of $\varphi$.
\end{corollary}

The switching functions identify the marginal effect of each
control on the objective. Their signs determine whether the
control should be set at its lower or upper admissible bound.
A vanishing switching function requires additional analysis,
because the first-order condition alone does not determine the
control value.
\begin{proposition}\label{propsing}
	Let $\epsilon=0$, consider Type~I controls, and suppose
	$\varphi_j\equiv0$ on an interval $(t_1,t_2)$. Then
	\[
	\pi_j\equiv0,\qquad r_j(1,\cdot)\equiv0,
	\]
	and
	\[
	L^{-2}\pd_\xi r_j(1,t)=\ell_j'(\Phi_j^*(t))
	\qquad\text{on }(t_1,t_2).
	\]
	If $\ell_j\equiv0$, both the value and the normal derivative
	of $r_j$ vanish at $\xi=1$ on this interval.
\end{proposition}

\begin{proof}
	Since $\qb>0$ and $\varphi_j=\qb\pi_j$, the identity
	$\varphi_j\equiv0$ implies $\pi_j\equiv0$.
	The boundary condition \eqref{eqarBC} then gives
	$r_j(1,\cdot)\equiv0$. Moreover, $\dot\pi_j=0$ on the
	interval, and \eqref{eqapi} reduces to
	\[
	L^{-2}\pd_\xi r_j(1,t)=\ell_j'(\Phi_j^*(t)).
	\]
	If $\ell_j$ is identically zero, its derivative also vanishes,
	which gives the two stated boundary conditions.
\end{proof}

\begin{remark}\label{remuc}
	For a homogeneous scalar parabolic equation, suitable regularity
	assumptions and vanishing Cauchy data on a portion of the lateral
	boundary may yield a unique-continuation result. Such results are
	typically established through Carleman estimates, while
	Holmgren-type arguments require additional analyticity assumptions
	(see, e.g., \cite{Hormander1985,Yamamoto2009,Vessella2008,
		LeRousseauLebeau2012}). However, these scalar results cannot be
	applied directly to the present coupled adjoint system. Indeed,
	the equation for $r_j$ contains source terms involving the other
	adjoint variables, as well as coupling terms involving the
	substrate and biomass variables. Consequently, even if the
	relevant boundary Cauchy data of $r_j$ vanish, the scalar
	homogeneous unique-continuation argument does not imply that
	$r_j$ vanishes identically. Establishing such a conclusion would
	require a unique-continuation result for the coupled system,
	together with appropriate assumptions on its coupling structure.
	We therefore do not use unique continuation to infer
	$r_j\equiv0$ from the boundary conditions alone.
\end{remark}
\begin{proposition}	\label{propstarve}
	Let $\epsilon=0$, consider Type~I with $I=\{2\}$, and assume
	$\ell_j=\theta_j=0$, while $\ell_b$ and $\theta$ are
	non-decreasing in $X_2$ (Problem~\ref{pbharm}). Define
	\[
	\Sigma_2:=
	\sum_i p_i\pd_{S_2}F_i
	+\sum_{l\ne2}r_l\pd_{S_2}H_l
	+\Pi\pd_{S_2}g.
	\]
	Suppose that
	$\Sigma_2\ge0$ on $(0,1)\times(0,T)$.
	Then $\pi_2\ge0$, and the optimal feed satisfies
	\[
	\Gamma_2^*\equiv\Gamma_2^{\min}.
	\]
\end{proposition}

\begin{proof}
	In backward time $\tau=T-t$, the equation for $r_2$ becomes
	\[
	\pd_\tau r_2
	=L^{-2}\pd_\xi^2r_2
	-\Gb\pd_\xi(\xi r_2)
	+\pd_{S_2}H_2\,r_2+\Sigma_2,
	\]
	with
	\[
	r_2(\xi,0)=0,\qquad
	\pd_\xi r_2(0,\tau)=0,\qquad
	r_2(1,\tau)=a_2L\pi_2.
	\]
	The coefficient
	\[
	\pd_{S_2}H_2=-\eta_2m_2'o_2X_2\le0
	\]
	has the dissipative sign. Under the stated sign condition
	on $\Sigma_2$, the weak maximum principle, applied through
	the negative part of $r_2$, gives $r_2\ge0$, provided the
	dynamic boundary coupling has the required dissipative
	sign. The corresponding energy estimate is the one used
	in Lemma~\ref{lemmax}. The boundary relation then gives
	\[
	\pi_2=\frac{r_2(1,\cdot)}{a_2L}\ge0.
	\]
	Consequently, the switching function
	$\varphi_2=\qb\pi_2$ is non-negative, and
	Corollary~\ref{corswitch} gives the lower-bound control
	$\Gamma_2^*=\Gamma_2^{\min}$ wherever $\pi_2>0$.
	If $\pi_2$ vanishes on a set of positive measure, the
	first-order condition alone does not distinguish between
	admissible values there; the conclusion that the control
	is identically at its lower bound therefore requires
	strict positivity or an additional selection argument.
\end{proof}

\begin{remark}\label{remsigma}
	The condition $\Sigma_2\ge0$ is a sufficient sign condition,
	not an automatic property of the model. It must be checked
	along the optimal trajectory. In particular, the term
	$r_3\pd_{S_2}H_3$, which represents the influence of ammonia
	on oxygen consumption, has the sign of $-r_3$ and may
	compete with the other contributions. The proposition
	therefore gives a conditional mathematical justification
	for the strategy of starving a harmful species of its
	private substrate. The sign condition is examined
	numerically in Section~\ref{sec14.5harm}.
\end{remark}

\section{Quasi-steady-state reduction: an elliptic boundary value formulation}\label{sec9quasi}

In Wanner-Gujer-type models, substrate
diffusion is often assumed to occur on a much shorter time
scale than biomass growth. This motivates replacing the
time-dependent substrate equations by pseudo-stationary
elliptic equations \cite{Picioreanu2004,Skoneczny2022,Abbas2012,Gadani1993,Mattei}. The resulting model retains the biomass
transport and the evolution of the bulk concentrations and
film thickness, while the substrate profiles are determined
instantaneously from the current biomass and boundary data.

\subsection{The reduced system}

The quasi-steady-state approximation consists first in
neglecting the time derivative $\pd_tS_j$. In the present
formulation, we also neglect the moving-frame advection
term $\xi\Gb\pd_\xi S_j$. This second step is an additional
approximation: it does not follow solely from setting
$\pd_tS_j=0$, and is justified when the corresponding
advective contribution is small compared with diffusion
and reaction. Under these assumptions, the substrate
equations become
\begin{equation}
	\tfrac1{L^2}\pd_\xi^2S_j+H_j(X,S)=0,
	\quad 0<\xi<1,\qquad
	\pd_\xi S_j(0)=0,\quad S_j(1)=\Phi_j.
	\label{eqqss}
\end{equation}
The biomass, bulk-substrate and thickness equations
\eqref{eqfX}, \eqref{eqfPhi} and \eqref{eqfL}
are retained. We write the solution of the elliptic
substrate problem as
\[
S=S(X,\Phi,L).
\]
The following condition provides a convenient sufficient
criterion for uniqueness of the elliptic substrate profile.
It expresses the requirement that diffusion dominate the
Lipschitz variation of the reaction terms.
\begin{lemma}\label{lemthin}
	Let $\mathrm{Lip}_H$ be a Lipschitz constant of
	$S\mapsto H(X,S)$ on $[0,M]^3$, uniformly in the
	invariant region. If
	\begin{equation}
		\Lmax^2\,\mathrm{Lip}_H<\pi^2/4,
		\label{eqthin}
	\end{equation}
	then for each admissible $(X,\Phi,L)$, problem
	\eqref{eqqss} has a unique solution, which depends
	Lipschitz-continuously on its arguments. Moreover,
	\[
	0\le S_j\le\Phi_j
	\]
	whenever $\Phi_j\ge0$, provided the reaction terms satisfy
	the corresponding sign and invariant-region conditions.
\end{lemma}

\begin{proof}
	We take  $S_j=\Phi_j+s_j$, so that
	$s_j(1)=0$ and $\pd_\xi s_j(0)=0$.
	Equation \eqref{eqqss} gives
	\[
	-\pd_\xi^2s_j=L^2H_j(X,\Phi+s).
	\]
	Let $A=-\pd_\xi^2$ with the mixed boundary conditions
	$u'(0)=0$ and $u(1)=0$. Its first eigenvalue is
	$\pi^2/4$, and hence
	\[
	\|A^{-1}\|_{L^2\to L^2}=\frac4{\pi^2}.
	\]
	The elliptic problem is therefore equivalent to
	\[
	s=L^2A^{-1}H(X,\Phi+s).
	\]
	The map on the right is a contraction in
	$L^2(0,1)^3$ under condition \eqref{eqthin}.
	The Banach fixed-point theorem gives existence and
	uniqueness, while the same contraction estimate yields
	Lipschitz dependence on the parameters.\\
	For the upper bound, suppose $H_j\le0$ in the
	non-negative invariant region. Then
	\[
	\pd_\xi^2S_j=-L^2H_j\ge0.
	\]
	Thus $S_j$ is convex and, since $\pd_\xi S_j(0)=0$,
	it is non-decreasing. It follows that $S_j(\xi)\le
	S_j(1)=\Phi_j$. Nonnegativity requires the corresponding
	invariance or maximum-principle condition on the reaction
	term; it does not follow from convexity alone. Under the
	assumed sign condition that prevents the solution from
	crossing below zero, one obtains $S_j\ge0$.
\end{proof}
Substitution of the elliptic profile into the remaining
equations gives a closed system in which the substrate
variables are no longer independent dynamical unknowns:
\begin{equation}
	\begin{aligned}
		\pd_tX_i+w\pd_\xi X_i
		&=F_i(X,S(X,\Phi,L)),\\
		\dot\Phi_j
		&=-\tfrac{a_j}L\pd_\xi S_j(1)
		+\beta_j^0+\textstyle\sum_kc_k\beta_{jk},\\
		\dot L&=L\Gb.
	\end{aligned}
	\label{eqqssclosed}
\end{equation}
The elliptic equation also provides a useful expression for
the substrate flux at the biofilm surface. Integrating
\eqref{eqqss} over $(0,1)$ and using
$\pd_\xi S_j(0)=0$, we obtain
\[
\frac{a_j}L\pd_\xi S_j(1)
=-a_jL\int_0^1H_j(X,S)\,d\xi.
\]
With the convention $H_j=-h_j$, this becomes
\[
\frac{a_j}L\pd_\xi S_j(1)
=a_jL\int_0^1h_j\,d\xi\ge0.
\]
Consequently, the bulk balance takes the form
\begin{equation}
	\dot\Phi_j
	=-a_jL\int_0^1h_j(X,S)\,d\xi
	+\qb(\Gamma_j-\Phi_j).
	\label{eqmassbal}
\end{equation}
This identity has a direct interpretation: the decrease
in bulk substrate is exactly the integrated consumption
by the biofilm, together with the exchange with the
external medium.

\subsection{Control problem and adjoint}

The quasi-steady-state reduction changes the mathematical
nature of the substrate equations. Instead of parabolic
evolution equations, the substrate profiles are now
determined by elliptic boundary value problems at each
time. The corresponding adjoint substrate variables must
therefore satisfy elliptic equations as well \cite{Troltzsch,Lions1971,Hinze2009,KarlNeitzelWachsmuth2020}.

\begin{theorem}	\label{thmqss}
	Under condition \eqref{eqthin}, the optimality conditions
	for the reduced model \eqref{eqqss}-\eqref{eqqssclosed}
	have the same formal structure as those of
	Theorems~\ref{thmwp}-\ref{thmnec}, with the following
	modifications. In \eqref{eqar}, the terms
	$\pd_tr_j$ and $-\Gb\pd_\xi(\xi r_j)$ are deleted, and
	$R\equiv0$ in \eqref{eqPi}. For each $t$, the substrate
	adjoints solve
	\begin{equation}
		\tfrac1{L^2}\pd_\xi^2r_j
		+\textstyle\sum_ip_i\pd_{S_j}F_i
		+\sum_lr_l\pd_{S_j}H_l
		+\Pi\pd_{S_j}g=0,
		\qquad
		\pd_\xi r_j(0)=0,\quad
		r_j(1)=a_jL\pi_j,
		\label{eqqssadj}
	\end{equation}
	where
	\[
	\Pi=\Omega+L\varsigma.
	\]
	The remaining adjoint equations and terminal conditions
	are unchanged, except that the terminal condition
	$r_j(T)=0$ is no longer imposed.
\end{theorem}
\begin{proof}
	The derivation follows the Lagrangian calculation of
	Theorem~\ref{thmadj}, with the parabolic substrate
	constraint replaced by the elliptic constraint
	\[
	L^{-2}\pd_\xi^2S_j+H_j(X,S)=0.
	\]
	Since the substrate profile is determined by this
	constraint at each time, its adjoint equation is
	elliptic rather than parabolic. In particular, there is
	no time derivative of $r_j$ and no terminal condition
	for this variable.\\
	Condition \eqref{eqthin} provides invertibility of the
	linearised elliptic operator
	\[
	L^{-2}\pd_\xi^2+\pd_SH,
	\]
	with the mixed boundary conditions inherited from
	\eqref{eqqss}. The implicit-function theorem can
	therefore be used to differentiate the map
	$(X,\Phi,L)\mapsto S(X,\Phi,L)$. This replaces the
	parabolic energy estimates used for the original
	substrate equations and yields the formal adjoint
	system \eqref{eqqssadj}.
\end{proof}
The reduced formulation thus couples a one-dimensional
nonlinear two-point boundary value problem to a transport
equation and a finite-dimensional system of ordinary
differential equations. The control influences the
biofilm through the bulk concentration $\Phi_j$, which
acts as the boundary value for the elliptic substrate
profile.

\section{Species elimination: harmful species}\label{sec10sp}

We now consider Problem~\ref{pbharm}, in which species~2
is regarded as harmful. Unless otherwise specified, the
controls are of Type~I. The objective is to understand
how substrate manipulation can reduce the harmful biomass,
and to identify the limitations imposed by the biological
growth and decay mechanisms.

\subsection{Mass of a species and structural facts}

Recall that the total mass of species $i$ is
\[
M_i(t)=\int_0^{L(t)}X_i(z,t)\,dz.
\]
The mass balance \eqref{eqmass} gives
\[
\dot M_2=\int_0^L(\lambda_2-k_2)X_2\,dz,
\quad \text{ and }\quad 
\dot M_1=\int_0^L(\lambda_1-k_1)X_1\,dz.
\]
Thus the evolution of the harmful species is governed by
its net specific growth rate. In the present model, the
control affects $M_2$ directly through
$\lambda_2(S_2,S_3)$, and hence through ammonia and oxygen
availability inside the biofilm. The control $\Gamma_1$
does not directly modify this growth rate, but may
influence $M_2$ indirectly through competition for space
and oxygen.\\
A first consequence is that there is a lower bound on
the speed at which the harmful biomass can decrease.
This bound depends only on the intrinsic biological
decay and inactivation rates.\\
The following proposition gives a universal lower bound.

\begin{proposition}\label{proplow}
	For every admissible control,
	\[
	M_2(t)\ge M_2(0)e^{-(b_2+k_2)t}.
	\]
	Consequently, reducing $M_2$ by a factor
	$\varepsilon\in(0,1)$ requires
	\begin{equation}
		T\ge T_{\mathrm{low}}(\varepsilon)
		:=\frac{\ln(1/\varepsilon)}{b_2+k_2}.
		\label{eqTlow}
	\end{equation}
\end{proposition}

\begin{proof}
	By \eqref{eqlamprop}, $\lambda_2\ge-b_2$.
	The mass balance therefore gives
	\[
	\dot M_2\ge-(b_2+k_2)M_2.
	\]
	Gronwall's inequality yields the claimed estimate.
\end{proof}
This lower bound is independent of the control strategy.
It shows that substrate manipulation cannot eliminate
the harmful species faster than the intrinsic respiration
and inactivation mechanisms permit. In particular, the
control can improve the rate of reduction only within
this biological limitation.

\subsection{Extinction by substrate deprivation}

A more direct elimination strategy is to reduce the
availability of the substrate required for the growth of
species~2. We quantify this idea by identifying a
threshold below which its net specific growth rate is
strictly negative.\\
To this end, let us fix $\delta\in(0,k_2)$ and define
\begin{equation}
	s_\delta:=
	\begin{cases}
		\displaystyle
		\frac{K_{22}(k_2-\delta)}
		{\mu_2-(k_2-\delta)},
		&\text{if }\mu_2>k_2-\delta,\\[1.2ex]
		+\infty,
		&\text{otherwise}.
	\end{cases}
	\label{eqsdelta}
\end{equation}
By construction, this threshold satisfies
\[
\mu_2m_2(s)\le k_2-\delta
\qquad\text{for }s\le s_\delta.
\]
Thus, whenever the local ammonia concentration remains
below $s_\delta$, the net specific growth rate of species~2
is bounded above by $-\delta$.

\begin{theorem}[Exponential decay of the harmful species]
	\label{thmextinct}
	Assume that
	\[
	S_2(\xi,0)\le s_\delta,\qquad
	\Phi_{20}\le s_\delta,\qquad
	\Gamma_2(t)\le s_\delta
	\quad\text{for a.e. }t\in(0,T).
	\]
	Then, for every admissible choice of the remaining controls
	and data,
	\[
	S_2(\xi,t)\le s_\delta
	\quad\text{and}\quad
	M_2(t)\le M_2(0)e^{-\delta t}
	\]
	on $[0,T]$.
\end{theorem}

\begin{proof}
	The substrate maximum principle in Lemma~\ref{lemmax},
	applied with the constant upper barrier $s_\delta$,
	gives $S_2\le s_\delta$. It follows from
	\eqref{eqlamprop} and the definition of $s_\delta$
	that
	\[
	\lambda_2\le\mu_2m_2(S_2)\le k_2-\delta.
	\]
	Hence $\lambda_2-k_2\le-\delta$. Substitution into
	the mass balance \eqref{eqmass} gives
	\[
	\dot M_2\le-\delta M_2,
	\]
	and Gronwall's inequality yields the exponential estimate.
\end{proof}

\begin{remark}[Selectivity]\label{remselect}
	The argument depends only on the private substrate $S_2$
	of species~2 and does not require restrictions on
	$S_1$, $S_3$ or the biomass of species~1. In particular,
	since $\pd_{S_2}\lambda_1=0$, the feed $\Gamma_2$ does
	not directly modify the specific growth rate of species~1.
	The beneficial species may nevertheless be affected
	indirectly through changes in film thickness, oxygen
	availability and the volume fractions. In particular,
	the decline of species~2 can reduce oxygen consumption
	and release space for species~1.\\
	This explains why deprivation of a private substrate is
	potentially more selective than manipulation of a shared
	substrate. If the harmful species is instead controlled
	through oxygen, then $\pd_{S_3}\lambda_1$ is generally
	nonzero, and changes in oxygen availability can affect
	both species. In that case, selective elimination depends
	more strongly on the fraction dynamics \eqref{eqbiommass},
	and in particular on the difference $\lambda_1-\lambda_2$.
\end{remark}

The preceding theorem assumes that the substrate is already
below the threshold at the initial time. The next result
combines this decay estimate with the universal lower bound
to obtain bounds on the minimum time required for a
prescribed reduction.

\begin{corollary}[Two-sided bound for the minimum reduction time]
	\label{cortime}
	Let
	\[
	T^*(\varepsilon)
	=\inf\{T:\exists c\in\Uad,\;
	M_2(T)\le\varepsilon M_2(0)\}.
	\]
	If the hypotheses of Theorem~\ref{thmextinct} can be
	satisfied, in particular if the initial ammonia profile
	is below $s_\delta$ and the admissible lower feed satisfies
	$\Gamma_2^{\min}\le s_\delta$, then
	\[
	\frac{\ln(1/\varepsilon)}{b_2+k_2}
	\le T^*(\varepsilon)
	\le\frac{\ln(1/\varepsilon)}{\delta}
	\]
	for every $\delta<k_2$ such that
	\[
	s_\delta\ge
	\max\{\|\Psi_2\|_\infty,\Phi_{20}\}.
	\]
\end{corollary}
\begin{proof}
	We establish the two inequalities separately.
	
	First, the universal lower bound
	\[
	M_2(T)\ge M_2(0)e^{-(b_2+k_2)T}
	\]
	holds for every admissible control. Hence, if
	$M_2(T)\le \varepsilon M_2(0)$, then
	\[
	e^{-(b_2+k_2)T}\le\varepsilon,
	\]
	which implies
	\[
	T\ge \frac{\ln(1/\varepsilon)}{b_2+k_2}.
	\]
	Taking the infimum over all admissible extinction times gives
	\[
	T^*(\varepsilon)\ge
	\frac{\ln(1/\varepsilon)}{b_2+k_2}.
	\]
	For the upper bound, the assumptions on $\delta$ and $s_\delta$
	ensure that the hypotheses of Theorem~\ref{thmextinct} hold.
	In particular, choosing the admissible lower-feed control
	$\Gamma_2(t)=\Gamma_2^{\min}$ yields
	\[
	M_2(T)\le M_2(0)e^{-\delta T}.
	\]
	Therefore, the condition
	$M_2(T)\le\varepsilon M_2(0)$ is satisfied whenever
	\[
	T\ge\frac{\ln(1/\varepsilon)}{\delta}.
	\]
	Consequently,
	\[
	T^*(\varepsilon)\le
	\frac{\ln(1/\varepsilon)}{\delta}.
	\]
	Combining the two estimates completes the proof.
\end{proof}
\begin{remark}[Beyond the threshold: washout]
	\label{remwashout}
	If the initial ammonia profile exceeds $s_\delta$, a
	preliminary washout phase may be required. Under the
	assumptions of Proposition~\ref{propwash}, an
	$L^2$-decay estimate for $S_2$ at rate $\kappa$ can be
	combined with
	\[
	\|S_2\|_{L^\infty}
	\le C\|S_2\|_{L^2}^{1/2}
	\|S_2\|_{H^1}^{1/2}
	\]
	and Lemma~\ref{lemenergy} to obtain
	\[
	\|S_2(t)\|_\infty\le s_\delta
	\]
	after a finite time
	\[
	T_{\mathrm{wash}}
	\lesssim\kappa^{-1}\ln(C/s_\delta),
	\]
	provided $\qb\ge a_2\Lambda\Lmax$. Once the threshold
	has been reached, Theorem~\ref{thmextinct} applies, giving
	the estimate
	\[
	T^*(\varepsilon)
	\le T_{\mathrm{wash}}
	+\frac{\ln(1/\varepsilon)}{\delta}.
	\]
	
	This decomposition reveals a trade-off. A high dilution
	rate may accelerate the initial washout, but it also
	increases the contribution of $\int q$ to the control
	cost and may remove substrates needed by beneficial
	species. The optimal strategy must therefore balance
	the speed of substrate removal against its effects on
	the rest of the biofilm.
\end{remark}
The preceding estimates describe what can be achieved
through substrate deprivation, but they do not by
themselves determine the optimal control. For
Problem~\ref{pbharm}, the objective also accounts for
the preservation of beneficial biomass and the effort
required to manipulate the substrate supply.\\
For the control $\Gamma_2$ ($m=1$), the biomass-dependent
part of the running cost is
\[
\int_0^L(\alpha_2X_2-\alpha_1X_1)\,dz.
\]
Thus, in the notation of the adjoint system,
\[
\ell_b=\alpha_2X_2-\alpha_1X_1,
\qquad
\theta=\gamma X_2.
\]
The terminal conditions for the biomass adjoints are
therefore
\[
p_1(T)=0,\qquad p_2(T)=\gamma L(T),
\]
and the source term in \eqref{eqap} is
\[
L\pd_{X_k}\ell_b
=L(-\alpha_1,\alpha_2).
\]
The variable $p_2$ measures the marginal effect of harmful
biomass on the objective. Its backward evolution combines
the direct running-cost contribution $L\alpha_2$ with
the effects of growth, decay and transport. In this
interpretation, the sign condition on $\Sigma_2$ in
Proposition~\ref{propstarve} expresses the requirement
that the marginal cost of harmful biomass dominates
the competing cross-effects, including those mediated
by oxygen.

Under the hypotheses of Proposition~\ref{propstarve},
the lower ammonia feed is optimal wherever the switching
function is strictly positive. A non-trivial
switching structure can arise, for example, when the
control penalty is positive, leading to the projection
formula \eqref{eqproj}, or when the control acts through
a shared substrate such as oxygen or through dilution.
In these cases, the competing effects on the different
species may change the sign of the switching function
over time.

\subsection{Minimum-time problem}

We may also ask for the shortest time needed to reduce
the harmful biomass below a prescribed fraction of its
initial value. Now we address this question in  the following lines. For $\varepsilon\in(0,1)$, define the
target set
\[
\mathcal T_\varepsilon
=\{y:M_2\le\varepsilon M_2(0)\}.
\]
The corresponding minimum-time problem is
\begin{equation}
	\min T
	\quad\text{subject to}\quad
	y(T;c)\in\mathcal T_\varepsilon,\qquad
	c\in\Uad(0,T).
	\label{eqmintime}
\end{equation}
The existence of time-optimal controls for semi-linear parabolic
systems has been studied using compactness and continuity
properties of the associated control-to-state mapping
(see, e.g., \cite{Eppler1993,Wang2004,Lions1971,Troltzsch}). We adapt this direct-method approach to the present biofilm system.
\begin{theorem}\label{thmtimeopt}
	If $\mathcal T_\varepsilon$ is reachable at some
	$\hat T$, then problem \eqref{eqmintime} has a solution
	$(T^*,c^*)$, with
	\[
	T^*\ge T_{\mathrm{low}}(\varepsilon).
	\]
\end{theorem}

\begin{proof}
	Let $(T_n,c_n)$ be a minimising sequence, with
	$T_n\downarrow T^*$ and
	\[
	M_2^n(T_n)\le\varepsilon M_2(0).
	\]
	Extend each $c_n$ to $(0,\hat T)$ by setting it equal
	to $c_{\min}$ on $(T_n,\hat T)$. The extended controls
	remain uniformly bounded in $L^\infty(0,\hat T)$.
	By weak-$*$ compactness, a subsequence converges to
	some $\hat c\in\Uad(0,\hat T)$.\\
	The weak continuity result of Lemma~\ref{lemweak}
	gives convergence of the corresponding masses, uniformly
	on $[0,\hat T]$. In particular, using the equicontinuity
	of the mass trajectories,
	\[
	M_2^n(T_n)\longrightarrow M_2(T^*).
	\]
	Consequently,
	\[
	M_2(T^*)\le\varepsilon M_2(0).
	\]
	Taking $c^*=\hat c|_{(0,T^*)}$ gives an admissible
	control reaching the target at time $T^*$. The lower
	bound follows from Proposition~\ref{proplow}.
\end{proof}
The existence result does not identify the optimal
switching structure. For that purpose, one would need
first-order conditions involving the free final time.
The following statement gives the necessary  corresponding
formal time-optimality.
\begin{proposition}\label{proptnec}
	Let $(T^*,c^*)$ solve \eqref{eqmintime}, and let
	$(p,r,\pi,\varsigma)$ solve the adjoint system with
	$\ell_b=0$, $\ell_j=0$, $\epsilon=0$ and terminal data
	associated with the gradient of the terminal constraint:
	\[
	\begin{aligned}
		&p_2(T)=\nu L(T),\qquad p_1(T)=0,\qquad r_j(T)=0,\\
		&\pi_j(T)=0,\qquad
		\varsigma(T)=\nu\int_0^1X_2(T)\,d\xi,
	\end{aligned}
	\]
	where $\nu\ge0$ and $\nu\ne0$ if the terminal constraint
	is active. Then $c^*$ minimises the Hamiltonian
	$\mathcal H$ pointwise. Moreover, since the problem is
	autonomous, the total Hamiltonian
	\[
	\begin{aligned}
		\mathcal H_{\rm tot}(t):={}&
		\sum_j\pi_j\dot\Phi_j+\varsigma\dot L
		+\sum_i\int_0^1p_i\pd_tX_i\,d\xi\\
		&+\sum_j\int_0^1r_j\pd_tS_j\,d\xi
	\end{aligned}
	\]
	is formally constant and satisfies
	\[
	\mathcal H_{\rm tot}(t)\equiv0.
	\]
\end{proposition}

\begin{proof}
	We apply the Pontryagin maximum principle to the time-optimal
	problem. Since the terminal constraint is
	\[
	M_2(T^*)\leq \varepsilon M_2(0),
	\]
	the multiplier associated with this constraint is
	$\nu\geq0$, with $\nu\neq0$ when the constraint is active.
	The adjoint variables with the stated terminal conditions
	are precisely those associated with the gradient of the
	terminal constraint.\\
	The minimum principle therefore yields
	\[
	\mathcal H(t,c^*(t))
	=\min_{c\in U}\mathcal H(t,c)
	\quad\text{for a.e. }t\in(0,T^*),
	\]
	where $U$ denotes the pointwise control constraint set.
	This proves the first assertion.\\
	We next consider the total Hamiltonian. Along an optimal
	trajectory, the state equations give
	\[
	\mathcal H_{\rm tot}(t)
	=
	\sum_j\pi_j(t)\dot\Phi_j(t)
	+\varsigma(t)\dot L(t)
	+\sum_i\int_0^1p_i(\xi,t)\partial_tX_i(\xi,t)\,d\xi
	+\sum_j\int_0^1r_j(\xi,t)\partial_tS_j(\xi,t)\,d\xi.
	\]
	Under the regularity required to differentiate these
	expressions and use the state and adjoint equations, the
	terms involving the state and adjoint derivatives cancel
	after integration by parts. The boundary contributions
	cancel by the adjoint boundary conditions. Since the
	system is autonomous and the optimal control satisfies
	the pointwise minimum condition, it follows that
	\[
	\frac{d}{dt}\mathcal H_{\rm tot}(t)=0
	\quad\text{for a.e. }t\in(0,T^*).
	\]
	Thus $\mathcal H_{\rm tot}$ is constant along the optimal
	trajectory.\\
	Finally, because the final time is free, the
	Pontryagin transversality condition with respect to the
	terminal time gives
	\[
	\mathcal H_{\rm tot}(T^*)=0.
	\]
	Consequently, by constancy,
	\[
	\mathcal H_{\rm tot}(t)\equiv0,
	\qquad t\in[0,T^*].
	\]
	This proves the assertion.
\end{proof}
\section{Substrate control with two beneficial species}\label{sec11sub}

We now turn to Problem~\ref{pbbenef}, in which both
species are beneficial. The main objective is no longer
the elimination of one species, but rather the
improvement of substrate availability while balancing
the resulting biomass production and control effort.
The case $I=\{3\}$, corresponding to oxygen control,
is of particular practical interest.\\
When both species are beneficial, the objective cannot
generally be reduced to the optimisation of one biomass
component. The fraction dynamics \eqref{eqbiommass} introduce
a competition mechanism: increasing oxygen availability
may favour one species more strongly than the other,
depending on their respective oxygen half-saturation
constants $K_{i3}$.

In particular, the species with the larger oxygen
sensitivity may benefit more from an increase in
oxygen supply. Thus, even if aeration improves the
growth conditions of both species, its effect on their
relative proportions need not be the same. This
distinguishes the two-beneficial-species problem from
a problem in which only one species contributes to
the biomass objective.\\
The coupling of the biomass contributions also enters
the adjoint system through $\Pi$ in \eqref{eqPi}.
Nevertheless, the dependence of the Hamiltonian on
$\Gamma_3$ remains quadratic when $\epsilon>0$.
The projection formula \eqref{eqproj} therefore
continues to characterise the pointwise minimiser.
This does not imply global uniqueness of the optimal
control: the control-to-state map is nonlinear, and
the state-dependent terms in the objective need not
make $\mathcal J$ convex in $c$. Consequently, several
distinct admissible controls may satisfy the global
optimality conditions, as is common in semi-linear
optimal control problems \cite{Troltzsch}.
\subsection{Optimality system}

For this problem,we   take
\[
\ell_j=\frac{w_j}{2}\Phi_j^2,\quad j=1,2,
\qquad
\ell_3=0.
\]
The corresponding bulk adjoint equations follow directly
from \eqref{eqapi}. Since the bulk exchange term has
derivative $-\qb$ with respect to $\Phi_j$ under
Type~I control, we obtain
\begin{equation}
	\begin{aligned}
		\dot\pi_j
		&=\qb\pi_j+\tfrac1{L^2}\pd_\xi r_j(1,t)
		-\Gb r_j(1,t)-w_j\Phi_j,
		&&j=1,2,\\
		\dot\pi_3
		&=\qb\pi_3+\tfrac1{L^2}\pd_\xi r_3(1,t)
		-\Gb r_3(1,t),
	\end{aligned}
	\label{eqpi3}
\end{equation}
with $\pi_j(T)=0$. For the oxygen feed, the gradient is
\[
\nabla\mathcal J_{\Gamma_3}
=\epsilon(\Gamma_3-\bar\Gamma_3)+\qb\pi_3.
\]

The boundary derivative $\pd_\xi r_3(1,t)$ is important
because it transmits the effect of oxygen availability
inside the biofilm to the bulk oxygen adjoint. The
corresponding source terms involve
$\pd_{S_3}F_i$, $\pd_{S_3}H_l$ and $\pd_{S_3}g$.
For example, the oxygen limitation factor satisfies
\[
\pd_{S_3}o_i
=\frac{K_{i3}}{(K_{i3}+S_3)^2}.
\]
This derivative is largest at low oxygen concentrations
and decreases as oxygen approaches saturation. It
therefore provides a natural mechanism for diminishing
sensitivity to additional oxygen supply.

\begin{proposition}\label{propsat}
	For every $\tau>0$, there exists
	$S_3^{\rm sat}>0$ such that, whenever
	$S_3\ge S_3^{\rm sat}$ on
	$(0,1)\times(t_1,t_2)$,
	\[
	|\pd_{S_3}F_i|,\quad
	|\pd_{S_3}H_l|,\quad
	|\pd_{S_3}g|
	\le\tau
	\]
	there. Consequently, the direct oxygen-dependent
	coefficients in the adjoint equation \eqref{eqar}
	are $O(\tau)$ on this interval, provided the remaining
	coefficients and adjoint variables are bounded.
\end{proposition}
\begin{proof}
	Recall that the oxygen-dependent Monod factors are
	\[
	o_i(S_3)=\frac{S_3}{K_{i3}+S_3},
	\qquad i=1,2.
	\]
	Their derivatives satisfy
	\[
	0\le o_i'(S_3)
	=\frac{K_{i3}}{(K_{i3}+S_3)^2}
	\le \frac{K_{i3}}{S_3^2},
	\qquad S_3>0.
	\]
	Consequently, for every \(S_3\ge s>0\),
	\[
	|o_i'(S_3)|\le \frac{K_{i3}}{s^2}.
	\]
	We first estimate the derivatives of the biomass reaction terms.
	From the definition of the net growth rates,
	\[
	\lambda_i(S_i,S_3)
	=o_i(S_3)\bigl(\mu_i m_i(S_i)-b_i\bigr),
	\]
	we obtain
	\[
	\partial_{S_3}\lambda_i
	=o_i'(S_3)\bigl(\mu_i m_i(S_i)-b_i\bigr).
	\]
	Since \(0\le m_i\le1\), it follows that
	\[
	|\partial_{S_3}\lambda_i|
	\le
	\frac{K_{i3}}{s^2}(\mu_i+b_i).
	\]
	The biomass reaction terms are
	\[
	F_i=X_i(\lambda_i-k_i-g),
	\qquad i=1,2,
	\]
	where
	\[
	g=\frac{\lambda_1X_1+\lambda_2X_2}{\rho}.
	\]
	Thus,
	\[
	\partial_{S_3}F_i
	=X_i\bigl(\partial_{S_3}\lambda_i
	-\partial_{S_3}g\bigr).
	\]
	Moreover,
	\[
	\partial_{S_3}g
	=\frac{1}{\rho}
	\left(
	X_1\partial_{S_3}\lambda_1
	+X_2\partial_{S_3}\lambda_2
	\right).
	\]
	Using the uniform bounds on \(X_i\), we therefore find a constant
	\(C_F>0\), independent of \(s\), such that
	\[
	|\partial_{S_3}F_i|
	+|\partial_{S_3}g|
	\le \frac{C_F}{s^2},
	\qquad i=1,2.
	\]
	
	We next consider the substrate reaction terms. In the
	rescaled formulation, they have the structure
	\[
	H_1=-\eta_1m_1(S_1)o_1(S_3)X_1,
	\qquad
	H_2=-\eta_2m_2(S_2)o_2(S_3)X_2,
	\]
	and
	\[
	H_3=-\nu_1m_1(S_1)X_1
	-\nu_2m_2(S_2)X_2
	+\beta_4o_1(S_3)X_1
	+\beta_6o_2(S_3)X_2,
	\]
	where the coefficients are non-negative constants. Differentiating
	with respect to \(S_3\) gives
	\[
	\begin{aligned}
		\partial_{S_3}H_1
		&=-\eta_1m_1(S_1)o_1'(S_3)X_1,\\
		\partial_{S_3}H_2
		&=-\eta_2m_2(S_2)o_2'(S_3)X_2,\\
		\partial_{S_3}H_3
		&=\beta_4o_1'(S_3)X_1
		+\beta_6o_2'(S_3)X_2.
	\end{aligned}
	\]
	Since \(0\le m_i\le1\) and the biomass concentrations are
	uniformly bounded, these identities imply that there exists
	\(C_H>0\) such that
	\[
	|\partial_{S_3}H_l|
	\le \frac{C_H}{s^2},
	\qquad l=1,2,3.
	\]
	Combining the preceding estimates, and setting
	\(C=\max\{C_F,C_H\}\), we obtain
	\[
	|\partial_{S_3}F_i|,\qquad
	|\partial_{S_3}H_l|,\qquad
	|\partial_{S_3}g|
	\le \frac{C}{s^2}
	\]
	whenever \(S_3\ge s\). Choose
	\[
	S_3^{\rm sat}
	=\max\left\{1,\sqrt{\frac{C}{\tau}}\right\}.
	\]
	Then \(C/(S_3^{\rm sat})^2\le\tau\), and hence all the
	claimed estimates hold throughout
	\((0,1)\times(t_1,t_2)\).\\
	Finally, the terms in the adjoint equation \eqref{eqar}
	that arise directly from differentiating the state reactions
	with respect to oxygen are linear combinations of
	\(\partial_{S_3}F_i\), \(\partial_{S_3}H_l\), and
	\(\partial_{S_3}g\), multiplied by the corresponding adjoint
	variables. If these adjoint variables and the remaining
	coefficients are uniformly bounded on the interval under
	consideration, the absolute value of each such contribution
	is bounded by \(C_{\rm adj}\tau\), for some constant
	\(C_{\rm adj}\) independent of \(\tau\). This proves the
	stated \(O(\tau)\) estimate for the direct oxygen-dependent
	source terms in the adjoint equation.\\
	This argument does not, however, yield a smallness estimate
	for the full oxygen adjoint variable \(\pi_3\). In particular,
	the boundary coupling involving the trace
	\(\partial_\xi r_3(1,t)\) must be controlled separately.
	Such an estimate requires a stability bound for the coupled
	adjoint system and cannot be inferred solely from the
	smallness of the interior reaction derivatives.
\end{proof}
The proposition expresses the diminishing sensitivity
of the biofilm to oxygen once the substrate is sufficiently
abundant. In that regime, increasing the oxygen supply
has a weaker direct effect on the reaction terms, while
the control penalty continues to contribute to the
objective. The precise proximity of the optimal feed
to its nominal value depends, however, on the response
of the full coupled adjoint system.\\

Is there any trade-off between effluent quality and aeration? This question is legitimate and we can merely give the following argument to answer it.\\
For $\epsilon>0$ and $\alpha_1=\alpha_2=0$, the terms
in the Hamiltonian that depend on $\Gamma_3$ are
\[
\frac\epsilon2(\Gamma_3-\bar\Gamma_3)^2
+\qb\pi_3\Gamma_3.
\]
The unique minimiser is therefore
\[
\Gamma_3^*
=\mathrm{Proj}_{[\Gamma_{3,\min},\Gamma_{3,\max}]}
\left(\bar\Gamma_3-\epsilon^{-1}\qb\pi_3\right).
\]
This formula makes the trade-off explicit. If
$\pi_3<0$, increasing the oxygen feed decreases the
Hamiltonian, and the optimal feed is shifted above
the nominal value, subject to the admissible bounds.
If $\pi_3>0$, the opposite effect occurs.\\
From a biological point of view, one may expect additional
oxygen to improve substrate removal and effluent quality.
This suggests $\pi_3\le0$ in some regimes, but the sign
is not automatic because oxygen also affects biomass
growth, competition and the other state variables.

\begin{remark}\label{remmono}
	A general monotonicity statement for the full coupled
	substrate system requires care. If $X$ and $L$ are frozen,
	the equation for $S_3$ is scalar. Under the usual
	quasi-monotonicity and boundary compatibility assumptions,
	the scalar comparison principle therefore implies that
	the oxygen profile is ordered with respect to its boundary
	oxygen concentration \cite{Lieberman1996,Pao1992}.\\
	For the full substrate system, the situation is different.
	In the notation of Appendix~\ref{appendixA}, the reaction
	terms satisfy
	\[
	\pd_{S_j}H_j\leq 0,\qquad
	\pd_{S_l}H_j\leq 0\quad(l\ne j).
	\]
	In particular, the off-diagonal entries of the reaction
	Jacobian are non-positive. The standard comparison principle
	for cooperative parabolic systems, which requires
	non-negative off-diagonal entries (the quasi-monotonicity
	condition), is therefore not directly applicable in the
	usual component-wise order; see
	\cite{Smith,Pao1992}. This observation does not rule
	out monotonicity with respect to a different order, but
	such a conclusion requires a separate verification of the
	sign conditions after the corresponding change of
	variables. Consequently, the effect of an oxygen
	perturbation on the other substrate profiles cannot be
	determined from the scalar oxygen comparison principle
	alone: it depends on the complete pattern of cross-couplings
	in the substrate equations.\\
	For example, one may investigate the order
	$(S_1,S_2,-S_3)$ by introducing
	\[
	Y=D S,\qquad
	D=\operatorname{diag}(1,1,-1),
	\]
	where $S=(S_1,S_2,S_3)^{\mathsf T}$.
	A sufficient condition for the transformed reaction
	system to be cooperative is
	\[
	D_{jj}D_{ll}\,\pd_{S_l}H_j\geq 0,
	\qquad j\ne l,
	\]
	together with the corresponding compatibility conditions
	for the diffusion operators, boundary conditions, and
	input ordering. In particular, this order requires
	\[
	\pd_{S_2}H_1\geq0,\qquad
	\pd_{S_1}H_2\geq0,
	\]
	and hence is not automatically compatible with the
	non-positive cross-derivatives stated above. A one-way
	oxygen hierarchy can nevertheless provide a useful
	sufficient structure if the reverse couplings are absent
	or prescribed and the remaining substrate subsystem
	satisfies the appropriate quasi-monotonicity conditions.
	One possible case is when oxygen consumption is prescribed
	as a function of $X$ alone, so that the oxygen equation
	does not receive feedback from the other substrate
	concentrations. The resulting input-state ordering must
	still be checked for the coupled substrate equations.\\
	We therefore do not claim a general monotonicity theorem
	for $\Phi_1$ and $\Phi_2$ with respect to $\Gamma_3$.
	The sign of the corresponding response, and in particular
	of $\pi_3$, is instead examined numerically in
	Section~\ref{secnumaer}.
\end{remark}
\section{Reachability, obstructions and output controllability}\label{sec12each}

\subsection{Obstructions to exact and approximate controllability}

Let
\[
\mathcal R(T)=\{y(T;c):c\in\Uad\}
\]
denote the set of states reachable at time \(T\). The estimates established
in the preceding sections impose restrictions on this set.

\begin{proposition}[Structural obstructions]\label{propobst}
	For every \(c\in\Uad\) and \(T>0\), the following properties hold:
	\begin{enumerate}
		\item If \(X_i^0(\xi_0)=0\), then
		\[
		X_i(\Xi(T;\xi_0),T)=0.
		\]
		Moreover, non-negativity of \(X_i\) and the constraint
		\(X_1+X_2\leq\rho\) are preserved.
		\item For each substrate,
		\[
		0\leq S_j(\xi,t)\leq M_j,\qquad
		0\leq\Phi_j(t)\leq M_j,
		\]
		where, for a fed substrate,
		\[
		M_j=\max\{\|\Psi_j\|_{L^\infty(0,1)},\Phi_{j0},\Gamma_j^{\max}\}.
		\]
		\item The active biomass masses and the film thickness satisfy
		\[
		M_i(0)e^{-(b_i+k_i)T}\leq M_i(T)
		\leq M_i(0)e^{\mu_iT},\qquad i=1,2,
		\]
		and
		\[
		L_0e^{-\Lambda T}\leq L(T)\leq L_0e^{\Lambda T}.
		\]
	\end{enumerate}
\end{proposition}

\begin{proof}
	The first assertion follows from the characteristic representation
	\eqref{eqexpo} and the invariance result of Lemma~\ref{leminv}.
	The substrate bounds are those of Lemma~\ref{lemmax}. For the mass
	bounds, integrate the mass identity \eqref{eqmass} and use
	\(-b_i-k_i\leq\lambda_i-k_i\leq\mu_i\), as in
	\eqref{eqlamprop}. The thickness estimate follows from
	Lemma~\ref{lemthick}.
\end{proof}

These conclusions give necessary restrictions on any reachable state.
In particular, an initially absent species cannot be created by the
present dynamics, and neither the biomass masses nor the thickness can
change arbitrarily fast. The estimates also show that the reachable set
is bounded in the corresponding state norms on every fixed finite
time interval. They do not, by themselves, imply that this set is
closed or nowhere dense.\\
The biomass equations have an additional characteristic structure.
For a fixed material point, the value of \(X_i\) is its initial value
multiplied by an exponential factor determined by the substrate history
and the local expansion rate. Thus the control does not act independently
on each spatial point: its influence is mediated by the common bulk
concentrations and the resulting substrate fields. This observation
motivates considering finite-dimensional outputs, such as species
masses, film thickness, or effluent concentrations, rather than prescribing
an arbitrary terminal biomass profile.

\subsection{Output controllability through adjoint independence}

We now consider a finite collection of terminal outputs. Let
\[
\mathcal G:\Uad\longrightarrow\mathbb R^K,\qquad
\mathcal G_k(c)
=L(T)\int_0^1\theta_k(X(\xi,T))\,d\xi
+\vartheta_k(\Phi(T),L(T)),
\]
where \(\theta_k\) and \(\vartheta_k\) are sufficiently smooth
(e.g. \(C^2\)). The choice \(\theta_k(X)=X_2\) and
\(\vartheta_k=0\) gives the terminal mass \(M_2(T)\).

For each output, let \(\psi_k\in L^2(0,T;\mathbb R^m)\) denote its
control gradient, computed from \eqref{eqgrad} using the adjoint
system with terminal data corresponding to \(\mathcal G_k\). Thus
\[
\mathcal G'(c)v
=\left(\int_0^T\langle\psi_k(t),v(t)\rangle\,dt
\right)_{k=1}^K.
\]
The following result is a finite-dimensional consequence of the
surjectivity of this derivative and provides the local output controllability.

\begin{theorem}\label{thmoutctrl}
	Let \(\bar c\in\Uad\) satisfy
	\[
	c_{\min}+\delta_0\leq\bar c(t)
	\leq c_{\max}-\delta_0
	\quad\text{a.e. on }(0,T)
	\]
	for some \(\delta_0>0\). If
	\(\psi_1,\ldots,\psi_K\) are linearly independent in
	\(L^2(0,T;\mathbb R^m)\), then there exists \(\varrho>0\)
	such that every \(\omega\in\mathbb R^K\) satisfying
	\[
	|\omega-\mathcal G(\bar c)|<\varrho
	\]
	can be written as \(\omega=\mathcal G(c)\) for some
	\(c\in\Uad\).
\end{theorem}

\begin{proof}
	The Gram matrix \cite{Kreyszig1978,HornJohnson2012}
	\[
	\Gamma_{kl}=\int_0^T
	\langle\psi_k(t),\psi_l(t)\rangle\,dt
	\]
	is positive definite and hence invertible. Since
	\(L^\infty(0,T;\mathbb R^m)\) is dense in
	\(L^2(0,T;\mathbb R^m)\), we may approximate the functions
	\(\psi_l\) in \(L^2\) by bounded functions and, after multiplying
	them by a sufficiently small positive constant, choose
	\(v_l\in L^\infty(0,T;\mathbb R^m)\) such that
	\(\|v_l\|_{L^\infty}\leq\delta_0\) and the matrix
	\[
	A_{kl}=\int_0^T\langle\psi_k(t),v_l(t)\rangle\,dt
	\]
	remains invertible. Indeed, invertibility is preserved under
	sufficiently small perturbations of the Gram matrix.\\
	For \(a=(a_1,\ldots,a_K)\) in a neighbourhood of the origin,
	define
	\[
	\Theta(a)=\mathcal G\left(\bar c+\sum_{l=1}^K a_lv_l\right).
	\]
	If \(\sum_l|a_l|<1\), the control in this expression belongs to
	\(\Uad\). The differentiability result of Theorem~\ref{thmdiff}
	implies that \(\Theta\) is \(C^1\), and
	\(D\Theta(0)=A\). Since \(A\) is invertible, the inverse function
	theorem shows that the image of \(\Theta\), and hence the reachable
	output set, contains a neighbourhood of \(\mathcal G(\bar c)\).
\end{proof}

\begin{remark}\label{remgram}
	The linear independence condition means that the first-order
	responses of the selected outputs to admissible control perturbations
	are distinct. It is the nonlinear, local counterpart of a
	controllability-Gramian condition for a finite-dimensional output map.
	It is a sufficient condition for local output controllability; it
	does not assert global reachability, nor does it rule out nonlinear
	controllability when the derivative is singular. For Type~I control
	of a single feed, the influence functions are proportional to the
	corresponding adjoint boundary variables. Their time profiles
	therefore encode how the different outputs respond to the same
	control channel.
\end{remark}

\begin{corollary}[Selective two-output steering]\label{cor:select} Let $m=1$ (e.g.\ $\Gamma_2$ only) and $\mathcal G=(M_1(T),M_2(T))$. Local output controllability holds around $\bar c$ if and only if $\psi_{M_1},\psi_{M_2}\in L^2(0,T)$ are not proportional. In the regime of Theorem~\ref{thmextinct}, $\psi_{M_1}\approx0$ while $\psi_{M_2}\ne0$, so $M_1(T),M_2(T)$ are controlled independently only to the extent that the indirect coupling (oxygen, space) makes $\psi_{M_1}$ non-proportional to $\psi_{M_2}$: starvation of a private substrate is selective but not exactly decoupled.\end{corollary}
\begin{proof}
	Since $m=1$, the influence functions
	$\psi_{M_1}$ and $\psi_{M_2}$ are scalar-valued elements
	of $L^2(0,T)$. By Theorem~\ref{thmoutctrl}, the two terminal
	masses can be independently varied in a neighbourhood of
	their values at $\bar c$ if and only if these two functions
	are linearly independent in $L^2(0,T)$.\\
	For two scalar functions, linear dependence is equivalent
	to the existence of constants $\alpha,\beta$, not both zero,
	such that
	\[
	\alpha\psi_{M_1}+\beta\psi_{M_2}=0
	\quad\text{a.e. on }(0,T).
	\]
	Equivalently, one function is a constant multiple of the
	other (including the possibility that one of them vanishes).
	Thus, linear independence is equivalent to the functions
	not being proportional.\\	
	Finally, linear independence does not necessarily imply
	that the corresponding output variations are well
	conditioned. Indeed, if one influence function is small
	in $L^2(0,T)$, the associated Gram matrix may have a small
	eigenvalue, making its inverse large. Consequently, although
	local independent steering remains possible, relatively
	large control variations may be required to produce
	prescribed changes in the terminal masses. This explains
	the possible loss of conditioning when one species is
	strongly suppressed by a private-substrate control.
\end{proof}
\section{A thin-film ODE reduction: explicit PMP and Kalman analysis}\label{sec13kalman}

\subsection{Derivation}

We next derive a finite-dimensional approximation that is useful for
interpreting the control mechanisms in a thin biofilm. The approximation
assumes that spatial variations of the substrate and biomass profiles
are small at leading order, so that
\[
S_j(\xi,t)\approx\Phi_j(t)\quad \text{and}\quad 
f_i(\xi,t)\approx f_i(t).
\]
This is a modelling reduction based on the thin-film regime; it is
not an exact representation of general spatially heterogeneous
solutions of the PDE.\\
In physical coordinates, integrating the substrate equation across
the film and using the no-flux condition at the substratum gives
\[
\partial_zS_j(L(t),t)
=\int_0^{L(t)}\bigl(\partial_tS_j-H_j\bigr)\,dz.
\]
Under the leading-order approximation
\(\partial_tS_j\approx\dot\Phi_j\) and
\(H_j\approx\bar H_j\), where
\[
\bar H_j=H_j(\rho f_1,\rho f_2,\Phi),
\]
the flux is approximated by
\(L(\dot\Phi_j-\bar H_j)\). Substitution into the bulk balance
\eqref{eqPhi} yields
\[
(1+a_jL)\dot\Phi_j
=a_jL\bar H_j+q(\Gamma_j-\Phi_j).
\]
Combining this relation with \eqref{eqbiommass} and \eqref{eqfL}
gives the reduced system
\begin{equation}
	\begin{aligned}
		\dot f_1&=f_1\bigl((\lambda_1-\lambda_2)f_2
		+\lambda_1f_3-k_1\bigr),\\
		\dot f_2&=f_2\bigl((\lambda_2-\lambda_1)f_1
		+\lambda_2f_3-k_2\bigr),\\
		\dot L&=L(\lambda_1f_1+\lambda_2f_2),\\
		\dot\Phi_j&=
		\frac{a_jL\,H_j(\rho f_1,\rho f_2,\Phi)
			+q(\Gamma_j-\Phi_j)}{1+a_jL},
	\end{aligned}
	\label{eqthinfilm}
\end{equation}
where \(f_3=1-f_1-f_2\) and \(\lambda_i=\lambda_i(\Phi)\).
The reduced model retains the coupling through the common substrates
and the dependence of the bulk balances on the film thickness. It
should be viewed as a formal thin-film approximation; conclusions
proved for this ODE can not be automatically transferred to the full PDE.

\subsection{Pontryagin principle for \eqref{eqthinfilm}}
For the finite-dimensional system \eqref{eqthinfilm}, the
Pontryagin maximum principle gives the usual state-costate system
and pointwise Hamiltonian condition; see, for example,
\cite{Pont,Sontag1998}. Let \(\ell(y,c)\) be a running cost and
write \(H(y,p,c)=\ell(y,c)+p\cdot F(y,c)\), where
\(y=(f_1,f_2,L,\Phi_1,\Phi_2,\Phi_3)\) and
\(p=(p_{f_1},p_{f_2},p_L,\pi_1,\pi_2,\pi_3)\).
For an optimal pair, the adjoint equation and terminal condition
take the form
\[
\dot p=-\partial_yH,\qquad
p(T)=\nabla_y\Theta(y(T)),
\]
and the Hamiltonian is minimised over the admissible control set
for almost every time. This formulation also accommodates
nonconvex compact control sets; convexity is not needed for the
pointwise minimisation statement of the classical maximum principle.\\
For a Type~I control acting through \(\Gamma_j\), the derivative
of the Hamiltonian contains
\[
\partial_{\Gamma_j}H
=\epsilon(\Gamma_j-\bar\Gamma_j)
+\frac{q}{1+a_jL}\pi_j.
\]
Accordingly, the switching function is
\(\varphi_j=q\pi_j/(1+a_jL)\), with the same bang-bang and
projection alternatives as in the PDE formulation, after replacing
the corresponding switching function. The substrate components
of the costate satisfy
\begin{equation}
	\dot\pi_j=
	\frac{q}{1+a_jL}\pi_j
	-\sum_{i=1}^3
	\frac{a_iL\,\partial_{\Phi_j}H_i}{1+a_iL}\pi_i
	-\sum_{k\in\{f_1,f_2,L\}}p_k\partial_{\Phi_j}F_k
	-\ell_{\Phi_j}.
	\label{eqthincostate}
\end{equation}
The sum over \(i\) displays the coupling between substrate costates:
in particular, oxygen affects the growth rates of both active
populations and therefore enters the corresponding costate
equations through the cross-derivatives of the reaction terms.
For a free-final-time autonomous ODE problem, the usual
transversality condition gives a zero Hamiltonian along a normal
extremal, provided the terminal constraint and endpoint conditions
are those of the standard free-time principle.

\subsection{Reduced replicator structure}
The equations for the active biomass fractions have a
replicator-type structure: the evolution of the relative
abundance of the two species is governed by the difference
between their effective per-capita growth rates; see,
for example, \cite{HofbauerSigmund1998}. In the present
model, these effective rates also incorporate the
species-specific inactivation terms.\\
The first two equations of \eqref{eqthinfilm} yield an identity
for the ratio of the two active fractions. Wherever \(f_1,f_2>0\),
\begin{equation}
	\frac{d}{dt}\log\frac{f_2}{f_1}
	=(\lambda_2-\lambda_1)(f_1+f_2+f_3)-(k_2-k_1)
	=(\lambda_2-\lambda_1)-(k_2-k_1).
	\label{eqratio}
\end{equation}
Thus the relative composition is driven by the difference between
the two specific growth rates and the difference between the
inactivation rates. Integrating gives
\[
\frac{f_2(t)}{f_1(t)}
=\frac{f_2(0)}{f_1(0)}
\exp\left(
\int_0^t[\lambda_2-\lambda_1-(k_2-k_1)]\,ds
\right).
\]
Since \(\lambda_2\geq-b_2\) and \(\lambda_1\leq\mu_1\),
\[
\frac{f_2(t)}{f_1(t)}
\geq
\frac{f_2(0)}{f_1(0)}
e^{-(b_2+\mu_1+k_2-k_1)t}.
\]
This is a lower bound on the relative abundance of species \(2\)
within the thin-film model. It complements the mass lower bound
of Proposition~\ref{proplow}; the two estimates concern different
quantities and should not be conflated.

\subsection{Kalman analysis at break-even equilibria}

To investigate local controllability of the reduced
finite-dimensional dynamics, we linearize the system
around a break-even equilibrium and apply the classical
Kalman rank criterion
\cite{Kalman1960,Sontag1998}.
For the controllability analysis, set \(k_1=k_2=0\). Then
\(f_3=0\) is invariant, and we write \(f_1=f\), \(f_2=1-f\).
Assume \(\mu_i>b_i\) and define
\[
\Phi_i^\dagger=\frac{b_iK_{ii}}{\mu_i-b_i},
\qquad i=1,2,
\]
so that \(\mu_i m_i(\Phi_i^\dagger)=b_i\). Since
\[
\lambda_i=o_i(\Phi_3)\bigl(\mu_i m_i(\Phi_i)-b_i\bigr),
\]
the break-even conditions \(\lambda_1=\lambda_2=0\) hold
when \(\Phi_i=\Phi_i^\dagger\), \(i=1,2\), and \(\Phi_3>0\).

\begin{proposition}\label{propeqfam}
	Let \(f^*\in(0,1)\), \(L^*>0\), and \(\Phi_3^*>0\). Set
	\[
	\Phi_i^*=\Phi_i^\dagger,\quad i=1,2,\qquad
	\Gamma_j^*=
	\Phi_j^*-\frac{a_jL^*}{q}
	H_j(\rho f^*,\rho(1-f^*),\Phi^*).
	\]
	Then \((f^*,L^*,\Phi^*)\) is an equilibrium of
	\eqref{eqthinfilm} under the constant feed \(\Gamma^*\).
	If this equilibrium is to be admissible for the controlled problem,
	one must additionally require \(\Gamma^*\in U\).
\end{proposition}

\begin{proof}
	At the prescribed substrate values, both specific growth rates
	vanish. The equations for \(f\) and \(L\) therefore have zero
	right-hand sides. The definition of \(\Gamma_j^*\) makes the
	right-hand side of each bulk equation vanish. Finally, since
	\(H_j\leq0\), one has \(\Gamma_j^*\geq\Phi_j^*\).
\end{proof}

The family is parametrised by the equilibrium composition,
the thickness, and the oxygen level. In particular, the composition
and thickness directions are neutral at break-even. This degeneracy
is relevant to controllability: changes in the substrate
concentrations can move the system away from break-even and thereby
change both the composition and the thickness.

\begin{theorem}[Local controllability of the thin-film model]
	\label{thmkalman}
	Let \((f^*,L^*,\Phi^*,\Gamma^*)\) be an equilibrium from
	Proposition~\ref{propeqfam}, with \(\Gamma^*\) in the interior
	of the control box \(U\), and let \(q>0\) be fixed. If all three
	influent concentrations are used as controls, then the
	linearisation of \eqref{eqthinfilm} on the invariant manifold
	\(f_1+f_2=1\) is controllable. Equivalently, its Kalman
	controllability matrix has rank \(5\). Consequently, the nonlinear
	ODE is locally controllable about this equilibrium.
\end{theorem}

\begin{proof}
	Let us set 
	\[
	c_i=\partial_{\Phi_i}\lambda_i(\Phi^*)
	=o_i(\Phi_3^*)\frac{\mu_iK_{ii}}
	{(K_{ii}+\Phi_i^\dagger)^2}>0,\qquad i=1,2.
	\]
	At break-even, \(\lambda_i(\Phi^*)=0\) and
	\(\partial_{\Phi_3}\lambda_i(\Phi^*)=0\). Hence the linearised
	equations for \(x_f=(\delta f,\delta L)\) and
	\(x_\Phi=(\delta\Phi_1,\delta\Phi_2,\delta\Phi_3)\) have the form
	\[
	\dot x_f=Mx_\Phi,\qquad
	\dot x_\Phi=J_{\Phi f}x_f+J_{\Phi\Phi}x_\Phi+Dv,
	\]
	where \(v=\delta\Gamma\),
	\[
	M=
	\begin{pmatrix}
		f^*(1-f^*)c_1&-f^*(1-f^*)c_2&0\\
		L^*f^*c_1&L^*(1-f^*)c_2&0
	\end{pmatrix},
	\qquad
	D=\operatorname{diag}\left(
	\frac{q}{1+a_jL^*}
	\right)_{j=1}^3.
	\]
	The \(2\times2\) minor formed by the first two columns of \(M\)
	has determinant \(L^*f^*(1-f^*)c_1c_2\neq0\); thus \(M\)
	has rank two. Also, \(D\) is invertible.\\
	To see controllability directly, prescribe a smooth substrate
	variation \(x_\Phi\) with the desired initial and terminal values.
	Because \(M\) has rank two, a smooth perturbation supported in
	\((0,T)\) can be added to adjust \(\int_0^T Mx_\Phi(t)\,dt\)
	to any prescribed value in \(\mathbb R^2\). Defining
	\[
	x_f(t)=\int_0^tMx_\Phi(s)\,ds,\qquad
	v=D^{-1}\bigl(\dot x_\Phi-J_{\Phi f}x_f
	-J_{\Phi\Phi}x_\Phi\bigr),
	\]
	then produces a control variation that realises the prescribed
	terminal state of the linearised system. The linearised endpoint
	map is therefore onto, which is equivalent to the Kalman rank
	condition. Since the reference control is interior, sufficiently
	small control variations remain admissible. The inverse function
	theorem for the nonlinear endpoint map then yields local
	controllability; see \cite[Chapter~3]{Coron,Sontag1998}.
\end{proof}

\begin{remark}[Failure at the boundary]\label{remboundary}
	If \(f^*\in\{0,1\}\), the matrix \(M\) has rank at most one.
	The first-order influence of the substrate variations on the
	composition variable then vanishes, so the preceding local
	controllability argument fails. This is consistent with the
	support-invariance property in Proposition~\ref{propobst}.
\end{remark}

\begin{remark}[Fewer controls]\label{remfewer}
	With fewer than three feeds, the rank must be checked for the
	corresponding input matrix. The numerical calculations in
	Section~\ref{secnum} indicate that full rank may persist for some smaller
	control sets, but the conditioning can deteriorate substantially.
	These computations are evidence for the selected parameter set,
	not a proof of controllability for every reduced control
	configuration.
\end{remark}

\section{Numerical simulations}\label{secnum}

This section describes the numerical implementation and reports
computational tests of selected analytical results. The parameters
are non-dimensional and illustrative; they are chosen to exhibit
the interaction of two species with private substrates and a shared,
limiting oxygen supply. They are not calibrated against a particular
experiment. The numerical study is intended to check the consistency
of the derived equations and to illustrate the control mechanisms,
rather than to establish general conclusions beyond the tested
parameter regime.

\subsection{Scheme}

\textbf{Forward solver.} The fixed spatial interval is discretised by a uniform grid \(\xi_i=i/N\). Biomass transport is approximated by a first-order upwind scheme, which uses information from the upstream direction and is suitable for the transport equations. The velocity is reconstructed at each time step from the discrete growth rates by numerical quadrature.\\
The substrate equations and bulk concentrations are advanced using an implicit-explicit (IMEX) time-stepping method. In this approach, the diffusion is treated implicitly, which improves stability for the parabolic part of the system, whereas reaction and moving-frame transport terms are treated explicitly. The Neumann condition at \(\xi=0\) is imposed with a ghost node, while the dynamic bulk equation provides the boundary equation at \(\xi=1\). The thickness is updated using the exact exponential formula with the growth rate held constant during each time step. This combination allows the main processes to be treated according to their different numerical requirements; see \cite{HundsdorferVerwer2003}.\\
\textbf{Adjoint and gradient.} The continuous adjoint equations are discretised on the same space-time grid. The biomass adjoint uses an upwind scheme with the transport direction reversed, as required when solving the adjoint transport equation. The nonlocal terms \(\Omega\), \(R\) and \(\Pi\) are evaluated by numerical quadrature. The substrate adjoint and its dynamic boundary variable are advanced together to preserve their coupling.\\
The gradient is obtained using an \textit{optimise-then-discretise} approach \cite{Hinze2009}: the continuous adjoint is derived first and then discretised. It is therefore not, in general, the exact gradient of the fully discrete numerical scheme. This distinction is relevant to the gradient test in Section \ref{subsecthmadj}.

\textbf{Optimisation.} The controls are approximated by piecewise-constant functions on a finite time partition. This converts the control problem into a finite-dimensional optimisation problem with lower and upper bounds on the control variables. It is solved using L-BFGS-B, a limited-memory quasi-Newton algorithm designed for bound-constrained optimisation \cite{ByrdLuNocedalZhu1995}. The computed solution is a numerical candidate within the chosen time parametrisation. Since the objective need not be convex, convergence of the algorithm does not establish global optimality.

\textbf{Parameters and initial data.}
Unless stated otherwise, the simulations use
\[
\rho=L_0=1,\quad
(\mu_1,\mu_2)=(1,0.7),\quad
(b_1,b_2)=(0.10,0.05),\quad
k_1=k_2=0.05,
\]
\[
K_{11}=K_{22}=0.5,\quad K_{13}=K_{23}=0.3,\quad
(\eta_1,\eta_2)=(2,1.5),\quad
(\nu_1,\nu_2)=(1.5,2.5),
\]
\[
\beta_4=0.3,\quad\beta_6=0.2,\quad
a_j=0.3,\quad q_b=0.4,\quad
\bar\Gamma=(1,1,1).
\]
The initial biomass profiles are
\[
X_1^0(\xi)=0.35+0.1\cos(\pi\xi),\qquad
X_2^0(\xi)=0.30-0.1\cos(\pi\xi),
\]
and the initial substrate profiles and bulk concentrations are
\[
(S_1,S_2,S_3)=(0.5,0.5,1.0).
\]
The default discretisation is \(N=30\) spatial intervals and
\(\Delta t=0.02\). The oxygen supply is chosen to be limiting,
so oxygen depletion produces a stratified active layer.

\subsection{Verification of the solver and analytical bounds}

The numerical trajectories preserve the principal invariant
constraints observed in the analysis: non-negativity of biomass
and substrates, the upper bound on the sum of the active biomass
fractions, and the uniform thickness and substrate bounds. These
tests are consistency checks for the implementation; they do not
replace the analytical invariance and maximum-principle arguments.

\begin{figure}[H]
	\includegraphics[scale=.9]{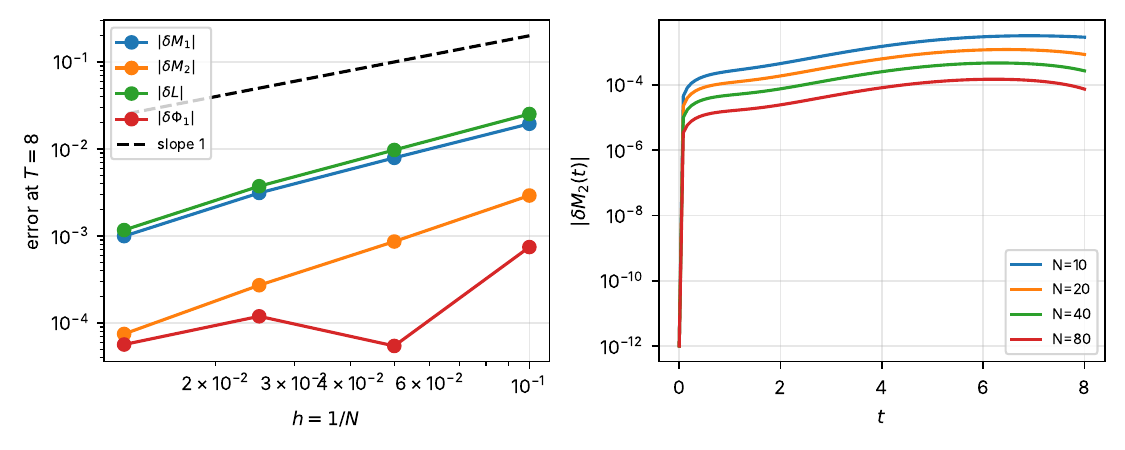}\caption{Convergence of the forward solver against a fine-grid reference. Terminal errors and time history of the mass error.}
	\label{figconv}
\end{figure}

\textbf{Forward convergence.}
The forward solver was compared with a finer-grid reference
solution under a constant oxygen feed. Figure~\ref{figconv}
reports the terminal errors and their evolution over time. The
observed decrease under mesh refinement is consistent with the
first-order accuracy expected from the upwind and IMEX components.
The reference computation is itself numerical, so this test
measures convergence toward the finest computed solution rather
than error relative to an exact solution.
\subsection{Gradient test: validation of Proposition~\ref{thmadj}}\label{subsecthmadj}

\begin{figure}[H]\centering
	\includegraphics[scale=.8]{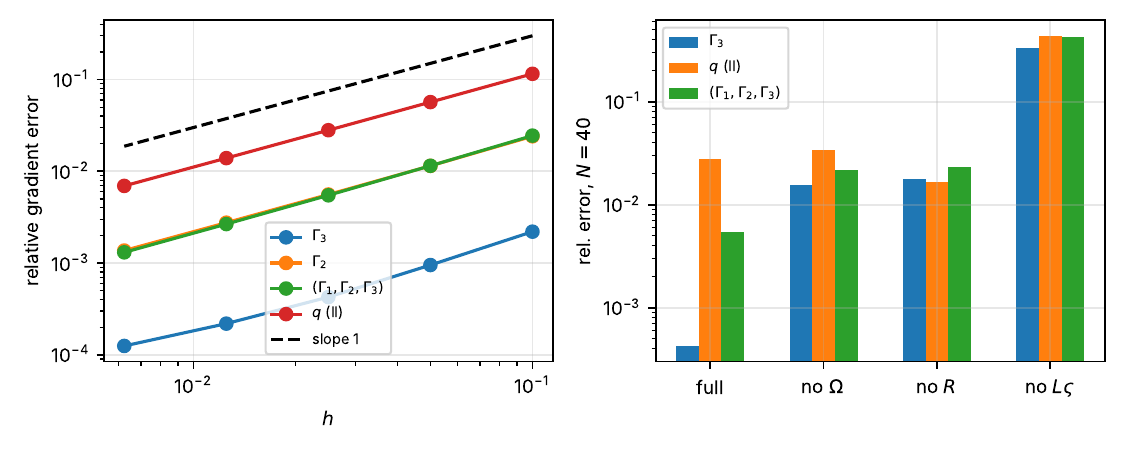}\caption{Adjoint gradient compared with centred finite differences.  Relative error under mesh refinement and sensitivity to removal of the non-local terms.}\label{figgrad}
\end{figure}

The continuous-adjoint gradient was tested against centred
finite differences of the discretised objective for the four
control configurations considered in the study: ammonia feed,
oxygen feed, all three influent concentrations, and dilution.
The tests use smooth reference controls and several perturbation
directions. Figure~\ref{figgrad} shows that the discrepancy
decreases under mesh refinement for each configuration.\\
As before, the comparison is therefore a consistency test between the discretised continuous adjoint and finite differences of the numerical objective.

An additional ablation test was performed by removing, one at a
time, the nonlocal contributions \(\Omega\), \(R\), and
\(L\varsigma\) from \(\Pi\). The resulting loss of agreement
with finite differences confirms that these terms are not
negligible in the gradient calculation. In particular, the
thickness contribution has a substantial effect in the tested
regime. This test supports the complete adjoint formula, including
the dynamic boundary condition and the gradient expression
\eqref{eqgrad}.

\subsection{Extinction by substrate deprivation: Theorem~\ref{thmextinct} and Corollary~\ref{cortime}}

\begin{figure}[H]\centering
	\includegraphics[scale=.6]{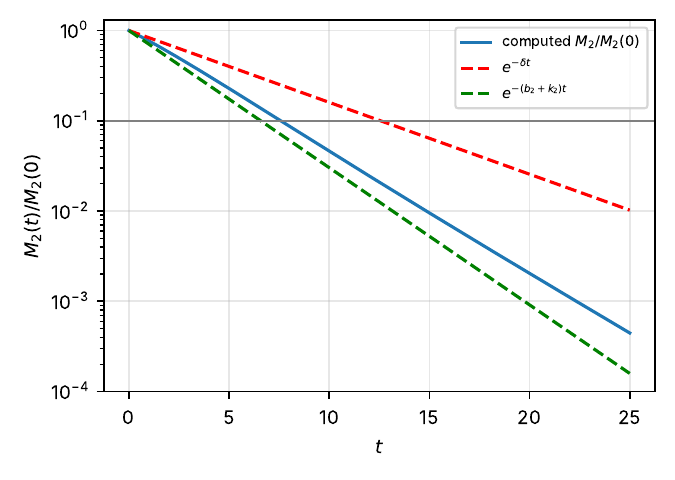}\caption{Decay of the harmful-species mass under deprivation of its private substrate.  Mass trajectory and analytical exponential bounds.}\label{figdecay}
\end{figure}

To test the extinction estimate, the harmful species is assigned
a sufficiently large inactivation rate, and its private substrate
is initially below the threshold \(s_\delta\). The corresponding
influent is set to its lower admissible value. Figure~\ref{figdecay}
shows the resulting decay of the harmful biomass mass together
with the analytical lower and upper exponential bounds. The
computed trajectory remains between these bounds over the
displayed time interval. The parameter sweep in the surface panel
illustrates how the admissible decay rate changes with the
inactivation parameter. These simulations illustrate the
two-sided estimate; the validity of the bounds follows from
Proposition~\ref{proplow} and Theorem~\ref{thmextinct}.
\subsection{Harmful species: optimal control (Problem~\ref{pbharm}, Proposition~\ref{propstarve})}\label{sec14.5harm}

\begin{figure}[H]
	\centering
	\includegraphics[width=.85\linewidth]{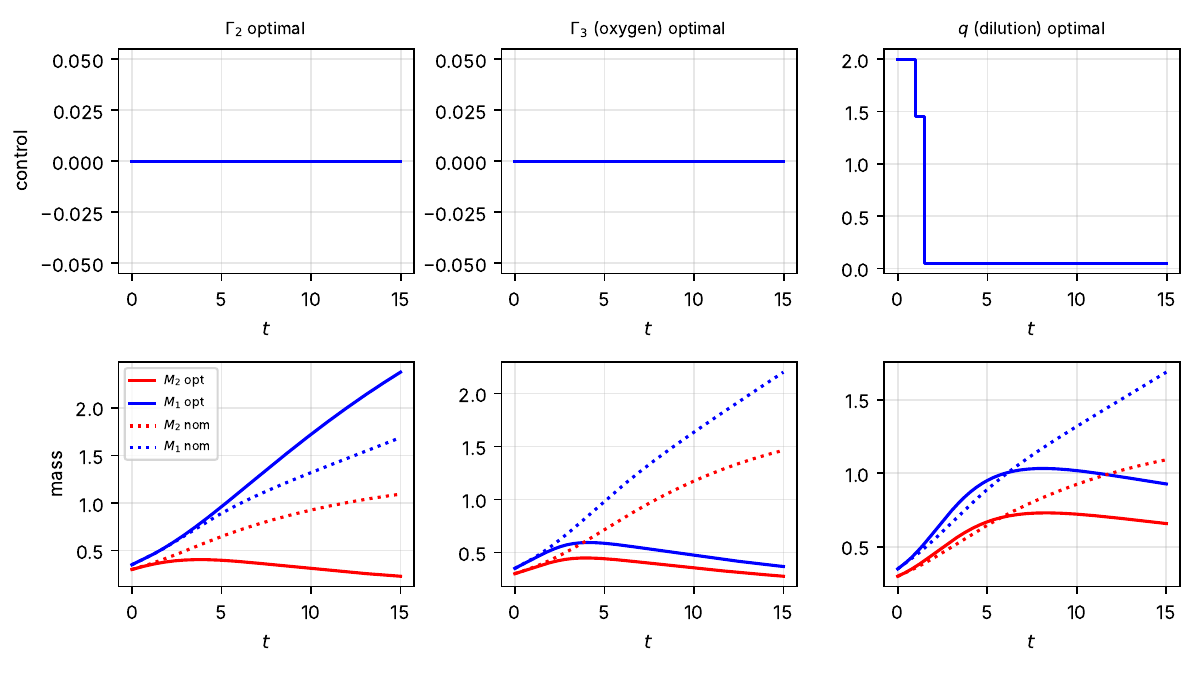}
	\caption{Harmful-species control problem. (a) Optimal controls and corresponding biomass masses for the private-substrate, shared-oxygen, and dilution strategies.}
	\label{figharm}
\end{figure}

\begin{figure}[H]
	\centering
	\includegraphics[width=.85\linewidth]{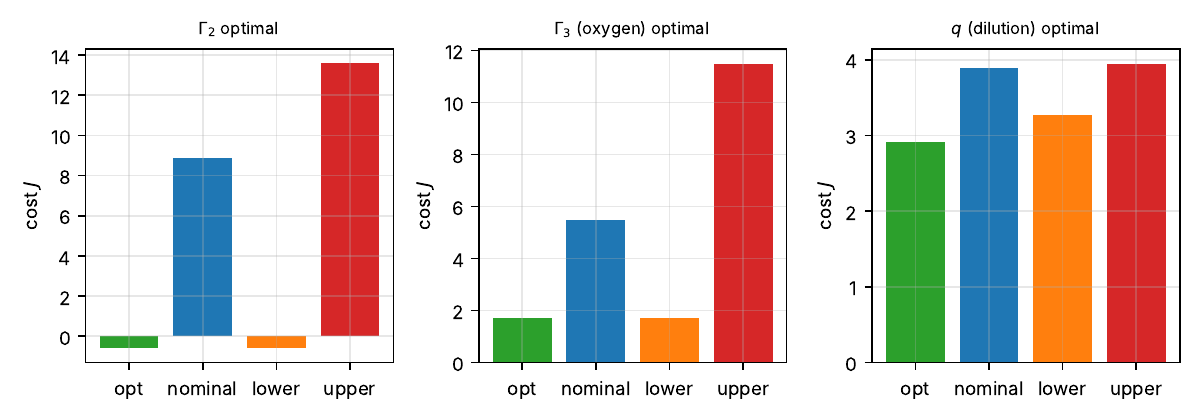}
	\caption{Comparison of the objective values for the optimal, nominal,
		and extreme admissible controls in the three harmful-species
		control configurations.}
	\label{figharmbars}
\end{figure}

We compare three strategies: direct control of the harmful
species' private substrate, control of the shared oxygen supply,
and control of the dilution rate. The running cost penalises the
harmful population and rewards the beneficial population, with
the relative weights adjusted for the control channel. The
results are shown in Figures~\ref{figharm} and
\ref{figharmbars}.

For the private ammonia control, the computed optimum lies at
the lower control bound, in agreement with the starvation
principle. The corresponding adjoint component has the sign
predicted by Proposition~\ref{propstarve}. In contrast, oxygen
deprivation affects both active populations because oxygen is
shared. The dilution strategy exhibits a time-dependent
switching pattern: stronger dilution is favoured early, whereas
a lower dilution rate is selected later. This behaviour reflects
the competition between rapid initial substrate removal and
subsequent maintenance of low bulk concentrations. The mass
curves and biomass space-time plots in Figure~\ref{figharm}
show the distinct effects of the three control channels.

\subsection{Aeration with two beneficial species (Problem~\ref{pbbenef}, Theorem~\ref{thmnec})}\label{secnumaer}

\begin{figure}[H]\centering
	\includegraphics[scale=.7]{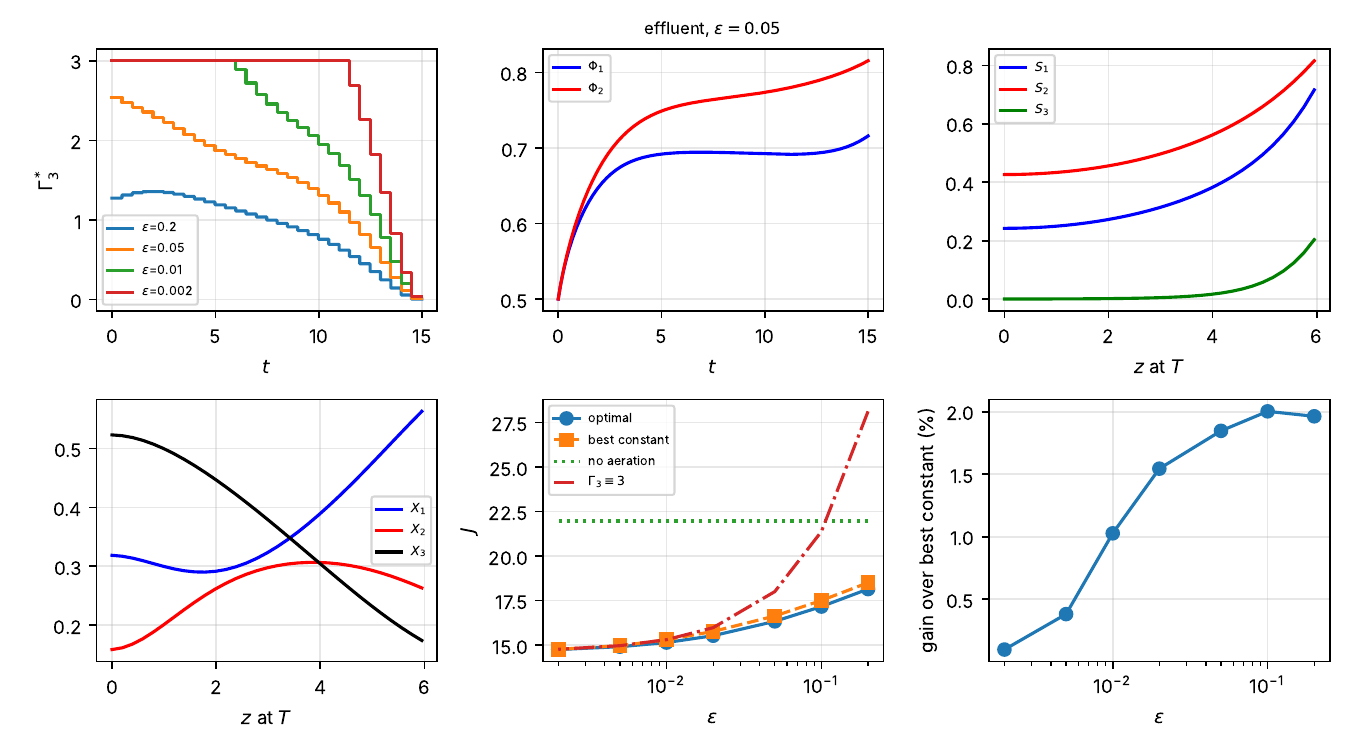}\caption{Aeration problem.  Optimal oxygen-feed profiles, effluent concentrations, terminal substrate and biomass profiles, and objective comparisons.}\label{figaer}
\end{figure}

We next penalise the two effluent substrate concentrations and
the aeration effort, without including a biomass reward. The
oxygen feed is the control. Figure~\ref{figaer} shows that the
computed optimal aeration is generally front-loaded: oxygen is
supplied more strongly early in the horizon and is reduced later.
This is consistent with the fact that early oxygen availability
can influence biomass activity over a longer remaining period,
whereas late aeration has less time to affect the terminal
effluent objective. As the control penalty is reduced, the
optimal profile spends a longer initial interval near its upper
bound, in qualitative agreement with the bang-bang tendency
predicted by the switching-function analysis.

\begin{figure}[H]\centering
	\includegraphics[scale=.8]{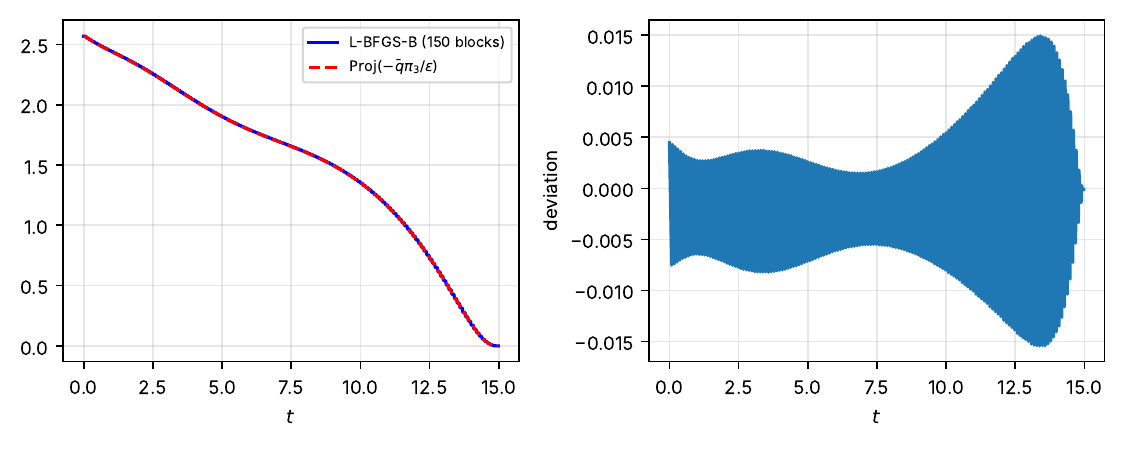}\caption{Optimal aeration obtained by L-BFGS-B and by the adjoint projection formula. Left: Comparison of the two controls and their difference. Right: Projection formula and discrepancy across the tested penalty}\label{figproj}
\end{figure}

The spatial profiles show the expected stratification caused by
oxygen limitation: oxygen is depleted more strongly in the
interior, while the active populations occupy different spatial
regions. The comparison with constant-aeration strategies
indicates that allowing time variation can improve the objective,
although the size of the improvement depends on the penalty
weight and the chosen parameter set.
\textbf{Projection formula test.}
For a finer time parametrisation, the optimal control was compared
with the projection formula \eqref{eqproj} evaluated using the
computed adjoint. Figure~\ref{figproj} shows close agreement
between the two profiles. This provides a useful a posteriori
check of the pointwise optimality condition, although it is not
independent of the adjoint calculation or of the convergence of
the optimisation algorithm.
\subsection{Output controllability (Theorem~\ref{thmoutctrl})}

\begin{figure}[H]
	\includegraphics[scale=.8]{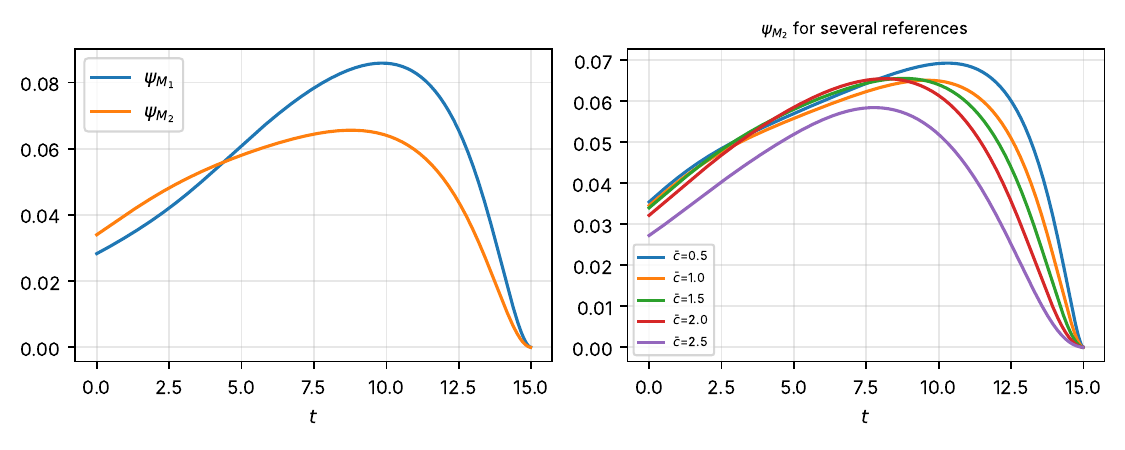}\caption{Influence functions of the oxygen-feed control on the two terminal biomass masses.  Influence functions at the reference control and representative profiles.}\label{figpsi}
\end{figure}

\begin{figure}[H]\includegraphics[scale=.85]{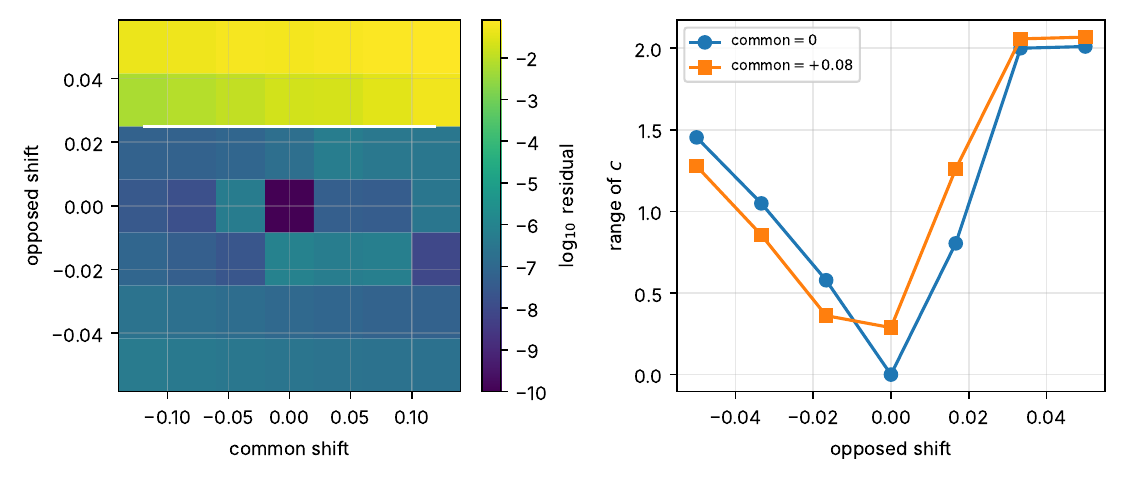}
	\caption{Numerical steering of the two terminal masses by oxygen-feed perturbations. Residuals over the target-shift grid and control ranges along selected directions.}\label{figsteer}
\end{figure}

For a single oxygen-feed control, we compute the influence
functions associated with the terminal masses \(M_1(T)\) and
\(M_2(T)\). Figure~\ref{figpsi} shows that the two functions
have similar time profiles but are not proportional for the
reference control considered. Thus the sufficient condition in
Theorem~\ref{thmoutctrl} is satisfied, although the near
parallelism of the functions indicates that the local output
map is poorly conditioned. This distinction is important:
linear independence gives local surjectivity, but it does not
quantify the size or shape of the reachable neighbourhood.
We also use the two influence functions to construct control
perturbation directions and solve a small finite-dimensional
target-steering problem. The resulting computations, displayed
in Figure~\ref{figsteer}, show that steering is more effective
along directions aligned with the common response of the two
masses than along directions that require them to move in
opposite directions. The observed reachable region is therefore
anisotropic for the tested control and parameter values. This
numerical experiment illustrates the conditioning issue; it
does not alter the local conclusion of Theorem~\ref{thmoutctrl}.

\subsection{Kalman rank of the thin-film model (Theorem~\ref{thmkalman})}

\begin{figure}[H]
	\centering
	\begin{subfigure}{0.9\textwidth}
		\centering
		\includegraphics[width=\textwidth]{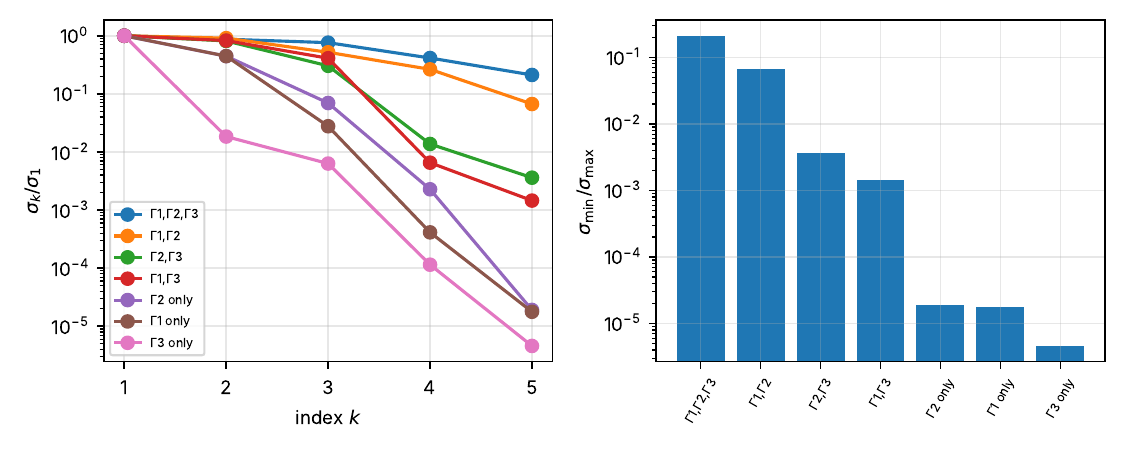}
		\caption{Singular values of the controllability matrix for different control sets.}
	\end{subfigure}
	\vspace{0.3cm}
	\begin{subfigure}{0.9\textwidth}
		\centering
		\includegraphics[width=\textwidth]{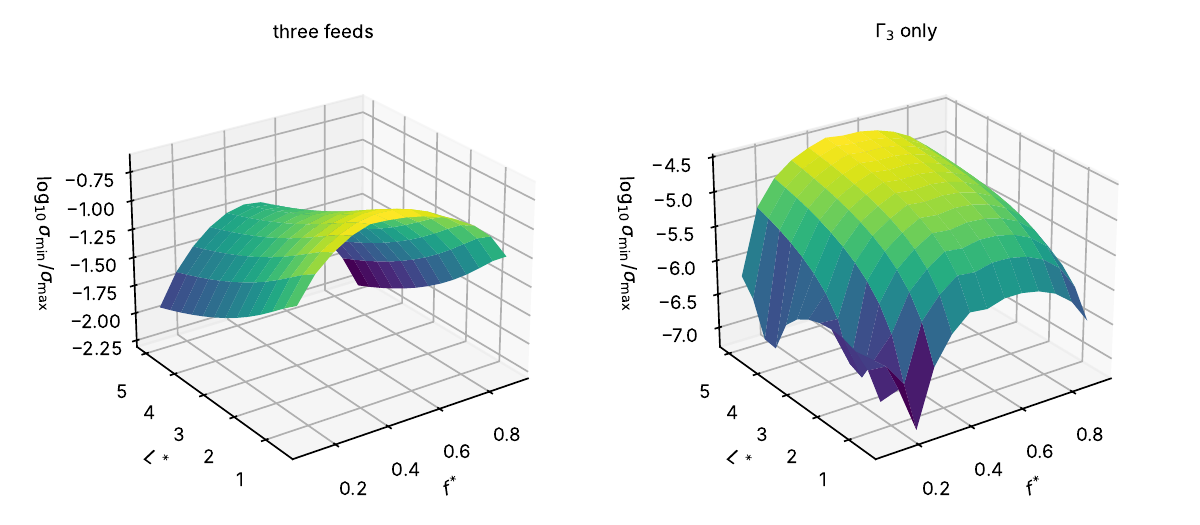}
		\caption{Conditioning over the equilibrium family.}
	\end{subfigure}
	\caption{Controllability of the linearised thin-film model.}
	\label{figkalman}
\end{figure}

The Jacobians of the reduced thin-film system were evaluated at
a break-even equilibrium, and the singular values of the
corresponding controllability matrix were computed for several
subsets of the influent controls. Figure~\ref{figkalman}
confirms full numerical rank for the three-feed configuration,
as predicted by Theorem~\ref{thmkalman}. For some smaller
control sets, the numerical matrix also has full rank, but its
conditioning deteriorates substantially as the number of
available feeds decreases. These latter observations are
numerical and do not establish a general rank result for every
reduced control configuration.

The parameter scan over the equilibrium family further shows
that the conditioning depends on the equilibrium composition
and film thickness. In particular, it deteriorates near
monoculture states, consistently with the loss of rank in
Remark~\ref{remboundary}. This analysis concerns only the
linearised thin-film ODE at the selected equilibria; it does
not establish controllability of the original PDE system.
\subsection{Limitations of the numerical study}\label{subsec14.9lim}

The numerical results should be interpreted within the following
limitations:
\begin{itemize}[leftmargin=*]
	\item The gradient is obtained by discretising the continuous
	adjoint. It is therefore not the exact gradient of the fully
	discrete IMEX objective. A discrete adjoint of the time-stepping
	scheme would remove this optimise-then-discretise discrepancy.
	\item The optimisation tests use a limited set of control
	configurations, parameter values, and initial guesses. The
	computed solutions are numerical candidates and are not
	certificates of global optimality.
	\item The quasi-steady-state elliptic formulation and the
	thin-film ODE are analysed theoretically but are not directly
	compared with the full PDE solver in the present numerical study.
	\item The simulations use illustrative, uncalibrated parameters.
	In particular, the extinction experiment selects an inactivation
	rate that satisfies the hypotheses of Theorem~\ref{thmextinct};
	it should therefore be read as a verification of the mechanism
	under those assumptions, not as a calibrated prediction.
\end{itemize}

\section{Conclusion}
This work has developed an optimal-control framework for a multispecies biofilm model with a free-boundary and dynamic bulk concentrations. The main difficulty is that the controls act through the surrounding liquid, while the biomass evolves inside a domain whose thickness changes with time. By transforming the system to a fixed spatial interval, we obtained a formulation that retains the physical effects of boundary motion while making the analysis more manageable.\\
The mathematical results provide a basis for studying both the evolution of the biofilm and the influence of operating conditions. We established well-posedness and continuity properties for the state system, derived the sensitivity and adjoint equations, and obtained necessary conditions for optimal controls. The adjoint equations account for the non-local dependence of the biomass velocity and for the evolution of the biofilm thickness. Further results describe conditions under which a species can be driven to extinction, identify restrictions on reachability, and examine output controllability through both an adjoint criterion and a reduced thin-film model.\\
The numerical experiments illustrate how these results can inform control choices. Deprivation of a species' private substrate provides a direct way to reduce its biomass, whereas controlling a shared resource such as oxygen also affects the other active population. The aeration experiments show that time-dependent oxygen supply can improve the objective relative to constant-feed strategies for the parameter values considered. The numerical tests also support the consistency of the forward solver and the adjoint calculations, and illustrate the local steering properties of the reduced model.\\

These findings should be read within the limits of the present study. The parameters are illustrative rather than experimentally calibrated, and the computed controls are candidates obtained within a finite-dimensional parametrisation. Moreover, the gradient is based on a discretised continuous adjoint rather than the exact adjoint of the fully discrete scheme. The numerical results therefore demonstrate selected mechanisms and provide computational checks, but they do not establish global optimality or predict the behaviour of a particular treatment plant.

Several questions remain open. The appendix \ref{AppendixC} lists some open problems related to this

\appendix
\section{Explicit partial derivatives}\label{appendixA}
With $m_i'(s)=K_{ii}/(K_{ii}+s)^2$, $o_i'(s)=K_{i3}/(K_{i3}+s)^2$, the derivatives of the growth rates \eqref{eqlam} are
\begin{align*}
	&\pd_{S_1}\lambda_1=\mu_1m_1'(S_1)o_1(S_3),\quad\pd_{S_3}\lambda_1=o_1'(S_3)(\mu_1m_1(S_1)-b_1),\\
	&\pd_{S_2}\lambda_2=\mu_2m_2'(S_2)o_2(S_3),\quad\pd_{S_3}\lambda_2=o_2'(S_3)(\mu_2m_2(S_2)-b_2),\qquad\pd_{S_2}\lambda_1=\pd_{S_1}\lambda_2=0.
\end{align*}
For $g=(\lambda_1X_1+\lambda_2X_2)/\rho$: $\pd_{X_1}g=\lambda_1/\rho$, $\pd_{X_2}g=\lambda_2/\rho$, $\pd_{S_1}g=X_1\pd_{S_1}\lambda_1/\rho$, $\pd_{S_2}g=X_2\pd_{S_2}\lambda_2/\rho$, $\pd_{S_3}g=(X_1\pd_{S_3}\lambda_1+X_2\pd_{S_3}\lambda_2)/\rho$. For $F_i=X_i(\lambda_i-k_i-g)$:
\begin{align*}
	&\pd_{X_1}F_1=\lambda_1-k_1-g-\tfrac{\lambda_1X_1}\rho,\quad\pd_{X_2}F_1=-\tfrac{\lambda_2X_1}\rho,\quad\pd_{X_1}F_2=-\tfrac{\lambda_1X_2}\rho,\quad\pd_{X_2}F_2=\lambda_2-k_2-g-\tfrac{\lambda_2X_2}\rho,\\
	&\pd_{S_j}F_1=X_1(\pd_{S_j}\lambda_1-\pd_{S_j}g),\qquad\pd_{S_j}F_2=X_2(\pd_{S_j}\lambda_2-\pd_{S_j}g).
\end{align*}
For the reactions \eqref{eqsubstrstrate-reactions}:
\begin{align*}
	&\pd_{X_1}H_1=-\eta_1m_1o_1,\ \pd_{S_1}H_1=-\eta_1m_1'o_1X_1,\ \pd_{S_3}H_1=-\eta_1m_1o_1'X_1,\\
	&\pd_{X_2}H_2=-\eta_2m_2o_2,\ \pd_{S_2}H_2=-\eta_2m_2'o_2X_2,\ \pd_{S_3}H_2=-\eta_2m_2o_2'X_2,\\
	&\pd_{X_1}H_3=-(\nu_1m_1+\beta_4)o_1,\ \pd_{X_2}H_3=-(\nu_2m_2+\beta_6)o_2,\ \pd_{S_1}H_3=-\nu_1m_1'o_1X_1,\ \pd_{S_2}H_3=-\nu_2m_2'o_2X_2,\\
	&\pd_{S_3}H_3=-(\nu_1m_1+\beta_4)o_1'X_1-(\nu_2m_2+\beta_6)o_2'X_2,
\end{align*}
and all other first derivatives of $H_j$ vanish. In particular the off-diagonal entries of $\pd_SH$ are nonpositive (Remark~\ref{remmono}), and $\pd_{S_j}\lambda_i\ge0$ when $\mu_im_i(S_i)\ge b_i$.

\section{Computation of the transport term in the adjoint}\label{appendixB}
Let $P\in L^1(0,1)$, $\delta g\in L^\infty(0,1)$ and $\delta w(\xi)=\int_0^\xi\delta g-\xi\int_0^1\delta g$. Then
\[-\int_0^1P\,\delta w\,d\xi=-\int_0^1\delta g(\eta)\Bigl(\int_\eta^1P\,d\xi\Bigr)d\eta+\int_0^1\xi P\,d\xi\int_0^1\delta g\,d\eta=\int_0^1\delta g(\eta)\Omega(\eta)\,d\eta,\]
with $\Omega(\eta)=\int_0^1\xi P\,d\xi-\int_\eta^1P\,d\xi$. Using $\int_\eta^1P=\int_0^1P-\int_0^\eta P$ one gets the equivalent form $\Omega(\eta)=\int_0^\eta P\,d\xi-\int_0^1(1-\xi)P\,d\xi$ used in \eqref{eqOm}. Consistency: $\Omega(1)=\int_0^1\xi P$, $\Omega(0)=-\int_0^1(1-\xi)P$. As a check, $\int_0^1\Omega\,d\eta=\int_0^1\!\int_0^\eta P\,d\xi\,d\eta-\int_0^1(1-\xi)P\,d\xi=0$ by Fubini: the mean of $\Omega$ vanishes, reflecting that a spatially uniform $\delta g\equiv\mathrm{const}$ does not change $w$ in the normalisation $w(1)=0$ combined with the dilation of the coordinate.

\section{Open problems and perspectives}\label{AppendixC}

The results established in this work provide a basis for the optimal control
of a multispecies biofilm model with a free-boundary and dynamic boundary
concentrations. Several questions nevertheless remain open. They concern
the regularity of weak solutions, the structure and stability of optimal
controls, the controllability of the full distributed system, and the
extension of the model to more general physical and operational constraints.
We describe below some directions in which the present analysis could be
extended.

\paragraph{1. Well-posedness for less regular initial biomass profiles.}
The well-posedness result in Section~\ref{sec5well} is established under the regularity
assumptions stated in Assumption~\ref{assdata}. A natural question is whether
the analysis can be extended to initial biomass profiles
\[
X_{i,0}\in L^\infty(0,1),
\qquad i=1,2,3,
\]
without imposing additional spatial Lipschitz regularity. This would require
a formulation of the transport equations that accommodates weak initial
data while retaining sufficient control of the biomass velocity and its
nonlocal dependence on the growth rates. In particular, it would be useful
to determine whether the control-to-state map remains continuous, or even
Lipschitz continuous, in an appropriate weaker topology. Such a result
would enlarge the class of admissible initial biofilm configurations and
make the theory more applicable to spatially irregular biomass
distributions. Related well-posedness and stability theories for transport
equations with weakly regular velocity fields can be found in
\cite{DiPernaLions1989,Ambrosio2004}.

\paragraph{2. Second-order optimality conditions and stability.}
The first-order optimality conditions derived in Section~\ref{sec7adj} provide necessary
conditions for optimality, but they do not establish local uniqueness or
stability of an optimal control. A further step would be to derive
second-order sufficient conditions for the present system. In particular,
one may investigate the coercivity of the second variation
\[
J''(c^*)[h,h]
\]
on the critical cone associated with an optimal control \(c^*\). Such a
condition could provide sufficient criteria for strict local optimality
and stability with respect to perturbations of the initial data and model
parameters. It would also be relevant to the study of the limit
\(\varepsilon\downarrow 0\) in regularised control problems and to the
convergence of optimal controls for the quasi-steady-state formulation
towards those of the full evolution system. Second-order sufficient
conditions and stability questions for PDE-constrained optimal control
problems are discussed, for example, in
\cite{CasasMateos2020,Malanowski1997}.

\paragraph{3. Singular arcs and stronger maximum principles.}
The analysis of Section~\ref{sec8str} identifies conditions under which an optimal
control may contain bang-bang or singular intervals. However, the
genericity of singular arcs is not fully understood. An important question
is whether singular arcs can be excluded under additional assumptions on
the reaction functions, the initial state, or the cost functional. More
precisely, one would like to determine whether the switching function can
vanish on a time interval for a non-exceptional set of admissible data.
This requires a more detailed analysis of the adjoint equations and their
time derivatives. Establishing such a result would clarify when optimal
controls are expected to take only their extreme admissible values and
when genuinely intermediate control levels may occur. The analysis of
singular extremals and higher-order necessary conditions is developed in
\cite{Kelley1964,BonnardChyba2003}.

\paragraph{4. A Pontryagin principle for non-convex and bilinear control
	sets.}
The optimality conditions obtained here rely on the structure of the
admissible control set. A more general treatment is needed for non-convex
control constraints and for controls entering the state equations
bilinearly, such as the pair \((q,\Gamma)\) considered in
Remark~\ref{rempmp}. In this setting, convex perturbations of an optimal control
may no longer be sufficient to derive the full pointwise maximum
condition. A possible approach is to use needle variations, which replace
the control on short time intervals and can provide first-order necessary
conditions without requiring convexity of the admissible set. Developing
this argument for the present system would extend the optimality theory
to a wider class of operating strategies. The maximum principle and
needle-variation techniques for optimal control problems are treated in
\cite{Pontryagin1962,DmitrukOsmolovskii2016}.

\paragraph{5. Controllability of the full linearised PDE system.}
Sections~\ref{sec12each} and~\ref{sec13kalman} establish reachability and output-controllability
properties for selected reduced or finite-dimensional descriptions.
The corresponding question for the full linearised PDE system remains
open. In particular, it is not known under which conditions a scalar
boundary control can steer the coupled substrate and biomass dynamics
towards a prescribed target. The difficulty comes from the interaction
between the parabolic substrate equations, the dynamic boundary
concentrations, and the nonlocal biomass velocity. A possible strategy
would be to establish an observability inequality for the adjoint system.
Carleman estimates adapted to the dynamic boundary condition, or a
moment method for the coupled parabolic-ODE structure, may provide
suitable tools. Such an analysis would determine whether the
controllability properties found in the reduced models persist in the
spatially distributed system. Related controllability and observability
methods for parabolic systems with dynamic boundary conditions are
developed in \cite{ZhangYinGao2019,JakhoukhManiar2024}.

\paragraph{6. Biofilm models with attachment and detachment.}
The present analysis assumes that the attachment and detachment term
vanishes, so that the outer boundary is a material boundary. A more
general model should include non-zero attachment or detachment, for
example a detachment law of the form \cite{Balike2}
\[
\sigma_d(L)=\kappa L^2,
\qquad \kappa>0.
\]
In this case, the thickness equation is modified to
\[
\dot L = L\overline{g}-\kappa L^2,
\]
where \(\overline{g}\) denotes the spatially averaged net growth rate.
The change of variables to a fixed spatial interval can still be used,
but the relative biomass velocity and the adjoint equation must be
modified to account for the additional boundary contribution. From a
control perspective, detachment may also introduce a new operating
mechanism, for instance through a shear-dependent detachment rate.
A rigorous analysis of this extended model would therefore allow the
theory to address control strategies that combine substrate supply,
aeration and mechanical removal of biomass. Biofilm models incorporating
attachment and detachment, as well as mathematical descriptions of
biofilm detachment, are considered in
\cite{WannerReichert1996,DAcuntoFrunzoMattei2016,Stewart1993}.

\paragraph{7. State constraints and operational requirements.}
The admissible controls considered in this work are constrained by
pointwise bounds, but the state variables are not subject to general
path-wise constraints. In practical applications, however, the bulk
concentrations may need to satisfy regulatory or process requirements,
such as
\[
\Phi_j(t)\leq \Phi_j^{\mathrm{reg}}
\qquad\text{for almost every }t\in(0,T).
\]
Other relevant constraints may involve lower bounds on oxygen
concentration, limits on biofilm thickness, or restrictions on the
biomass composition. Incorporating such conditions into the optimisation
problem is not straightforward. State constraints may generate
measure-valued Lagrange multipliers and additional measure-valued
terms in the adjoint equations. Establishing an appropriate existence
theory and deriving the corresponding necessary optimality conditions
would be an important step towards the use of the model in applications
where treatment performance and regulatory limits must be satisfied
simultaneously. The treatment of state constraints and their associated
multipliers in optimal control problems is discussed in
\cite{CasasMateosVexler2014,Malanowski1997}.

\paragraph{8. Numerical approximation and model validation.}
The numerical study in Section~\ref{secnum} uses illustrative parameters and a
gradient obtained by discretising the continuous adjoint. A useful
computational extension would be to derive and implement the exact
discrete adjoint of the fully discrete IMEX scheme. This would provide
the gradient of the numerical objective itself and remove the
optimise-then-discretise discrepancy discussed in Section~\ref{subsec14.9lim}.
Further work should also investigate mesh and time-step convergence
over a wider range of control configurations and compare the
quasi-steady-state and thin-film reductions directly with simulations
of the full PDE system. Finally, calibration against experimental
biofilm data is needed before the computed control strategies can be
used to make quantitative predictions for a particular treatment
process. The numerical treatment of PDE-constrained optimisation and
adjoint-based gradient computation is discussed in
\cite{HinzeEtAl2009,GilesPierce2000}, while model calibration using
experimental biofilm data is considered in
\cite{BrockmannEtAl2013}.

\bibliographystyle{plain}
\bibliography{bibliography}

@article{WG,
  author  = {Wanner, O. and Gujer, W.},
  title   = {A multispecies biofilm model},
  journal = {Biotechnology and Bioengineering},
  volume  = {28},
  number  = {3},
  pages   = {314--328},
  year    = {1986},
  doi     = {10.1002/bit.260280304}
}

@misc{Balike1,
  author       = {Balike, D. Z..},
  title        = {Long-time behavior analysis of a hyperbolic-parabolic free-boundary probelm in biofilm dynamics },
  year         = {2025},
  eprint       = {2411.16977},
  archivePrefix = {arXiv},
  primaryClass = {math.AP},
  url          = {https://arxiv.org/abs/2411.16977}
}

@misc{Balike2,
  author       = {Balike, D. Z.},
  title        = {Existence results for a biofilm free-boundary
                  problem with dominant detachment},
  year         = {2025},
  eprint       = {2511.00495},
  archivePrefix = {arXiv},
  primaryClass = {math.AP},
  url          = {https://arxiv.org/abs/2511.00495}
}

@article{DF,
  author  = {D'Acunto, B. and Frunzo, L.},
  title   = {Qualitative analysis and simulations of a free
             boundary problem for multispecies biofilm models},
  journal = {Mathematical and Computer Modelling},
  volume  = {53},
  number  = {9--10},
  pages   = {1596--1606},
  year    = {2011},
  doi     = {10.1016/j.mcm.2010.12.024}
}

@article{Mattei,
  author  = {Mattei, M. R. and Frunzo, L. and D'Acunto, B.
             and Pechaud, Y. and Pirozzi, F. and Esposito, G.},
  title   = {Continuum and discrete approach in modeling biofilm
             development and structure: a review},
  journal = {Journal of Mathematical Biology},
  volume  = {76},
  pages   = {945--1003},
  year    = {2018}
}

@article{Bayen,
  author  = {Bayen, T. and Harmand, J. and Sebbah, M.},
  title   = {Time-optimal control of concentration changes in
             the chemostat with one single species},
  journal = {Applied Mathematical Modelling},
  volume  = {50},
  pages   = {257--278},
  year    = {2017},
  doi     = {10.1016/j.apm.2017.05.037}
}

@misc{Akber,
  author       = {Akber, R. and Khan, A.},
  title        = {Mathematical modeling of biofilm eradication
                  using optimal control},
  year         = {2025},
  eprint       = {2512.17825},
  archivePrefix = {arXiv},
  url          = {https://arxiv.org/abs/2512.17825}
}

@book{Pont,
  author    = {Pontryagin, L. S. and Boltyanskii, V. G.
               and Gamkrelidze, R. V. and Mishchenko, E. F.},
  title     = {The Mathematical Theory of Optimal Processes},
  publisher = {Interscience Publishers},
  address   = {New York},
  year      = {1962}
}

@book{Troltzsch,
  author    = {Tr{\"o}ltzsch, F.},
  title     = {Optimal Control of Partial Differential Equations:
               Theory, Methods and Applications},
  publisher = {American Mathematical Society},
  address   = {Providence, RI},
  series    = {Graduate Studies in Mathematics},
  volume    = {112},
  year      = {2010},
  isbn      = {978-0-8218-4904-0}
}

@article{Casas,
  author  = {Casas, E.},
  title   = {Pontryagin's principle for state-constrained boundary
             control problems of semilinear parabolic equations},
  journal = {SIAM Journal on Control and Optimization},
  volume  = {35},
  number  = {4},
  pages   = {1297--1327},
  year    = {1997},
  doi     = {10.1137/S0363012995284487}
}

@article{Simon,
  author  = {Simon, J.},
  title   = {Compact sets in the space {$L^p(0,T;B)$}},
  journal = {Annali di Matematica Pura ed Applicata},
  volume  = {146},
  pages   = {65--96},
  year    = {1987},
  doi     = {10.1007/BF01762360}
}

@book{Coron,
  author    = {Coron, J.-M.},
  title     = {Control and Nonlinearity},
  publisher = {American Mathematical Society},
  address   = {Providence, RI},
  series    = {Mathematical Surveys and Monographs},
  volume    = {136},
  year      = {2007},
  isbn      = {978-0-8218-3663-8}
}

@article{Filippov1962,
  author  = {Filippov, A. F.},
  title   = {On certain questions in the theory of optimal control},
  journal = {SIAM Journal on Control},
  volume  = {1},
  number  = {1},
  pages   = {76--84},
  year    = {1962},
  doi     = {10.1137/0301006}
}

@book{Cesari1983,
  author    = {Cesari, Lamberto},
  title     = {Optimization---Theory and Applications:
               Problems with Ordinary Differential Equations},
  publisher = {Springer-Verlag},
  address   = {New York},
  series    = {Applications of Mathematics},
  year      = {1983}
}

@book{Warga1972,
  author    = {Warga, Jack},
  title     = {Optimal Control of Differential and
               Functional Equations},
  publisher = {Academic Press},
  address   = {New York},
  year      = {1972}
}

@book{FlemingRishel1975,
  author    = {Fleming, Wendell H. and Rishel, Raymond W.},
  title     = {Deterministic and Stochastic Optimal Control},
  publisher = {Springer-Verlag},
  address   = {Berlin},
  series    = {Applications of Mathematics},
  year      = {1975}
}

@article{EliasBanin2012,
  author  = {Elias, Sivan and Banin, Ehud},
  title   = {Multi-species biofilms: living with friendly neighbors},
  journal = {FEMS Microbiology Reviews},
  volume  = {36},
  number  = {5},
  pages   = {990--1004},
  year    = {2012},
  doi     = {10.1111/j.1574-6976.2012.00325.x}
}

@article{RenduelesGhigo2015,
  author  = {Rendueles, Olaya and Ghigo, Jean-Marc},
  title   = {Mechanisms of Competition in Biofilm Communities},
  journal = {Microbiology Spectrum},
  volume  = {3},
  number  = {3},
  year    = {2015},
  doi     = {10.1128/microbiolspec.MB-0009-2014}
}

@phdthesis{Weijers2000,
  author  = {Weijers, Stefan Richard},
  title   = {Modelling, Identification and Control of Activated
             Sludge Plants for Nitrogen Removal},
  school  = {Eindhoven University of Technology},
  address = {Eindhoven, The Netherlands},
  year    = {2000},
  doi     = {10.6100/IR534737}
}

@article{d2017continuum,
  author  = {D'Acunto, Berardino and Frunzo, Luigi
             and Mattei, Maria Rosaria},
  title   = {Continuum approach to mathematical modelling
             of multispecies biofilms},
  journal = {Ricerche di Matematica},
  volume  = {66},
  number  = {1},
  pages   = {153--169},
  year    = {2017},
  publisher = {Springer},
  doi     = {10.1007/s11587-016-0294-8}
}

@article{HreizLatifiRoche2015,
  author  = {Hreiz, Rainier and Latifi, M. A. and Roche, Nicolas},
  title   = {Optimal design and operation of activated sludge
             processes: State-of-the-art},
  journal = {Chemical Engineering Journal},
  volume  = {281},
  pages   = {900--920},
  year    = {2015},
  doi     = {10.1016/j.cej.2015.06.125}
}

@article{frunzo2023qualitative,
  author  = {Frunzo, Luigi and Luongo, Vincenzo
             and Mattei, Maria Rosaria and Tenore, Alberto},
  title   = {Qualitative analysis and simulations of the biological
             fouling problem on filtration membranes},
  journal = {Partial Differential Equations in Applied Mathematics},
  volume  = {8},
  pages   = {100557},
  year    = {2023},
  publisher = {Elsevier},
  doi     = {10.1016/j.padiff.2023.100557}
}

@article{d2018moving,
  author  = {D'Acunto, Berardino and Frunzo, Luigi
             and Mattei, Maria Rosaria},
  title   = {Moving boundary problem for the detachment
             in multispecies biofilms},
  journal = {Ricerche di Matematica},
  volume  = {67},
  number  = {2},
  pages   = {683--698},
  year    = {2018},
  publisher = {Springer},
  doi     = {10.1007/s11587-017-0333-0}
}

@article{ChenEtAl2022,
  author  = {Chen, Yingsong and Zhang, Huijie and Yin, Yufang
             and Zeng, Feng and Cui, Zhouping},
  title   = {Smart energy savings for aeration control in
             wastewater treatment},
  journal = {Energy Reports},
  volume  = {8},
  pages   = {1711--1721},
  year    = {2022},
  doi     = {10.1016/j.egyr.2022.02.038}
}

@article{frunzo2017qualitative,
  author  = {Frunzo, Luigi and Mattei, Maria Rosaria},
  title   = {Qualitative analysis of the invasion free boundary
             problem in biofilms},
  journal = {Ricerche di Matematica},
  volume  = {66},
  number  = {1},
  pages   = {171--188},
  year    = {2017},
  publisher = {Springer},
  doi     = {10.1007/s11587-016-0295-7}
}

@article{Aubin1963,
  author  = {Aubin, Jean-Pierre},
  title   = {Un th{\'e}or{\`e}me de compacit{\'e}},
  journal = {Comptes Rendus de l'Acad{\'e}mie des Sciences de Paris},
  volume  = {256},
  pages   = {5042--5044},
  year    = {1963}
}

@book{Brezis2011,
  author    = {Brezis, Haim},
  title     = {Functional Analysis, Sobolev Spaces and
               Partial Differential Equations},
  publisher = {Springer},
  address   = {New York},
  series    = {Universitext},
  year      = {2011},
  doi       = {10.1007/978-0-387-70914-7}
}

@book{Troeltzsch2010,
  author    = {Tr{\"o}ltzsch, Fredi},
  title     = {Optimal Control of Partial Differential Equations:
               Theory, Methods and Applications},
  publisher = {American Mathematical Society},
  address   = {Providence, Rhode Island},
  series    = {Graduate Studies in Mathematics},
  volume    = {112},
  year      = {2010},
  isbn      = {978-0-8218-4904-0}
}

@article{Yamamoto2009,
  author  = {Yamamoto, Masahiro},
  title   = {Carleman estimates for parabolic equations
             and applications},
  journal = {Inverse Problems},
  volume  = {25},
  number  = {12},
  pages   = {123013},
  year    = {2009},
  doi     = {10.1088/0266-5611/25/12/123013}
}

@article{Vessella2008,
  author  = {Vessella, Sergio},
  title   = {Quantitative estimates of unique continuation for
             parabolic equations, determination of unknown
             time-varying boundaries and optimal stability estimates},
  journal = {Inverse Problems},
  volume  = {24},
  number  = {2},
  pages   = {023001},
  year    = {2008},
  doi     = {10.1088/0266-5611/24/2/023001}
}

@book{Hormander1985,
  author    = {H{\"o}rmander, Lars},
  title     = {The Analysis of Linear Partial Differential
               Operators III: Pseudo-Differential Operators},
  series    = {Grundlehren der mathematischen Wissenschaften},
  volume    = {274},
  publisher = {Springer},
  address   = {Berlin},
  year      = {1985}
}

@article{LeRousseauLebeau2012,
  author  = {Le Rousseau, J{\'e}r{\^o}me and Lebeau, Gilles},
  title   = {On Carleman estimates for elliptic and parabolic
             operators. Applications to unique continuation
             and control of parabolic equations},
  journal = {ESAIM: Control, Optimisation and Calculus of Variations},
  volume  = {18},
  number  = {3},
  pages   = {712--747},
  year    = {2012},
  doi     = {10.1051/cocv/2011168}
}

@book{Dacorogna2008,
  author    = {Dacorogna, Bernard},
  title     = {Direct Methods in the Calculus of Variations},
  edition   = {2},
  publisher = {Springer},
  address   = {New York},
  series    = {Applied Mathematical Sciences},
  volume    = {78},
  year      = {2008},
  doi       = {10.1007/978-0-387-55249-1}
}

@book{AdamsFournier2003,
  author    = {Adams, Robert A. and Fournier, John J. F.},
  title     = {Sobolev Spaces},
  edition   = {2},
  publisher = {Academic Press},
  address   = {Amsterdam},
  year      = {2003},
  series    = {Pure and Applied Mathematics},
  volume    = {140}
}

@book{Evans2010,
  author    = {Evans, Lawrence C.},
  title     = {Partial Differential Equations},
  edition   = {2},
  publisher = {American Mathematical Society},
  address   = {Providence, RI},
  series    = {Graduate Studies in Mathematics},
  volume    = {19},
  year      = {2010},
  isbn      = {978-0-8218-4974-3}
}

@book{Lions1969,
  author    = {Lions, Jacques-Louis},
  title     = {Quelques m{\'e}thodes de r{\'e}solution
               des probl{\`e}mes aux limites non lin{\'e}aires},
  publisher = {Dunod and Gauthier-Villars},
  address   = {Paris},
  year      = {1969}
}

@book{Lions1971,
  author    = {Lions, Jacques-Louis},
  title     = {Optimal Control of Systems Governed
               by Partial Differential Equations},
  publisher = {Springer-Verlag},
  address   = {Berlin},
  series    = {Grundlehren der mathematischen Wissenschaften},
  volume    = {170},
  year      = {1971},
  doi       = {10.1007/978-3-642-65026-0}
}

@book{Smith,
  author    = {Smith, Hal L. and Waltman, Paul},
  title     = {The Theory of the Chemostat},
  publisher = {Cambridge University Press},
  address   = {Cambridge},
  series    = {Cambridge Studies in Mathematical Biology},
  volume    = {13},
  year      = {1995},
  doi       = {10.1017/CBO9780511530043}
}

@article{Picioreanu2004,
  author  = {Picioreanu, Cristian and Kreft, Jan-Ulrich
             and van Loosdrecht, Mark C. M.},
  title   = {Particle-Based Multidimensional Multispecies
             Biofilm Model},
  journal = {Applied and Environmental Microbiology},
  volume  = {70},
  number  = {5},
  pages   = {3024--3040},
  year    = {2004},
  doi     = {10.1128/AEM.70.5.3024-3040.2004}
}

@article{Skoneczny2022,
  author  = {Skoneczny, Szymon and Cioch-Skoneczny, Monika},
  title   = {Approximate Models of Microbiological Processes
             in a Biofilm Formed on Fine Spherical Particles},
  journal = {Processes},
  volume  = {10},
  number  = {1},
  pages   = {48},
  year    = {2022},
  doi     = {10.3390/pr10010048}
}

@article{Abbas2012,
  author  = {Abbas, Fazal and Sudarsan, Rangarajan
             and Eberl, Hermann J.},
  title   = {Longtime Behavior of One-Dimensional Biofilm
             Models with Shear Dependent Detachment Rates},
  journal = {Mathematical Biosciences and Engineering},
  volume  = {9},
  number  = {2},
  pages   = {215--239},
  year    = {2012},
  doi     = {10.3934/mbe.2012.9.215}
}

@article{Gadani1993,
  author  = {Gadani, Vincent and Villon, Pierre
             and Manem, Jacques and Rittmann, Bruce E.},
  title   = {A New Method to Solve a Non-Steady-State
             Multispecies Biofilm Model},
  journal = {Bulletin of Mathematical Biology},
  volume  = {55},
  number  = {6},
  pages   = {1039--1061},
  year    = {1993},
  doi     = {10.1016/S0092-8240(05)80165-X}
}

@book{Hinze2009,
  author    = {Hinze, Michael and Pinnau, Ren{\'e}
               and Ulbrich, Michael and Ulbrich, Stefan},
  title     = {Optimization with PDE Constraints},
  series    = {Mathematical Modelling: Theory and Applications},
  volume    = {23},
  publisher = {Springer},
  address   = {Dordrecht},
  year      = {2009},
  doi       = {10.1007/978-1-4020-8839-1}
}

@article{KarlNeitzelWachsmuth2020,
  author  = {Karl, Veronika and Neitzel, Ira
             and Wachsmuth, Daniel},
  title   = {A Lagrange multiplier method for semilinear
             elliptic state constrained optimal control problems},
  journal = {Computational Optimization and Applications},
  volume  = {77},
  number  = {3},
  pages   = {831--869},
  year    = {2020},
  doi     = {10.1007/s10589-020-00223-w}
}

@article{Wang2004,
  author  = {Wang, Gengsheng},
  title   = {The existence of time optimal control of
             semilinear parabolic equations},
  journal = {Systems \& Control Letters},
  volume  = {53},
  number  = {3--4},
  pages   = {171--175},
  year    = {2004},
  doi     = {10.1016/j.sysconle.2004.04.002}
}

@article{Eppler1993,
  author  = {Eppler, K.},
  title   = {On the Existence of Optimal Solutions for
             Time-Optimal Semilinear Parabolic Boundary
             Control Problems},
  journal = {Zeitschrift f{\"u}r Analysis und ihre Anwendungen},
  volume  = {12},
  number  = {1},
  pages   = {153--169},
  year    = {1993},
  doi     = {10.4171/ZAA/574}
}

@book{Sontag1998,
  author    = {Sontag, Eduardo D.},
  title     = {Mathematical Control Theory:
               Deterministic Finite Dimensional Systems},
  edition   = {2},
  series    = {Texts in Applied Mathematics},
  volume    = {6},
  publisher = {Springer},
  address   = {New York},
  year      = {1998},
  doi       = {10.1007/978-1-4612-0577-7}
}

@article{Kalman1960,
  author  = {Kalman, Rudolf E.},
  title   = {On the General Theory of Control Systems},
  journal = {Proceedings of the First International Congress
             of the International Federation of Automatic Control},
  volume  = {1},
  pages   = {481--492},
  year    = {1960}
}

@book{HundsdorferVerwer2003,
  author    = {Hundsdorfer, Willem and Verwer, Jan G.},
  title     = {Numerical Solution of Time-Dependent
               Advection-Diffusion-Reaction Equations},
  series    = {Springer Series in Computational Mathematics},
  volume    = {33},
  publisher = {Springer},
  address   = {Berlin and Heidelberg},
  year      = {2003},
  doi       = {10.1007/978-3-662-09017-6}
}

@article{ByrdLuNocedalZhu1995,
  author  = {Byrd, Richard H. and Lu, Peihuang
             and Nocedal, Jorge and Zhu, Ciyou},
  title   = {A Limited Memory Algorithm for Bound Constrained
             Optimization},
  journal = {SIAM Journal on Scientific Computing},
  volume  = {16},
  number  = {5},
  pages   = {1190--1208},
  year    = {1995},
  doi     = {10.1137/0916069}
}

@book{Pao1992,
  author    = {Pao, Chia-Ven},
  title     = {Nonlinear Parabolic and Elliptic Equations},
  publisher = {Plenum Press},
  address   = {New York},
  year      = {1992},
  doi       = {10.1007/978-1-4615-3034-3}
}

@book{Lieberman1996,
  author    = {Lieberman, Gary M.},
  title     = {Second Order Parabolic Differential Equations},
  publisher = {World Scientific},
  address   = {Singapore},
  year      = {1996},
  doi       = {10.1142/3302}
}

@book{Kreyszig1978,
  author    = {Kreyszig, Erwin},
  title     = {Introductory Functional Analysis with Applications},
  publisher = {John Wiley \& Sons},
  address   = {New York},
  year      = {1978},
  isbn      = {978-0-471-03729-3}
}

@book{HornJohnson2012,
  author    = {Horn, Roger A. and Johnson, Charles R.},
  title     = {Matrix Analysis},
  edition   = {2},
  publisher = {Cambridge University Press},
  address   = {Cambridge},
  year      = {2012},
  doi       = {10.1017/CBO9781139020411}
}

@book{HofbauerSigmund1998,
  author    = {Hofbauer, Josef and Sigmund, Karl},
  title     = {Evolutionary Games and Population Dynamics},
  publisher = {Cambridge University Press},
  address   = {Cambridge},
  year      = {1998},
  doi       = {10.1017/CBO9781139173179}
}

@article{Stoodley2002,
  author  = {Stoodley, Paul and Sauer, Karin
             and Davies, D. G. and Costerton, J. W.},
  title   = {Biofilms as complex differentiated communities},
  journal = {Annual Review of Microbiology},
  volume  = {56},
  pages   = {187--209},
  year    = {2002},
  doi     = {10.1146/annurev.micro.56.012302.160705}
}

@article{Flemming2016,
  author  = {Flemming, Hans-Curt and Wingender, Jost
             and Szewzyk, Ulrich and Steinberg, Peter
             and Rice, Scott A. and Kjelleberg, Staffan},
  title   = {Biofilms: an emergent form of bacterial life},
  journal = {Nature Reviews Microbiology},
  volume  = {14},
  pages   = {563--575},
  year    = {2016},
  doi     = {10.1038/nrmicro.2016.94}
}

@article{DiPernaLions1989,
  author  = {DiPerna, Ronald J. and Lions, Pierre-Louis},
  title   = {Ordinary differential equations, transport theory and {Sobolev} spaces},
  journal = {Inventiones Mathematicae},
  volume  = {98},
  number  = {3},
  pages   = {511--547},
  year    = {1989},
  doi     = {10.1007/BF01393835}
}

@article{Ambrosio2004,
  author  = {Ambrosio, Luigi},
  title   = {Transport equation and {Cauchy} problem for {BV} vector fields},
  journal = {Inventiones Mathematicae},
  volume  = {158},
  number  = {2},
  pages   = {227--260},
  year    = {2004},
  doi     = {10.1007/s00222-004-0367-2}
}

@article{CasasMateos2020,
  author  = {Casas, Eduardo and Mateos, Mariano},
  title   = {Critical cones for sufficient second order conditions in {PDE} constrained optimization},
  journal = {SIAM Journal on Optimization},
  volume  = {30},
  number  = {1},
  pages   = {585--603},
  year    = {2020},
  doi     = {10.1137/19M1258244}
}

@article{Malanowski1997,
  author  = {Malanowski, Kazimierz},
  title   = {Sufficient optimality conditions for optimal control subject to state constraints},
  journal = {SIAM Journal on Control and Optimization},
  volume  = {35},
  number  = {1},
  pages   = {205--227},
  year    = {1997},
  doi     = {10.1137/S0363012994267637}
}

@article{Kelley1964,
  author  = {Kelley, Henry J.},
  title   = {A transformation approach to singular subarcs in optimal trajectory and control problems},
  journal = {Journal of the Society for Industrial and Applied Mathematics, Series A: Control},
  volume  = {2},
  number  = {2},
  pages   = {234--240},
  year    = {1964},
  doi     = {10.1137/0302021}
}

@book{BonnardChyba2003,
  author    = {Bonnard, Bernard and Chyba, Monique},
  title     = {Singular Trajectories and Their Role in Control Theory},
  series    = {Math{\'e}matiques \& Applications},
  volume    = {40},
  publisher = {Springer},
  address   = {Berlin, Heidelberg},
  year      = {2003},
  doi       = {10.1007/978-3-540-444ೇತ್ರ}
}

@book{Pontryagin1962,
  author    = {Pontryagin, Lev S. and Boltyanskii, Vladimir G. and
               Gamkrelidze, Revaz V. and Mishchenko, Evgenii F.},
  title     = {The Mathematical Theory of Optimal Processes},
  publisher = {Interscience Publishers},
  address   = {New York},
  year      = {1962}
}

@article{DmitrukOsmolovskii2016,
  author  = {Dmitruk, Andrei V. and Osmolovskii, Nikolai P.},
  title   = {On the proof of {Pontryagin's} maximum principle by means of needle variations},
  journal = {Journal of Mathematical Sciences},
  volume  = {218},
  number  = {5},
  pages   = {581--598},
  year    = {2016},
  doi     = {10.1007/s10958-016-3044-2}
}

@article{ZhangYinGao2019,
  author  = {Zhang, Muming and Yin, Jingxue and Gao, Hang},
  title   = {Insensitizing controls for the parabolic equations with dynamic boundary conditions},
  journal = {Journal of Mathematical Analysis and Applications},
  volume  = {475},
  number  = {1},
  pages   = {861--873},
  year    = {2019},
  doi     = {10.1016/j.jmaa.2019.02.077}
}

@article{JakhoukhManiar2024,
  author  = {Jakhoukh, Mariem and Maniar, Lahcen},
  title   = {Null controllability for parabolic systems with dynamic boundary conditions},
  journal = {Evolution Equations and Control Theory},
  volume  = {13},
  number  = {2},
  pages   = {400--420},
  year    = {2024},
  doi     = {10.3934/eect.2023051}
}

@article{WannerReichert1996,
  author  = {Wanner, O. and Reichert, P.},
  title   = {Mathematical modeling of mixed-culture biofilms},
  journal = {Biotechnology and Bioengineering},
  volume  = {49},
  number  = {2},
  pages   = {172--184},
  year    = {1996},
  doi     = {10.1002/(SICI)1097-0290(19960120)49:2<172::AID-BIT6>3.0.CO;2-N}
}

@article{DAcuntoFrunzoMattei2016,
  author  = {D'Acunto, Berardino and Frunzo, Luigi and Mattei, Maria Rosaria},
  title   = {Qualitative analysis of the moving boundary problem for a biofilm reactor model},
  journal = {Journal of Mathematical Analysis and Applications},
  volume  = {438},
  number  = {1},
  pages   = {474--491},
  year    = {2016},
  doi     = {10.1016/j.jmaa.2016.02.008}
}

@article{Stewart1993,
  author  = {Stewart, Philip S.},
  title   = {A model of biofilm detachment},
  journal = {Biotechnology and Bioengineering},
  volume  = {41},
  number  = {1},
  pages   = {111--117},
  year    = {1993},
  doi     = {10.1002/bit.260410115}
}

@article{CasasMateosVexler2014,
  author  = {Casas, Eduardo and Mateos, Mariano and Vexler, Boris},
  title   = {New regularity results and improved error estimates for optimal control problems with state constraints},
  journal = {ESAIM: Control, Optimisation and Calculus of Variations},
  volume  = {20},
  number  = {3},
  pages   = {803--822},
  year    = {2014},
  doi     = {10.1051/cocv/2013084}
}

@book{HinzeEtAl2009,
  author    = {Hinze, Michael and Pinnau, Ren{\'e} and Ulbrich, Michael
               and Ulbrich, Stefan},
  title     = {Optimization with {PDE} Constraints},
  series    = {Mathematical Modelling: Theory and Applications},
  volume    = {23},
  publisher = {Springer},
  address   = {Dordrecht},
  year      = {2009},
  doi       = {10.1007/978-1-4020-8839-1}
}

@article{GilesPierce2000,
  author  = {Giles, Michael B. and Pierce, Niles A.},
  title   = {An introduction to the adjoint approach to design},
  journal = {Flow, Turbulence and Combustion},
  volume  = {65},
  number  = {3--4},
  pages   = {393--415},
  year    = {2000},
  doi     = {10.1023/A:1011430410075}
}

@article{BrockmannEtAl2013,
  author  = {Brockmann, Daniel and Caylet, Anne and Escudi{\'e}, Romain
               and Steyer, Jean-Philippe and Bernet, Nicolas},
  title   = {Biofilm model calibration and microbial diversity study using {Monte Carlo} simulations},
  journal = {Biotechnology and Bioengineering},
  volume  = {110},
  number  = {5},
  pages   = {1323--1332},
  year    = {2013},
  doi     = {10.1002/bit.24818}
}

@article{HallStoodley2004,
  author  = {Hall-Stoodley, Luanne and Costerton, J. William
             and Stoodley, Paul},
  title   = {Bacterial Biofilms: From the Natural Environment
             to Infectious Diseases},
  journal = {Nature Reviews Microbiology},
  volume  = {2},
  number  = {2},
  pages   = {95--108},
  year    = {2004},
  doi     = {10.1038/nrmicro821}
}

@article{DonlanCosterton2002,
  author  = {Donlan, Rodney M. and Costerton, J. William},
  title   = {Biofilms: Survival Mechanisms of Clinically
             Relevant Microorganisms},
  journal = {Clinical Microbiology Reviews},
  volume  = {15},
  number  = {2},
  pages   = {167--193},
  year    = {2002},
  doi     = {10.1128/CMR.15.2.167-193.2002}
}

@article{FlemmingWingender2010,
  author  = {Flemming, Hans-Curt and Wingender, Jost},
  title   = {The Biofilm Matrix},
  journal = {Nature Reviews Microbiology},
  volume  = {8},
  number  = {9},
  pages   = {623--633},
  year    = {2010},
  doi     = {10.1038/nrmicro2415}
}

@article{RittmannEtAl2018,
  author  = {Rittmann, Bruce E. and Boltz, Joshua P. and
             Brockmann, Doris and Daigger, Glen T. and
             Morgenroth, Eberhard and S{\o}rensen, Kim Hellesh{\o}j
             and Tak{\'a}cs, Imre and Van Loosdrecht, Mark
             and Vanrolleghem, Peter A.},
  title   = {A Framework for Good Biofilm Reactor Modeling
             Practice ({GBRMP})},
  journal = {Water Science and Technology},
  volume  = {77},
  number  = {5},
  pages   = {1149--1164},
  year    = {2018},
  doi     = {10.2166/wst.2018.021}
}

@article{ElenterEtAl2007,
  author  = {Elenter, Deborah and Milferstedt, Kim and Zhang, Wei
             and Hausner, Martina and Morgenroth, Eberhard},
  title   = {Influence of Detachment on Substrate Removal and
             Microbial Ecology in a Heterotrophic/Autotrophic Biofilm},
  journal = {Water Research},
  volume  = {41},
  number  = {20},
  pages   = {4657--4671},
  year    = {2007},
  doi     = {10.1016/j.watres.2007.06.050}
}

@article{WannerGujer1985,
  author  = {Wanner, O. and Gujer, W.},
  title   = {Competition in Biofilms},
  journal = {Water Science and Technology},
  volume  = {17},
  number  = {2--3},
  pages   = {27--44},
  year    = {1985}
}

@article{DAcuntoFrunzo2012,
  author  = {D{\'A}cunto, Berardino and Frunzo, Luigi},
  title   = {Free Boundary Problem for an Initial Cell Layer
             in Multispecies Biofilm Formation},
  journal = {Applied Mathematics Letters},
  volume  = {25},
  number  = {1},
  pages   = {20--26},
  year    = {2012},
  doi     = {10.1016/j.aml.2011.06.032}
}

@article{DAcuntoFrunzoKlapperMattei2015,
  author  = {D{\'A}cunto, Berardino and Frunzo, Luigi and
             Klapper, Isaac and Mattei, Maria Rosaria},
  title   = {Modeling Multispecies Biofilms Including New
             Bacterial Species Invasion},
  journal = {Mathematical Biosciences},
  volume  = {259},
  pages   = {20--26},
  year    = {2015},
  doi     = {10.1016/j.mbs.2014.10.009}
}

@article{DAcuntoFrunzoLuongoMattei2018,
  author  = {D'Acunto, Berardino and Frunzo, Luigi and
             Luongo, Vincenzo and Mattei, Maria Rosaria},
  title   = {Invasion Moving Boundary Problem for a Biofilm
             Reactor Model},
  journal = {European Journal of Applied Mathematics},
  volume  = {29},
  number  = {6},
  pages   = {1079--1109},
  year    = {2018},
  doi     = {10.1017/S0956792518000165}
}

@book{Troltzsch2010,
  author    = {Tr{\"o}ltzsch, Fredi},
  title     = {Optimal Control of Partial Differential Equations:
               Theory, Methods and Applications},
  series    = {Graduate Studies in Mathematics},
  volume    = {112},
  publisher = {American Mathematical Society},
  address   = {Providence, RI},
  year      = {2010},
  doi       = {10.1090/gsm/112}
}
\end{document}